\documentclass[11pt,a4paper]{article}
\usepackage[margin=29mm,top=28mm,bottom=29mm,headheight=15pt]{geometry}
\usepackage{amsmath,amssymb,amsthm,mathrsfs,booktabs,array,longtable,graphicx,enumitem}
\usepackage{fancyhdr}
\usepackage[unicode,hidelinks,bookmarksnumbered]{hyperref}
\hypersetup{pdftitle={Normal subgroups and hyperfocal subalgebras at odd primes},pdfauthor={Xueqin Hu, Kun Zhang, Yuanyang Zhou}}
\newtheorem{theorem}{Theorem}[section]
\newtheorem{proposition}[theorem]{Proposition}
\newtheorem{corollary}[theorem]{Corollary}
\newtheorem{lemma}[theorem]{Lemma}
\AddToHook{env/lemma/begin}{\samepage}
\AddToHook{env/proposition/begin}{\samepage}
\newcommand{\cO}{\mathcal O}
\newcommand{\cF}{\mathcal F}
\newcommand{\brmap}{\operatorname{Br}}
\newcommand{\hypf}{\operatorname{hyp}}
\newcommand{\doiurl}[1]{\url{https://doi.org/#1}}
\providecommand{\ffE}{\mathcal E}
\providecommand{\ffF}{\mathcal F}
\providecommand{\ffG}{\mathbf G}
\providecommand{\ffH}{\mathbf H}
\providecommand{\ffL}{\mathbf L}
\providecommand{\ffM}{\mathbf M}
\providecommand{\ffT}{\mathbf T}
\providecommand{\ffZ}{Z^\circ}
\providecommand{\ffEnd}{\operatorname{End}}
\providecommand{\ffAut}{\operatorname{Aut}}
\providecommand{\ffOut}{\operatorname{Out}}
\providecommand{\ffInt}{\operatorname{Int}}
\providecommand{\ffIrr}{\operatorname{Irr}}
\providecommand{\ffIBr}{\operatorname{IBr}}
\providecommand{\ffSyl}{\operatorname{Syl}}
\providecommand{\ffhyp}{\operatorname{hyp}}
\providecommand{\ffGL}{\operatorname{GL}}
\providecommand{\ffSL}{\operatorname{SL}}
\providecommand{\ffSU}{\operatorname{SU}}
\providecommand{\ffSp}{\operatorname{Sp}}
\begin{document}
\thispagestyle{plain}
\begin{center}
{\LARGE\bfseries Normal subgroups and hyperfocal subalgebras\\[3pt] at odd primes\par}
\vspace{1em}
{\large Xueqin Hu$^{1}$,\enspace Kun Zhang$^{2}$\enspace and\enspace Yuanyang Zhou$^{1}$\par}
\vspace{.6em}
{\small $^{1}$School of Mathematics and Statistics, Central China Normal University,\\
Wuhan 430079, China\\
$^{2}$Faculty of Mathematics and Statistics, Hubei University, Wuhan 430062, China\par}
\end{center}

\begin{abstract}
Let \(P\) be a defect group of a \(p\)-block of a finite group and
\(Q\) the hyperfocal subgroup of its fusion system. For odd \(p\),
we show that the \(P/Q\)-grading of a source algebra defined by any
hyperfocal subalgebra is induced, up to \(P\)-interior algebra
isomorphism, by the cosets of a normal subgroup \(N\) in a finite
group \(H=NP\) with \(N\cap P=Q\). For arbitrary primes, we give a
realization criterion in terms of the \(p\)-residual and lift
realizations from an algebraically closed field of characteristic
\(p\) to any complete discrete valuation ring with that residue field.
\end{abstract}
{\small
\par}

\section{Introduction}\label{sec:intro}
For the principal block of a finite group \(G\) with Sylow
\(p\)-subgroup \(P\), the hyperfocal subgroup is \(P\cap O^p(G)\),
where \(O^p(G)\) is generated by the \(p'\)-elements of \(G\).
For a general block with defect group \(P\), this intersection may
strictly contain the hyperfocal subgroup. We ask whether equality
can be obtained by changing the group while preserving the source
algebra and its \(P\)-interior structure.

Let \(k\) be an algebraically closed field of characteristic \(p>0\).
Let \(\cO\) be a complete discrete valuation ring with residue field
\(k\). We impose no restriction on the characteristic of its fraction
field. We state the results over \(\cO\). They also hold with \(k\)
in place of \(\cO\).
All groups are finite unless otherwise specified.
Let \(b\) be a block idempotent of \(\cO G\), let \(P\) be a defect group of
\(b\) and choose a source idempotent \(i\in (\cO Gb)^P\). Write \(A=i(\cO Gb)i\).
The structural homomorphism \(P\to A^\times\) sends \(u\) to \(ui\).
Let \(\cF\) be the block fusion system on \(P\) determined by \(i\).
Its hyperfocal subgroup is
\[
 Q=\hypf(\cF)=
 \langle x^{-1}\alpha(x)\mid x\in U\le P,\ 
 \alpha\in\operatorname{Aut}_{\cF}(U),\ p\nmid|\alpha|\rangle .
\]
Fix a hyperfocal subalgebra \(D\) of \(A\). Thus \(D\) is a
\(P\)-stable unital \(\cO\)-subalgebra of \(A\), contains \(qi\)
for \(q\in Q\), and
\begin{equation}\tag{1.1}\label{hfgrade}
 A=\bigoplus_{uQ\in P/Q}D(ui).
\end{equation}
Since \(P\) normalizes \(D\), this is a grading and each summand
contains a unit. Existence follows from Puig's theorem
\cite[Theorem~1.8]{r46} in characteristic zero. We explain the
passage to \(k\) and to equal characteristic in Section~\ref{sec:lifting}.

Suppose that \(N\unlhd H=NP\) and \(N\cap P=Q\). For any idempotent
\(\ell\in(\cO N)^P\), the cosets of \(N\) give the grading
\[
 \ell(\cO H)\ell=\bigoplus_{uQ\in P/Q}\ell(\cO N)\ell\,(u\ell).
\]
Our first theorem realizes \eqref{hfgrade} in this form.

\begin{theorem}\label{main}
Let \(p\) be odd and let \(b\) be a block of \(\cO G\) with defect
group \(P\), source idempotent \(i\) and hyperfocal subgroup \(Q\).
Put \(A=i(\cO Gb)i\) and let \(D\) be a hyperfocal subalgebra of \(A\).
There exist a finite group \(H\) containing \(P\), a normal subgroup
\(N\) of \(H\), a common block idempotent \(c\) of \(\cO N\) and
\(\cO H\), and a source idempotent \(\ell\) of \(\cO Hc\) in
\((\cO Nc)^P\) such that
\[
 H=NP,\qquad N\cap P=Q.
\]
The blocks \(\cO Hc\) and \(\cO Nc\) have defect groups \(P\) and \(Q\),
respectively. There is an isomorphism of \(P\)-interior algebras
\[
 \Phi:A\longrightarrow \ell(\cO Hc)\ell
 \qquad\text{such that}\qquad
 \Phi(D)=\ell(\cO Nc)\ell .
\]
\end{theorem}

We call the tuple \((H,N,c,\ell,\Phi)\) a \emph{realization of
\((A,D)\)}. A
\emph{realization of \(A\)} in a group \(X\) consists of a block
of \(\cO X\) with defect group \(P\), a source idempotent \(j\) and an
isomorphism of \(P\)-interior algebras from \(A\) to its source algebra.
Throughout, \(P\) is identified with the specified subgroup of the new
group. The isomorphism sends \(ui\) to \(uj\) for each \(u\in P\).
In Theorem~\ref{main} this condition and the equation for \(D\)
make \(\Phi\) graded for the identification \(uQ\mapsto uN\).

The next theorem characterizes realizability in terms of the
\(p\)-residual \(O^p(X)\) of a group \(X\) realizing \(A\).

\begin{theorem}\label{criterion}
For any prime \(p\), let \(A=i(\cO Gb)i\) be a source algebra of
a block \(b\) with defect group \(P\) and hyperfocal subgroup \(Q\),
and let \(D\) be a hyperfocal subalgebra of \(A\).
The pair \((A,D)\) has a realization if and only if \(A\) has a
realization in a group \(X\) with \(P\cap O^p(X)=Q\).
In particular, \((A,D)\) has a realization if \(K\unlhd G\),
\(G/K\) is \(p\)-soluble and \(P\cap K\le Q\).
\end{theorem}

\begin{corollary}\label{sourceQ}
Let \((H,N,c,\ell,\Phi)\) be a realization of \((A,D)\), where
\(A=i(\cO Gb)i\) and \(D\) is a hyperfocal subalgebra of \(A\).
Put \(Q=N\cap P\). For every primitive idempotent \(j\in D^Q\)
with \(\brmap_Q^D(j)\ne0\), the \(Q\)-interior algebra \(jDj\)
is isomorphic to a source algebra of \(\cO Nc\).
\end{corollary}
\begin{proof}
Put \(C=\cO Nc\). Since \(\brmap_P(i)\ne0\), the image of \(i\) at
\(Q\) in \(\cO G\) is nonzero as well. The inclusion \(D\to \cO G\) is
\(Q\)-equivariant, so \(1_D=i\) has nonzero image in the Brauer
quotient of \(D\). A primitive decomposition in \(D^Q\) therefore gives
such a \(j\). Put \(j'=\Phi(j)\). The equality
\((\ell C\ell)^Q=\ell C^Q\ell\) implies that \(j'\) is primitive in
\(C^Q\), since every idempotent below \(j'\) belongs to \(\ell C^Q\ell\).
The inclusion \(\ell C\ell\hookrightarrow C\) has the \(Q\)-equivariant
retraction \(x\mapsto\ell x\ell\) for the conjugation action. The induced map on
Brauer quotients is injective. Hence \(j'\) is local at the defect
group \(Q\) of \(C\). Restricting \(\Phi\) gives \(jDj\simeq j'Cj'\)
and sends \(qj\) to \(qj'\) for every \(q\in Q\).
\end{proof}

\smallskip
\noindent\emph{Outline of the proof.}
We first prove Theorems~\ref{main} and~\ref{criterion} over \(k\).
Section~\ref{sec:grading} compares two gradings of a source algebra
without changing the image of any element of \(P\). This proves
the equivalence in Theorem~\ref{criterion}. Section~\ref{sec:soluble}
proves its assertion on \(p\)-soluble quotients.

Sections~4 and~5 describe how to retain the action of \(P\) on the
matrix algebra that occurs on factoring out a normal \(p'\)-subgroup.
In a minimal counterexample, some component of the resulting central
extension has a block with defect group not contained in \(Q\).
For a non-isolated parameter, Section~\ref{sec:levi} constructs a Morita
equivalence for the whole orbit of that component using a Levi normalizer.
Section~7 gives two criteria for containment in \(Q\), one in terms of
the action on a local simple module and the other in terms of the
degrees of height-zero characters. Sections~8--\ref{sec:covers} apply
these criteria to the quasisimple groups and treat the exceptional
central extensions at \(p=3\).

Section~\ref{sec:lifting} lifts the realization from \(k\) to \(\cO\).
We apply the graded lifting theorem of Bonta \cite[Theorem~2.1]{r60}
to the prescribed isomorphism, keeping its values on \(P\). In particular, the
groups \(H,N\) remain unchanged and the lifted isomorphism takes
the prescribed \(D\) onto \(\ell(\cO Nc)\ell\)
(Proposition~\ref{modellift}).

We follow \cite{r39} for blocks, pointed groups and source algebras.
We regard a \((kX,kX')\)-bimodule as a module for \(X\times X'\)
by \((x,x')m=xm(x')^{-1}\). For ordinary characters we use an
auxiliary splitting modular system. The source algebra descriptions
in \cite[Theorem~3.13]{r47} and
\cite[Theorem~3.5 and Corollary~3.15]{r48} apply over \(k\) by
reduction, since this preserves Brauer pairs and their conjugations,
and hence nilpotence, as well as the interior algebra isomorphisms
and their gradings.

\smallskip
\noindent\emph{In Sections~\ref{sec:grading}--\ref{sec:covers} we
work over \(k\).} Thus \(b\) denotes a block of \(kG\),
\(A=i(kGb)i\) its source algebra and \(D\) the chosen hyperfocal
subalgebra of \(A\).

\section{Gradings of source algebras and normal subgroups}\label{sec:grading}
Write \(u\) for \(ui\) in products in \(A\). Since \(i\) is a source
idempotent, \(A^P\) is local and \(\brmap_P(1_A)\ne0\).
Multiplication \(A\otimes_{kP}A\to A\) has an \(A\)-bimodule
section. Indeed, lift the block and its source idempotent as in
Section~\ref{sec:lifting} and reduce the section given by
\cite[Lemma~1.4]{r60} with the trivial grading (take the normal
subgroup to be the whole group). Only idempotent lifting is used here.

\begin{lemma}\label{align}
Let \(A=i(kGb)i\) be a source algebra with defect group \(P\)
and let \(\pi:P\to T\) be onto. Suppose
\(A=\bigoplus_{t\in T}U_t=\bigoplus_{t\in T}V_t\)
are two algebra gradings with \(ui\in U_{\pi(u)}\cap V_{\pi(u)}\)
for all \(u\in P\). Then some unit \(v\in A^P\) satisfies
\(U_t v=vV_t\) for all \(t\in T\).
\end{lemma}
\begin{proof}
Give \(C=A\otimes_k A^{\rm op}\) the \(T\times T\)-grading
\(C_{s,t}=U_s\otimes(V_{t^{-1}})^{\rm op}\). For a subgroup \(J\)
write \(C_J=\bigoplus_{g\in J}C_g\). Grade
\(Y=A\otimes_{kP}A\) by multiplying the \(U\)-degree of the left
factor by the \(V\)-degree of the right factor. The balancing
relations are homogeneous and \(C_{s,t}Y_r\subseteq Y_{srt^{-1}}\).
Each component of \(C\) contains a unit. Thus multiplication identifies
\(C\otimes_{C_{\Delta T}}Y_1\) with \(Y\), one coset at a time.

Inducing an indecomposable summand of \(Y_1\) gives an indecomposable
module. Indeed, take a subnormal chain from \(\Delta T\) to
\(T\times T\) of index \(p\) at each step. For a step \(J\unlhd J'\)
and an indecomposable \(C_J\)-module \(M\) occurring at that step,
the endomorphism ring of \(C_{J'}\otimes_{C_J}M\) is graded by
\(J'/J\). The component indexed by \(gJ\) consists of maps sending
\(1\otimes M\) to \(C_{gJ}\otimes_{C_J}M\), as follows by adjunction.
The identity component is \(\operatorname{End}_{C_J}(M)\), which is
local by the indecomposability of \(M\). The graded form of Green's
indecomposability theorem \cite[Theorem~1.3]{rFarn} now gives locality
of the whole endomorphism ring, since \(J'/J\) is a \(p\)-group.

The regular bimodule \(A\) is indecomposable since \(Z(A)\subseteq A^P\)
has no nontrivial idempotents. It is a summand of \(Y\). By
Krull--Schmidt it inherits a decomposition
\(A=\bigoplus_{r\in T}W_r\) from one of the induced summands, with
\(U_sW_rV_t\subseteq W_{srt}\). Write \(i=\sum_r w_r\) accordingly.
Then \(u w_r u^{-1}=w_{\pi(u)r\pi(u)^{-1}}\).
The sum over any noncentral conjugacy class is a relative trace from
a proper subgroup of \(P\), so belongs to the kernel of \(\brmap_P\)
on \(A^P\). This proper ideal is contained in its radical. Some
\(w_z\), \(z\in Z(T)\), is therefore a unit in \(A^P\).
For \(v=w_z\), both \(U_tv\) and \(vV_t\) lie in \(W_{tz}\).
Each of the two families sums to \(A\), so both spaces equal \(W_{tz}\).
\end{proof}

\begin{lemma}\label{normal}
Let \(N\unlhd X\) with \(X/N\) a \(p\)-group. Let \(a\) be a block
of \(kX\) with defect group \(P\) and put \(H=NP\).
For any source idempotent \(i\in(kXa)^P\) there are a common
block idempotent \(c\) of \(kN\) and \(kH\) and a source idempotent
\(\ell\in(kNc)^P\) of \(kHc\) such that
\[
 i(kXa)i\cong\ell(kHc)\ell
 \quad\text{as \(P\)-interior algebras}.
\]
The blocks \(kHc\) and \(kNc\) have defect groups \(P\) and
\(P\cap N\), respectively.
\end{lemma}
\begin{proof}
An idempotent \(\ell\) primitive in \((kN)^P\) remains primitive in
\((kX)^P\). Indeed \(J=(N\times1)\Delta P\le X\times P\) acts on
\(kN\) by left and inverse right multiplication. The endomorphism
ring of \(kN\ell\) for \(J\) is the opposite of
\(\ell(kN)^P\ell\), hence is local. Since \((X\times P)/(N\times1)\)
is a \(p\)-group, Green indecomposability applies along a subnormal
chain from \(J\) to \(X\times P\). Induction gives \(kX\ell\) by
multiplication, proving the assertion.

Refine the \(P\)-orbit sums of blocks of \(kN\) to a primitive
decomposition of \(1\) in \((kN)^P\). A given source idempotent of
\(a\) is conjugate by a unit of \((kX)^P\) to a term \(\ell\) of this
decomposition. Its Brauer image is nonzero. A nonsingleton orbit sum is
a proper relative trace, so \(\ell\) belongs to a \(P\)-stable block
\(c\) of \(kN\). Set \(I=\operatorname{Stab}_X(c)\). Since \(I/N\)
is a \(p\)-group, \(c\) is itself the unique block of \(kI\)
covering \(c\) \cite[Propositions~3.1 and 3.2]{r42}.
Fong--Reynolds correspondence gives \(a=\sum_{xI\in X/I}xcx^{-1}\).
As \(cxc=0\) for \(x\notin I\), we have
\(\ell(kXa)\ell=\ell(kIc)\ell\). Here \(\ell\) remains primitive and
local at \(P\). For any \(p\)-subgroup \(U\le I\),
\(\brmap_U(c)\ne0\) implies \(\brmap_U(a)\ne0\) by \(ca=c\).
Hence \(P\) is a defect group of \(kIc\).
The intersection theorem gives \(P\cap N\) as a defect group of \(kNc\).
Some block of \(kI\) covering \(c\) has a defect group mapping
onto \(I/N\) \cite[Propositions~3.1 and~3.2]{r42}. Since \(c\) is
the unique such block, \(P\) maps onto \(I/N\). Thus \(I=NP\).
Conjugation by the unit used above preserves the image of each \(u\in P\).
\end{proof}

\begin{proof}[Proof of the equivalence in Theorem~\ref{criterion} over \(k\)]
Every realization of \(A\) in \(X\) satisfies
\(Q\le P\cap O^p(X)\). Indeed a source algebra determines the block
fusion system on the specified \(P\) \cite{r39}. An automorphism of
\(p'\)-order in this system acts trivially on the image of its domain
in \(X/O^p(X)\), since there it is induced by a \(p\)-element.
A realization of the pair has \(O^p(H)\le N\), giving equality.
Conversely, given equality in \(X\), take \(N=O^p(X)\) in
Lemma~\ref{normal}. Transport the grading of \(\ell(kHc)\ell\) by
\(H/N=P/Q\) to \(A\) and denote its components by \(V_t\).
Lemma~\ref{align} applied to \eqref{hfgrade} gives \(v^{-1}Dv=V_1\).
Precompose the source isomorphism with \(x\mapsto v^{-1}xv\).
\end{proof}

\section{A normal subgroup with \texorpdfstring{\(p\)-soluble}{p-soluble} quotient}\label{sec:soluble}

\begin{proposition}\label{res:3.1}
Let \(A=i(kGb)i\) be a source algebra of a block \(b\) with
defect group \(P\) and hyperfocal subgroup \(Q\).
Let \(K\leq B\leq M\) be normal subgroups of \(G\). Suppose \(B/K\)
is a \(p\)-group, \(M/K\) is \(p\)-soluble and \(C_G(P\cap B)\leq M\).
Successive Fong--Reynolds correspondences yield a subgroup \(X\) of
\(G\) containing \(KP\), with a block realizing \(A\), such that
\[
 P\cap KO^p(X)=(P\cap K)Q.
\]
\end{proposition}

\begin{proof}
\smallskip\noindent\emph{Passage to inertia groups.}
Suppose a block of a normal subgroup containing \(K\) is covered by \(b\)
and is not \(G\)-stable. Decompose \(b\) by multiplying it by the sums
of the \(P\)-orbits of the covered blocks, and refine this decomposition
in \((kGb)^P\). Up to conjugation by a unit of \((kGb)^P\), the given source
idempotent \(i\) is one of the resulting terms. Nontrivial \(P\)-orbits
contribute zero under \(\operatorname{Br}_P\), so \(i\) lies under a
single \(P\)-stable covered block \(c\). Its inertia group \(I\)
contains \(KP\). Since \(cgc=0\) for \(g\notin I\), we have
\(i(kGb)i=i(kIbc)i\) as \(P\)-interior algebras, where \(bc\)
is the Fong--Reynolds correspondent of \(b\). The idempotent \(i\) is still primitive in \((kIbc)^P\) and
has nonzero Brauer image. If \(D'\leq I\) is a \(p\)-subgroup with
\(\brmap_{D'}(bc)\ne0\), then \(\brmap_{D'}(b)\ne0\) since
\(b(bc)=bc\). Thus \(P\) is a defect group of \(bc\). No condition
on \(|G:I|\) is needed.

Repeat this step whenever a covered block of a normal subgroup
containing \(K\) is not invariant. The order decreases at each step,
and the \(P\)-interior isomorphisms preserve \(Q\). We reach a group
\(X\geq KP\) with a block \(b_X\) realizing \(A\) in which all such
covered blocks are invariant. Define normal subgroups of \(X\) by
\[
 K_0/K=O_{p'}((M\cap X)/K),\qquad
 B_1/K_0=O_p((M\cap X)/K_0).
\]
Put \(U=P\cap K_0=P\cap K\) and \(R_1=P\cap B_1\).

\smallskip\noindent\emph{A common block.}
Let \(d\) be the invariant block of \(K_0\) covered by \(b_X\).
As \(B_1/K_0\) is a \(p\)-group, \(d\) is also a block of \(B_1\).
Its defect group there is \(R_1\), which maps onto \(B_1/K_0\)
by the normal subgroup defect formula and uniqueness of the cover
\cite[Propositions~3.1 and~3.2]{r42}. Also \(B\cap X\leq B_1\)
since its image modulo \(K_0\) is a normal \(p\)-subgroup of
\((M\cap X)/K_0\). Thus \(C_X(R_1)\) centralizes \(P\cap B\)
and lies in \(M\cap X\). Its image modulo \(K_0\) centralizes
\(B_1/K_0\). The Hall--Higman lemma \cite[Lemma~1.2.3]{r26}
applied to the \(p\)-soluble group \((M\cap X)/K_0\), whose
\(p'\)-core is trivial, gives
\[
                  C_X(R_1)\leq B_1.
\]
By \cite[Proposition~3.1(4)]{r42} there is only one block of \(X\)
covering the block \(d\) of \(B_1\). Since \(d\) is \(X\)-stable,
this means \(b_X=d\).

Let \(\pi:X\to Y=X/K_0\), \(S=\pi(P)\) and \(V=B_1/K_0\).
Then \(V\leq S\) and \(S\) is Sylow in \(Y\). Indeed
\cite[Proposition~3.1(3)]{r42} gives a covering block attaining
the full index \(|X:B_1|_p\) on defect groups. Uniqueness forces
\(|P:R_1|=|X:B_1|_p\), as required.

\smallskip\noindent\emph{Lifting fusion in the quotient.}
For \(T\leq S\) put \(P_T=P\cap\pi^{-1}(T)\) and \(W=P_{TV}\).
Then \(R_1\leq W\) and
\(C_X(W)\leq B_1\leq K_0W\). Fix the maximal \(b_X\)-pair on \(P\)
determined by the transported source idempotent and let \((W,e_W)\) be its subpair at \(W\). The idempotent \(d\)
is a block of \(K_0W\) since \(K_0W/K_0\) is a \(p\)-group.
We have \(\brmap_W(d)e_W=e_W\) and
\(C_{K_0W}(W)=C_X(W)\). Since \(U\) is a defect group of \(d\) in \(K_0\), every
defect group of the block in \(K_0W\) intersects \(K_0\) in a
group of order \(|U|\). Its order is therefore at most
\(|U|\,|TV|=|W|\), so \((W,e_W)\) is maximal in \(K_0W\).

Let \(y\in Y\) with \({}^yT=T'\leq S\) and set \(W'=P_{T'V}\).
Any lift of \(y\) carries \(K_0W\) to \(K_0W'\) and fixes \(d\).
Its image of \((W,e_W)\) is conjugate to \((W',e_{W'})\) by an
element of \(W'K_0\). Writing this element as \(w'k_0\), we may
discard \(w'\) since it fixes the target pair. Correcting the lift
by \(k_0\) therefore leaves its image \(y\) unchanged. The corrected
lift carries \(P_T\) onto \(P_{T'}\) and respects their specified
subpairs by uniqueness.

Every \(p'\)-automorphism of \(T\) in the group fusion system of
\(Y\) is induced by a \(p'\)-element \(y\in N_Y(T)\), by taking
the \(p'\)-part of a representative. The \(p'\)-part of the corrected
lift still maps to \(y\) and stabilizes the pair at \(P_T\).
Its commutators on \(P_T\) lie in \(Q\). The group hyperfocal
theorem \cite[\S I.7]{r6} gives \(S\cap O^p(Y)\leq\pi(Q)\).
Conversely \(Q\leq P\cap O^p(X)\) by Section~\ref{sec:grading}.
Taking preimages in \(P\) gives
\[
 P\cap K_0O^p(X)=UQ.
\]
Here we used \(\pi(O^p(X))=O^p(Y)\). Finally \(K_0/K\) has
\(p'\)-order, so it maps trivially into \(X/KO^p(X)\). This
proves the asserted equality with \(K\).
\end{proof}

\begin{proof}[Proof of the last assertion of Theorem~\ref{criterion} over \(k\)]
Take \(B=K\) and \(M=G\) in Proposition~\ref{res:3.1}.
If \(P\cap K\leq Q\), this gives a realization of \(A\)
in a group \(X\) such that \(P\cap O^p(X)\leq Q\).
The argument in Section~\ref{sec:grading} gives the reverse inclusion.
The equivalence proved there now yields a realization of \((A,D)\).
\end{proof}

One may take \(K=1\) for a \(p\)-soluble group. For a principal block
of an arbitrary finite group, \(P\) is Sylow and block fusion is group
fusion. Thus \(P\cap O^p(G)=Q\) in \(G\) itself.

\smallskip\noindent\emph{An example.}
One cannot in general take \(X=G\) in Theorem~\ref{criterion}.
Let \(p=3\) and \(G=(C_3\times C_5)\rtimes C_2\), with the involution
acting by inversion on both factors. A nontrivial linear character
of \(C_5\) has inertia group \(X=C_3\times C_5\). Its block in
\(kX\) is isomorphic to \(kC_3\) and corresponds to a block of \(G\)
with the same \(C_3\)-interior source algebra by the inertia group
argument in the proof of Proposition~\ref{res:3.1}. Thus \(P=C_3\) and \(Q=1\).
All elements outside \(X\) are involutions and together they generate
\(G\), whereas \(O^3(X)=C_5\).

\section{Matrix factors and defect groups}

From now on \(p\) is odd. For a finite group \(X\) put
\(\nu(X)=|X/O_{p'}(X)|\). We shall restore a matrix factor of a source
algebra without increasing \(\nu\). Write \(D_k(S)\) for the Dade group
of a \(p\)-group \(S\) and \(D_t(S)\) for its torsion subgroup. The
cap of a capped endopermutation module is the isomorphism class of its
indecomposable summands of vertex \(S\). A class on \(S\leq X\) is
\(X\)-stable if its restrictions agree under all \(X\)-conjugations
between subgroups of \(S\).

\begin{lemma}\label{res:4.1}
Let a \(p\)-group \(U\) act on a finite group \(B\). Suppose \(f\) is
a \(U\)-stable defect-zero block of \(kB\) with
\(\operatorname{Br}_U(f)\ne0\) for this action. Implement the action
linearly on the simple \(kBf\)-module \(V\). Then \(V|_U\) is capped
endopermutation and \(2[V|_U]=0\) in \(D_k(U)\).
\end{lemma}
\begin{proof}
The action lifts uniquely up to isomorphism since the \(|U|\)-power
map on \(k^\times\) is bijective. The matrix algebra \(kBf\) is a
summand of the permutation module \(kB\) for \(U\), with nonzero Brauer
quotient. This proves the first assertion. The torsion subgroup of
\(D_k(U)\) has exponent dividing two \cite{r11,r14}. We can divide by
the kernel of the action and inflate at the end. Indeed the kernel
acts by scalars and hence trivially on \(V\). Passing to the image
does not change the fixed elements of the group basis or the
Brauer image of \(f\).

For \(p>3\) apply \cite[Theorem~4.4]{r51}. Suppose that \(p=3\)
and the class has infinite order. By \cite[Theorem~3.2]{r51}
there is such an example with \(U=C_3^2\).

To apply the next reduction we identify the source of the simple
module of \(k(B\rtimes U)f\). On each \(B\)-coset the implementing
matrices give an isomorphism
\[
 k(B\rtimes U)f\simeq \operatorname{End}_k(V)\otimes kU,
 \qquad buf\longmapsto \rho(b)\rho(u)\otimes u
 \quad (b\in B,\ u\in U).
\]
Here \(\rho\) is the extended representation. The block has defect
group \(U\), since its defect groups intersect \(B\) trivially and
\(\brmap_U(f)\ne0\). Its simple module restricts to \(V|_U\).
If its vertex were smaller, Mackey restriction to \(U\) would
make this restriction relatively projective for a family of proper
subgroups of \(U\), contrary to the nonzero Brauer quotient of
its endomorphism algebra. Thus a cap of \(V|_U\) is a source and
represents the same class.

By \cite[Theorem~4.2]{r51} we may now take \(B\) to be a central
extension of a simple group \(S\) of type \(A\), \({}^2A\) or
split \(D_4\). Its centre has order prime to three by defect zero.
In type \(D_4\) we have \(q=r^a\) with \(3\mid a\). In the other
two cases \(3\nmid q\) by the divisibility conditions there.

Put \(B_1=[B,B]\). Since \(B=B_1Z(B)\), the group \(B_1\) is perfect
and \(V|_{B_1}\) is simple and projective. Its defect-zero block maps
\(U\)-equivariantly onto the same matrix algebra, so the Brauer
quotient is still nonzero and the same source argument applies.
In the linear and unitary cases \cite[Theorem~1.2]{r32} applied to
\(B_1\unlhd B_1\rtimes U\) gives a source of class of order dividing
two (see also \cite[Theorem~4.3]{r51}). In type \(D_4\) the kernel of the action on
\(B_1\) acts by scalars on \(V\), hence trivially. If this kernel is
nontrivial we may inflate from a cyclic group, whose indecomposable
modules are self-dual.

Assume then that \(U\) acts faithfully on \(B_1\). No nonidentity
element acts by an inner automorphism. Otherwise a nontrivial
\(3\)-element of \(B_1\) induces that action, contrary to defect zero
since the Brauer image at the corresponding cyclic subgroup is nonzero.
An automorphism of a perfect central extension inducing the identity
on its simple quotient is trivial. Hence \(U\) embeds in
\(\operatorname{Out}(S)\). Its diagram image has order three, since
the diagonal group is a \(2\)-group and the field group is cyclic
\cite{r25,r55}. Here \(q\geq8\), so the universal cover is
\(\operatorname{Spin}_8^+(q)\). Its centre is trivial for even \(q\).
For odd \(q\) the fundamental weights at the three end nodes represent
the nonzero classes of the weight lattice modulo the root lattice.
Triality permutes them cyclically and field and inner-diagonal
automorphisms fix them. The \(U\)-invariant central character of the
inflation of \(V\) is therefore trivial. Thus \(V\) comes from \(S\).

By \cite[Theorem 3.1(8)]{r57} the group
\(S=\mathrm{P}\Omega_8^+(q)\) is real. The Brauer characters of \(V\)
and \(V^\vee\) coincide on \(S\), so
\(\operatorname{Hom}_{kB_1}(V,V^\vee)\) has dimension one. The action
of \(U\) on this line is trivial. This gives a \(U\)-linear
self-duality, a contradiction.
\end{proof}

\begin{lemma}\label{res:4.2}
Let \(S\) be a \(p\)-subgroup of \(X\) and \(v\in D_t(S)\) an
\(X\)-stable torsion class in the Dade group of \(S\).
There are a finite \(p'\)-group \(K\)
acted on by \(X\) and a \(k(K\rtimes X)\)-module \(W\) such that
\(W|_K\) is simple and \([W|_S]=v\).
\end{lemma}
\begin{proof}
First let \(X=S\rtimes E\) with \(E\) a \(2\)-group. The elements
\[
 m_C=\operatorname{Ten}_C^S\operatorname{Inf}_{C/\Phi(C)}^C
       [\Omega_{C/\Phi(C)}(k)]
\]
indexed by the \(S\)-classes of nontrivial cyclic subgroups \(C\)
form an \(\mathbb F_2\)-basis permuted by \(E\). To see independence,
restrict to the cyclic subgroups \(D\) of \(S\), in order of increasing
size. In the tensor induction formula the term for \(DxC\) vanishes
in the Dade group unless \({}^xC\le D\), since every proper subgroup
of \(C\) lies in \(\Phi(C)\). At equal orders only the diagonal
survives, with \(|N_S(C):C|\) copies of the inflated class. This
number is odd and the class is nonzero, as is seen by deflation
to \(C/\Phi(C)\). The number of classes is the dimension of \(D_t(S)\)
by \cite[Theorem~13.3]{r14}. See also \cite{r11}.
Here \(\operatorname{Ten}\)
denotes tensor induction. It suffices to realize the orbit sums.

Consider \(C_p\) and an automorphism group generated by
\(g\in\mathbb F_p^\times\) of order \(d=2^a>1\). For the trivial action
restrict the construction for \(d=2\). By Dirichlet's theorem choose a
prime \(\ell\equiv g\bmod p\), \(\ell\equiv1\bmod 2d\). Put
\(F=\mathbb F_{\ell^d}\), \(\tau(x)=x^\ell\), \(s=\ell^{d/2}\).
Take \(\mu\in\mathbb F_\ell^\times\) of order \(2d\) and, using a normal
basis, choose \(0\ne\delta\in F\) with \(\tau(\delta)=\mu^{-2}\delta\).
Then \(\delta^s=-\delta\) and
\[
 b(x,y)=\operatorname{Tr}_{F/\mathbb F_\ell}(\delta xy^s)
\]
is nondegenerate alternating. Multiplication by a primitive \(p\)-th
root \(\zeta\in F\) preserves \(b\) since \(\zeta^s=\zeta^{-1}\).
Both \(\tau\) and multiplication by \(\mu\) have multiplier \(\mu^2\).

Give \(K_0=F\times\mathbb F_\ell\) the multiplication
\[
 (x,z)(y,t)=(x+y,z+t+b(x,y)/2).
\]
Write \(u,r,e\) for the automorphisms induced by \(\zeta,\mu,\tau\),
respectively, acting on the centre by their multipliers. Set
\(K=K_0\rtimes\langle r\rangle\). Both \(u\) and \(e\) extend by fixing
\(r\), and \(eue^{-1}=u^g\). Over a nontrivial central character of
\(K_0\) there is a unique simple module \(W_0\), of dimension \(s\).
Indeed induction from an extension of the character to the inverse
image of a maximal isotropic subspace gives an irreducible module by
nondegeneracy of \(b\), and its degree squared exhausts the dimension
of the central character summand. Its inertia group in \(K\) is
\(K_1=K_0\rtimes\langle r^d\rangle\). Choose the extension having
determinant one on \(r^d\), unique since \(s\) is odd. Inducing to \(K\)
gives a simple module \(W\). Its class is fixed by \(u\) and \(e\),
since \(e\) and \(r\) act identically on the centre and preserve the
determinant normalization. It extends uniquely up to isomorphism across
\(\langle u\rangle\) by unique \(p\)-divisibility of \(k^\times\).
An intertwiner for \(e\) on this extension can be scaled to have
\(d\)-th power one.

The Brauer quotient of \(\operatorname{End}_k(W_0)\) at \(\langle u\rangle\)
is \(k\), by applying the Brauer map to the central character idempotent
and using \(C_{K_0}(u)=Z(K_0)\). Thus \(W_0|_{\langle u\rangle}\)
has a single nonprojective summand, an endotrivial module. Since
\(s\equiv-1\bmod p\), this summand is \(\Omega_{C_p}(k)\).
Restriction of \(W\) gives \(d\) copies of this restriction of \(W_0\),
since \(r\) commutes with \(u\). They have the same cap, giving the
required class. An action with kernel is obtained by inflation.

For an orbit representative \(C\), let \(E_C\) stabilize its \(S\)-class.
The class has odd size, so we may choose \(C\) fixed by \(E_C\).
Inflate the construction to \(C\rtimes E_C\), tensor induce to
\(S\rtimes E_C\) and then to \(S\rtimes E\). At each induction replace
the normal group by the product of copies indexed by the cosets.
Coset transport gives actions on this product and on the external tensor
product of the simple modules. The latter is simple on the product.
Restriction to \(S\) gives first \(m_C\) and then its orbit sum, by the
restriction formula for tensor induction. Taking products over the
required orbits proves the first case.

For general \(X\), choose one \(B\leq S\) in each \(X\)-class containing
a subgroup of \(S\). Put \(J_B=BE_B\), where
\(E_B\in\operatorname{Syl}_2(N_X(B))\). The mark of \(X/J_B\) at
\(B\) is \([N_X(B):J_B]\), an odd number, since \(B\) is the unique
Sylow \(p\)-subgroup of \(J_B\). The marks at larger \(p\)-subgroups
and at nonconjugate subgroups of the same order vanish. Triangular
elimination modulo two yields a disjoint union \(\Omega\) of some
\(X/J_B\) with odd marks at every subgroup of \(S\).

As an \(S\)-set, \(\Omega\) thus has the same marks modulo two
as a one-point set. In the matrix
\((|(S/A)^D|)_{D,A}\), with rows and columns indexed by the
\(S\)-classes of subgroups in order of size, the entries below
the diagonal vanish and the diagonal entries \(|N_S(A):A|\)
are odd. This matrix is invertible modulo two, so the
multiplicity of \(S/S\) is odd and that of
each other orbit type is even.

For each selected \(B\) realize \(\operatorname{Res}_B^S v\) on
\(J_B\) by the first case and tensor induce to \(X\). Take the
product of these constructions. On the \(S\)-orbit of \(xJ_B\)
the stabilizer \(A=S\cap{}^xJ_B\) lies in \({}^xB\). The restriction
formula for tensor induction and \(X\)-stability give the contribution
\[
              \operatorname{Ten}_A^S\operatorname{Res}_A^S v .
\]
It depends only on the \(S\)-orbit type and has order dividing
two. The contributions from all nonsingleton orbit types therefore
cancel, and the fixed points contribute \(v\). The modules used
on restriction are capped endopermutation modules. Their
endomorphism algebras are invariant matrix blocks of \(p'\)-groups
and their dimensions are prime to \(p\).
\end{proof}

\begin{lemma}\label{res:4.3}
Let \(a\) be a block of \(kX\) with defect group \(P\). Let \(U\) be
a capped endopermutation \(kP\)-module whose Dade class is torsion and
\(X\)-stable. Give \(B=\operatorname{End}_k(U)\otimes_k kXa\) the
diagonal \(P\)-interior structure. Let \(j\) be a primitive idempotent
of \(B^P\) with \(\brmap_P^B(j)\ne0\). Then \(A=jBj\) has a realization
in a group \(X'\) with
\(\nu(X')=\nu(X)\), where \(\nu(X)=|X/O_{p'}(X)|\).
\end{lemma}
\begin{proof}
Decompose \(U\) into indecomposables. By Higman's criterion the
projections onto summands of smaller vertex are relative traces from
proper subgroups of \(P\). Refine the resulting decomposition of
\(1\otimes a\) in the fixed algebra. After conjugation by a unit of \(B^P\)
we may assume \(j\leq e_0\otimes a\), where \(e_0\) projects onto a cap of \(U\). By Lemma~\ref{res:4.2} this cap occurs in \(W|_P\). Set
\(X'=K\rtimes X\) and let \(e\) be the block idempotent of \(W|_K\).
There is an \(X\)-graded algebra isomorphism
\[
 kX'e\longrightarrow\operatorname{End}_k(W)\otimes kX,\qquad
 ye\longmapsto\rho_W(y)\otimes yK.
\]
On each coset the map is the matrix representation of \(kKe\) followed
by multiplication by a unit. A \(P\)-linear isomorphism between the
chosen caps identifies their endomorphism algebras. Extending maps by
zero on the complements and tensoring with \(kXa\), we obtain an
idempotent \(j'\) in the block \(B'\) corresponding to \(1\otimes a\)
and a \(P\)-interior isomorphism \(jBj\simeq j'B'j'\).
Since \(j'(B')^Pj'\simeq jB^Pj\) is local, \(j'\) is primitive in
\((B')^P\). The inclusion \(jBj\to B\) sends the identity to \(j\), which
has nonzero Brauer image. Thus the identity has nonzero image in
\((jBj)(P)\) and hence in \((j'B'j')(P)\). The map
\(x\mapsto j'xj'\) splits the inclusion into \(B'\) for conjugation
by \(P\), so \(\brmap_P^{B'}(j')\ne0\).
Morita equivalence preserves the largest elementary divisor of the
Cartan matrix, namely \(|P|\). Thus \(P\) is a defect group of \(B'\)
and \(j'\) is a source idempotent. Finally \(X'/O_{p'}(X')\cong X/O_{p'}(X)\)
because \(K\) is a normal \(p'\)-subgroup.
\end{proof}

\begin{proposition}\label{res:4.4}
Let \(K\unlhd X\) and let \(a\) be a block of \(kX\) with defect
group \(P\) covering an \(X\)-stable block \(d\) of \(kK\) with central
defect group \(R\). Put \(B=\operatorname{End}_k(U)\otimes_k kXa\),
with the diagonal \(P\)-interior structure, where \(U\) is a capped
endopermutation \(kP\)-module with torsion, \(X\)-stable Dade class,
possibly \(U=k\).
For each primitive idempotent \(j\in B^P\) with \(\brmap_P^B(j)\ne0\),
\(A=jBj\) has a realization in a group \(X'\) satisfying
\[
 \nu(X')\leq |R|\,|X:KO_{p'}(X)|.
\]
\end{proposition}
\begin{proof}
We use the nilpotent extension theorem
\cite[Theorem~3.5 and Corollary~3.15]{r48} over \(k\) as in
Section~\ref{sec:intro}. For clarity, the fixed algebras of a group
algebra reduce onto the fixed algebras over \(k\) by orbit sums.
The same holds on each invariant block summand. Over the complete
coefficient ring the kernel of reduction is in the radical, so
primitive decompositions and conjugacy by fixed units lift. For
containment one lifts the smaller idempotent inside the algebra
cut out by the larger one. Locality is tested by the same Brauer
map after reduction. These observations allow us to specify the
local points over \(k\).

Decompose \(d\) into primitive idempotents in
\((kKd)^P\) and refine the decomposition in \((kXd)^P\).
After conjugation by a unit of the latter algebra, a source
idempotent \(i_a\) of \(a\) at \(P\) lies under a term \(j_0\) of
the first decomposition. Then \(\brmap_P(j_0)\ne0\). Extend its local
point to a maximal local pointed group on \(kKd\) for the extension.
Choose a representative \(h\) at its group \(P_0\geq P\).
By containment of pointed groups we may simultaneously conjugate
\(j_0\) and \(i_a\) by a unit of \((kKd)^P\) so that
\(i_a\leq j_0\leq h\). There is a finite central \(p'\)-extension
\(\Lambda\) of a group \(L_0\) in an exact sequence
\[
 1\longrightarrow R\longrightarrow L_0\longrightarrow X/K
 \longrightarrow1.
\]
Here \(R\) is central in \(K\) and its local point on \(kKd\)
is unique since \(d\) has central defect. Thus its stabilizer in
\(X\) is \(X\), and \(C_K(R)=K\). The extension category at \(R\)
in the proof of \cite[Theorem~3.5]{r48} therefore has automorphism
group \(X/K\), acting on \(R\) by the given conjugation action.
The image \(P_0/R\) is Sylow in \(X/K\) by the same theorem.
Consequently \(P_0\) identifies with a Sylow subgroup of \(\Lambda\). For a central character idempotent
\(e\) the extension theorem gives an isomorphism of \(P_0\)-interior
algebras
\[
 h(kXd)h\cong\operatorname{End}_k(V)\otimes k\Lambda e .
\]
Here \(V=hW\), where \(W\) is the unique simple \(kKd\)-module.
Since the defect group of \(d\) is central, \(d\) is nilpotent.
The matrix algebra in \cite[3.10--3.15]{r48} is the simple quotient
\(\operatorname{End}_k(W)\) of \(kKd\). The compatible action of
\(P_0\) on \(W\) is unique since the positive cohomology of \(P_0\)
with coefficients in \(k^\times\) vanishes. In the notation of
that paper, \(S_\gamma=h\operatorname{End}_k(W)h
=\operatorname{End}_k(hW)\). It is a Dade \(P_0\)-algebra whose
identity is primitive in its fixed algebra by
\cite[Proposition~3.11 and the proof of Corollary~3.15]{r48}. Here too the fixed algebra commutes
with reduction, by the invariant permutation basis. Thus \(hW\) is
indecomposable with vertex \(P_0\).

For completeness, the central extension of \(L_0\) by \(k^\times\)
in the extension theorem may be replaced by a finite central
\(p'\)-extension. Its cohomology class is annihilated by \(|L_0|\).
Taking \(|L_0|\)-th roots of the values of a cochain that trivializes
this power gives a cohomologous factor set with values in the roots
of unity. The splitting over \(P_0\) is unique, so the
\(P_0\)-interior structure is preserved.

The module \(W\) comes from the defect-zero block of \(K/R\). Its
idempotent has nonzero Brauer image for \(P_0\). Indeed the image of
\(\operatorname{Br}_{P_0}(d)\) under the quotient is nonzero by
nilpotence of the kernel, and a nonfixed \(P_0\)-orbit contributes zero
on a fixed coset. Lemma~\ref{res:4.1} gives torsion for \([V]\), since \(V\) is
a cap of \(W|_{P_0}\).

Let \(S\leq P_0\) and \(g\in\Lambda\) with \({}^g S\leq P_0\).
Restrict to the graph \(\{({}^gx,x)\mid x\in S\}\). The line \(kge\)
in \(k\Lambda e\) is a trivial summand, with complement given by the
other central cosets. Hence
\[
 \operatorname{Hom}_k\bigl(V|_S,\, (x\mapsto{}^gx)^*(V|_{{}^g S})\bigr)
\]
is a summand of \(kX\) on this graph, since multiplication on the
two sides by \(h\) is a \(P_0\times P_0\)-equivariant projection.
Here the star denotes pullback.
It is a permutation module of dimension prime to \(p\). Thus the Dade
classes agree. Its nonzero Brauer quotient also implies that the group
basis of \(kX\) has a fixed point, so the same conjugation on \(S\)
is induced in \(X\).

Refine \(1\otimes a\) using a primitive decomposition of \(a\) in
\((kXa)^P\). After conjugation by a unit of \(B^P\) we may assume that
\(j\leq 1\otimes i\) for a local term \(i\). Apply the construction of \(i_a\leq j_0\leq h\) to \(i_a=i\),
conjugating \(j\) by
\(1\otimes x\) whenever \(i\) is conjugated by \(x\). Tensoring the displayed isomorphism with \(\operatorname{End}_k(U)\)
gives the matrix factor \(\operatorname{End}_k(U\otimes V|_P)\).
The class of \(U\otimes V|_P\) is stable under all \(\Lambda\)-conjugations between subgroups
of \(P\) by the preceding paragraph. The idempotent \(h\) is full in
\(kKd\), since \(d\) has a single simple module. Thus the corresponding block \(a_\Lambda\) of \(\Lambda\) has
defect groups of order \(|P|\) by its Cartan matrix. The transferred
idempotent is primitive in the fixed algebra and remains local,
since multiplication on both sides by \(1\otimes h\) splits the
inclusion \(P\)-equivariantly. If \(\brmap_P(a_\Lambda)=0\), the
equivariant map \(z\mapsto 1\otimes z\) would give zero Brauer
image for \(1\otimes a_\Lambda\), contradicting this locality.
Hence \(P\) is a defect group of \(a_\Lambda\), and
Lemma~\ref{res:4.3} applies.

Finally \(C=O_{p'}(X)\) centralizes \(R=O_p(K)\). In \(L_0\) the
inverse image of \(KC/K\) has central Sylow subgroup \(R\). Its unique
Hall \(p'\)-subgroup is normal in \(L_0\). The inverse image of this
Hall subgroup in \(\Lambda\) is a normal \(p'\)-subgroup of index
\(|R|\,|X:KC|\), proving the bound.
\end{proof}

\section{A minimal counterexample}

A component of a finite group is a subnormal quasisimple subgroup.

\begin{proposition}\label{res:5.1}
Suppose some pair \((A,D)\) of a source algebra \(A=i(kGb)i\)
and a hyperfocal subalgebra \(D\) has no realization. For fixed \(p\)
choose such a pair minimizing lexicographically
\[
 (\nu(G),\eta(G),|G|)=
 \left(|G/O_{p'}(G)|,\ \sum_C v_p(|Z(C)|),\ |G|\right),
\]
where \(C\) runs over the components of \(G/O_{p'}(G)\).
Then there are a group \(Y\) with central cyclic \(Z=O_{p'}(Y)\)
and a block \(a\) of \(kY\) with the same defect group \(P\)
and hyperfocal subgroup \(Q\) as \(b\), with the following properties.

Put \(K_0=O_{p'}(G)\). There are a \(G\)-stable block \(d_0\) of
\(kK_0\) covered by \(b\), an epimorphism \(Y\to G/K_0\) with kernel \(Z\),
and a faithful linear character \(\lambda\) of \(Z\) whose central
idempotent \(e_\lambda\) satisfies \(ae_\lambda=a\). The two copies of \(P\) project injectively and
identically to \(G/K_0\). There is a \(G/K_0\)-graded isomorphism
\[
 kGd_0\cong\operatorname{End}_k(W)\otimes kYe_\lambda
\]
respecting the diagonal \(P\)-interior structure, where \(W\) is the
simple \(kK_0d_0\)-module with its compatible \(P\)-action.
For a source algebra \(A_0\) of \(a\) there exist an idempotent
\(t\in(\operatorname{End}_k(W)\otimes A_0)^P\) and an isomorphism
of \(P\)-interior algebras
\[
 A\cong t\bigl(\operatorname{End}_k(W)\otimes A_0\bigr)t .
\]
Let \(L_s\) be the components of \(Y\) and \(E(Y)=\prod_s L_s\).
The block \(a\) covers compatible blocks \(d_s\) of \(kL_s\)
with defect groups \(R_s\leq P\) such that
\(P\cap E(Y)=\prod_s R_s\) and \(R_s\nleq Z(L_s)\) for every \(s\).
At \(\prod_s R_s\) the chosen \(a\)-Brauer pair covers compatible
maximal local blocks of the \(d_s\) on their respective centralizers.
\end{proposition}
\begin{proof}
Whenever a group realizes \(A\), transport \(D\) by the same
\(P\)-interior isomorphism. It remains a hyperfocal subalgebra by
\eqref{hfgrade} and invariance of block fusion under such isomorphisms.

The second entry \(\eta(G)\) is needed only in Section~18.
A central \(p'\)-extension preserves the number of components and
the \(p\)-parts of their centres. Indeed the last derived subgroup
of the preimage of a component is a perfect central extension of it.
An element central modulo the kernel is central in this perfect
group, since commutation with it defines a homomorphism into the
central kernel. This also gives the inverse correspondence of components.

An unstable covered block of a normal subgroup gives a proper inertia
subgroup \(I\) realizing \(A\) by Fong--Reynolds correspondence as in
Section~3. We have \(\nu(I)\leq\nu(G)\), since
\(I\cap O_{p'}(G)\leq O_{p'}(I)\). Equality forces
\(IO_{p'}(G)=G\) and \(O_{p'}(I)=I\cap O_{p'}(G)\), so the two
quotients are isomorphic and \(\eta(I)=\eta(G)\). Thus the triple
strictly decreases, a contradiction. In particular \(d_0\) is stable.

Write \(kK_0d_0=\operatorname{End}_k(W)\). In each \(G/K_0\)-degree
choose a group unit and multiply it by a matrix implementing the inverse
of its conjugation. The resulting homogeneous units centralize the matrix
algebra and multiply up to scalars. The scalar factor set can be made
trivial on the image of \(P\), since \(k^\times\) is uniquely
\(p\)-divisible. Its class is killed by \(|G/K_0|\), so extraction of
roots of a trivializing cochain gives a finite root-valued factor set.
Use the subgroup of \(k^\times\) generated by its values as the central
kernel. This kernel \(Z\) is cyclic of order prime to \(p\) and its
tautological character \(\lambda\) is faithful. The extension splits
uniquely over the image of \(P\). Indeed the splitting exists by
coprimality and two splittings differ by a homomorphism \(P\to Z\).
The matrices left over on \(P\) give the compatible linear action
on \(W\), since they multiply exactly once this splitting is used.
This gives the specified diagonal action.
This proves the graded isomorphism, and \(Z=O_{p'}(Y)\) since
\(O_{p'}(G/K_0)=1\).

We compare fusion with this identification of \(P\). At \(U\leq P\)
the Brauer quotient of the graded isomorphism is
\[
 kC_G(U)\operatorname{Br}_U(d_0)
 \cong \operatorname{End}_k(W)(U)\otimes kC_Y(U)e_\lambda .
\]
The tensor product formula follows on permutation bases. The first
factor on the right is a nonzero matrix algebra, since \(kK_0d_0\)
is a Dade algebra of degree prime to \(p\). Thus primitive central
idempotents correspond, as do the images of \(b\) and its corresponding
block \(a\). At \(U=P\) this gives locality and the Cartan matrix gives
the defect order, so \(P\) is a defect group of \(a\). For
\(U\unlhd V\leq P\) these identifications commute with taking the Brauer
map for \(V/U\), by transitivity on permutation bases. In the product
testing the subpair relation the matrix identity maps to the matrix
identity. Taking normal steps therefore preserves all subpairs.

A transporter in \(G\) acts through a homogeneous unit
\(T\otimes ye_\lambda\). On the two Brauer quotients it induces the
matrix identification coming from \(T\) and conjugation by \(y\).
Indeed the prescribed conjugation on \(U\) occurs in \(Y\) by uniqueness
of the \(p\)-lift through the central \(p'\)-kernel. Comparing the two
factors on each \(u\in U\) then gives the intertwining relation on the
matrices. Conversely, given such a \(y\) with \({}^yU=V\leq P\),
lift its image in \(G/K_0\) to \(g\in G\). The groups \({}^gU\) and
\(V\) are complements to \(K_0\) in \(K_0V\). By Schur--Zassenhaus
we may multiply \(g\) on the left by an element of \(K_0\) to make
them equal. Projection forces the elementwise identification. Thus the
fusion systems on \(P\) coincide and have the same hyperfocal subgroup.
Refine \(1\otimes a\) in the second factor as in Proposition~\ref{res:4.4} to
obtain \(t\leq 1\otimes i_0\) and \(A_0=i_0(kYa)i_0\).
Conjugation by a fixed unit induces an inner automorphism on the
Brauer quotient and thus fixes each central block idempotent there.
Since \(\brmap_P(t)\ne0\) lies under \(1\otimes\brmap_P(i_0)\),
the maximal pair specified by \(i_0\) is exactly the one corresponding
to the original source idempotent. The class of \(W|_P\) is torsion by Lemma~\ref{res:4.1}
and \(Y\)-stable. Indeed for any transport by \(y\) between
subgroups of \(P\), the corrected lift \(g\) just constructed gives
an intertwining matrix \(T\) on \(W\) for precisely this transport.

If a covered normal block in \(Y\) has proper inertia group \(I\),
choose a compatible conjugate as in Section~3. Then \(PZ\leq I\) and
\(|I/Z|<\nu(G)\). Restrict the graded isomorphism to the inverse image
of \(I/Z\) in \(G\). Fong--Reynolds correspondence in \(Y\) preserves
\(A_0\) and the character of \(Z\). Tensor with the matrix factor and
let \(t'\) be the image of \(t\) under this identification. Multiplication
on both sides by \(t'\) gives a realization of \(A\) in the inverse
image of \(I/Z\), by the argument with the Brauer map and the Cartan
matrix in Lemma~\ref{res:4.3}. This contradicts minimality. Thus all
covered normal blocks in \(Y\) are stable.

We now choose the local blocks in the layer. Let \(d_E\) be the
invariant block of \(E(Y)\) covered by \(a\), and put \(D_E=P\cap E(Y)\).
It is a defect group of \(d_E\). The multiplication map
\[
 \pi_E:\prod_s L_s\longrightarrow E(Y)
\]
has central kernel and is injective on each coordinate. The block
above \(d_E\) with trivial character on the \(p'\)-part of the kernel
is a tensor product of blocks \(d_s\), by the central \(p\)-quotient
block correspondence. Uniqueness makes this family \(Y\)-equivariant.
In particular \(N_Y(L_s)\) stabilizes \(d_s\). Defect groups of the
tensor product are products, and they map onto defect groups below.
Thus, after conjugating in the layer, \(D_E=\pi_E(\widehat R)\)
where \(\widehat R=\prod_s R_s\) is the external direct product
of defect groups \(R_s\) of the \(d_s\). We identify each \(R_s\)
with its image in \(P\).

Write \(e\) for the block at \(D_E\) in the chosen maximal \(a\)-pair.
Since \(ad_E=a\), we have \(\brmap_{D_E}(d_E)e=e\). Choose a block
of \(C_{E(Y)}(D_E)\) in this Brauer image having nonzero product with
\(e\). To recover its factors observe that
\[
 \pi_E^{-1}\bigl(C_{E(Y)}(D_E)\bigr)=\prod_s C_{L_s}(R_s).
\]
Indeed the commutator of \(\prod_t x_t\) with \(r\in R_s\) is
\([x_s,r]\) in the embedded copy of \(L_s\). Hence the chosen
block comes from a tensor product of blocks \(f_s\) of
\(C_{L_s}(R_s)\). The equality of centralizers gives, on the group basis,
\[
 (\pi_E)_*\brmap_{\widehat R}\Bigl(\bigotimes_s d_s\Bigr)
             =\brmap_{D_E}(d_E).
\] Thus \(\brmap_{R_s}(d_s)f_s=f_s\) for
every \(s\), and \(e\prod_s f_s\ne0\). This gives the required
compatible maximal pairs.

If one component has central defect, the same is true throughout
its \(Y\)-orbit. The product \(K\) over that orbit therefore has
a stable covered block of defect \(R\leq Z(K)\), by the same
central product argument. Proposition~\ref{res:4.4} applied in \(Y\)
with \(U=W|_P\) gives
\[
 \nu(X')\leq |R|\,|Y:KZ|<|Y:Z|.
\]
Indeed \(K\cap Z\leq Z(K)\) has order prime to \(p\), so
\(|K:K\cap Z|\geq |R|\,|K:Z(K)|>|R|\). This contradicts minimality.
Moreover each simple factor of \(K/Z(K)\), for any component orbit
product \(K\), has order divisible by \(p\). Otherwise, on dividing
a component by the \(p'\)-part of its centre, we obtain a perfect central
extension of a \(p'\)-group by a \(p\)-group. Schur--Zassenhaus forces
this latter kernel to be trivial. The whole orbit product would then be
a normal \(p'\)-subgroup of \(Y\), hence central, which is impossible.
\end{proof}

\begin{proposition}\label{res:5.2}
For the minimal counterexample of Proposition~\ref{res:5.1},
some component \(L_s\) of \(Y\) has a covered block \(d_s\)
whose chosen defect group \(R_s\) is not contained in the
hyperfocal subgroup \(Q\) of \(a\).
\end{proposition}
\begin{proof}
Put \(K=E(Y)\) and \(V=O_p(Y)\). Every element of
\(C_Y((P\cap K)V)\) fixes each component, since an element of
\(R_s\setminus Z(L_s)\) cannot belong to another component. Let \(D_0\)
be the normal subgroup fixing every component and centralizing \(V\).
Its image in \(\prod_s\operatorname{Out}(L_s)\) is soluble by the
Schreier theorem. An element of the kernel can be adjusted by inner
automorphisms in the components to centralize \(K\), still centralizing
\(V\) because the layer centralizes the Fitting subgroup. It then
centralizes \(F^*(Y)=F(Y)E(Y)\), since \(O_{p'}(Y)\) is central.
If \(D_1\) denotes this kernel then
\(K\leq D_1\leq K C_Y(F^*(Y))\leq K F(Y)\), by the centralizer
theorem for the generalized Fitting subgroup. Hence \(D_1/K\)
is nilpotent.
Thus \(M=D_0KV\) has soluble quotient modulo \(K\). With \(B=KV\)
we have \(P\cap B=(P\cap K)V\), since \(V\leq P\). Proposition~\ref{res:3.1}
applies in \(Y\).

Suppose \(P\cap K\leq Q\). The resulting subgroup \(X\) of \(Y\)
realizes \(A_0\), so Section~\ref{sec:grading} and
Proposition~\ref{res:3.1} give
\[
 Q\leq P\cap O^p(X)\leq P\cap KO^p(X)=(P\cap K)Q=Q.
\] All inertia groups used contain
the central \(Z\) and retain the character \(\lambda\).
Lemma~\ref{normal} permits passage to \(PO^p(X)\), again preserving \(Z\), the
character and the source algebra. Renaming this group \(X\), we have
a map \(X\to P/Q\) restricting to the given quotient on \(P\). It
factors through \(X/Z\).

Take the preimage \(H_0\) of \(X/Z\) in \(G\). Restricting the graded
isomorphism of Proposition~\ref{res:5.1} gives
\[
 kH_0d_0\cong\operatorname{End}_k(W)\otimes kXe_\lambda .
\]
Let \(B_0\) be the source algebra of the corresponding block of \(X\)
and put \(B=\operatorname{End}_k(W)\otimes_k B_0\). If \(t'\) is the
image of \(t\), then \(t'Bt'\simeq A\) as \(P\)-interior algebras.
Since \(A^P\) is local, \(t'\) is primitive in the fixed algebra.
The \(P\)-equivariant retraction \(x\mapsto t'xt'\) from \(kH_0d_0\)
shows that \(\brmap_P(t')\ne0\). The \(H_0\)-block has the same Cartan matrix as
the \(X\)-block, hence defect group order \(|P|\). This proves that the
idempotent is a source idempotent at \(P\). The map
\(H_0\to X/Z\to P/Q\) gives \(P\cap O^p(H_0)\leq Q\), with equality
by Section~\ref{sec:grading}. The field case of Theorem~\ref{criterion}
now gives a realization of \((A,D)\), a contradiction.
Thus \(\prod_s R_s=P\cap K\nleq Q\).
\end{proof}

\begin{lemma}\label{res:5.3}
Let \((A,D)\) and the block \(a\) of \(kY\) be as in
Proposition~\ref{res:5.1}. Let \(Z=O_{p'}(Y)\leq M<Y\) and let
\(\rho:X\to M\) be onto with \(p'\)-kernel. Suppose a Morita
bimodule \(B\) between \(kYa\) and a block \(kXf\) is a summand of a
permutation module \(k\Omega\) admitting a \(Y\times X\)-equivariant
map \(\Omega\to Y\), where \((y,x)u=yu\rho(x)^{-1}\).
Then \((A,D)\) has a realization.
\end{lemma}
\begin{proof}
Let \(P\) be the common defect group and \(A_0=i_0(kYa)i_0\)
the source algebra of \(a\) in Proposition~\ref{res:5.1}.
The \(P\times X\)-module \(i_0B\) is
indecomposable, since the equivalence takes \(i_0kY\) to \(i_0B\)
and \((i_0kYi_0)^P\) is local. A vertex projects onto \(P\).
Otherwise relative projectivity for \(P_1\times X\), \(P_1<P\),
would pass under the inverse equivalence to relative projectivity of
\(i_0kY\) for \(P_1\times Y\), since tensoring on the right commutes
with induction on the left. This contradicts
\(\operatorname{Br}_{\Delta P}(i_0kY)\ne0\) by the Mackey formula.

Write \(D_0\) for this vertex. As \(i_0B\) is a summand of the
restricted permutation module, its Brauer quotient at \(D_0\) is
nonzero. The Brauer quotient of a permutation module has the fixed
points of the underlying set as a basis. Thus the vertex fixes a point. If its image is \(y\),
every \((u,x)\) in the vertex satisfies \(u=y\rho(x)y^{-1}\).
The \(p'\)-kernel condition makes the projection onto \(P\) injective,
and projection onto \(X\) is injective by the same displayed relation.
Thus the vertex is the graph of an injection \(\psi:P\to X\).
As a trivial source module \(i_0B\) is a summand of the permutation
module on cosets of this graph, namely \(kX\) with left action through
\(\psi\). Hence \(i_0B\cong jkX\) for a primitive
\(j\in(kXf)^{\psi(P)}\). Its Brauer image is nonzero by the graph
Brauer quotient. More explicitly, the graph acts on \(kX\) by conjugation through
\(\psi(P)\), and the projection onto \(jkX\) induces multiplication
by \(\operatorname{Br}_{\psi(P)}(j)\) on its Brauer quotient.
The largest elementary divisor of the Cartan matrix is \(|P|\)
on either side. Thus locality at \(\psi(P)\) makes \(j\) a source
idempotent. Taking endomorphisms on the right gives
\[
 A_0\cong jkXj,\qquad ui_0\longmapsto\psi(u)j .
\]

Recall that \(A=i(kGb)i\) and \(K_0=O_{p'}(G)\).
Identify \(Y/Z=G/K_0\) as in Proposition~\ref{res:5.1} and form
\[
 G_1=\{(g,x)\in G\times X\mid gK_0=y\rho(x)y^{-1}Z\}.
\]
If \(gd_0\) has image \(T_{g,v}\otimes ve_\lambda\) in
Proposition~\ref{res:5.1}, where \(v=y\rho(x)y^{-1}\), the assignment
\[
 (g,x)d_0\longmapsto T_{g,v}\otimes x
\]
gives \(kG_1d_0\cong\operatorname{End}_k(W)\otimes kX\).
Multiplication follows from that in the original graded algebra since
\(x\mapsto v\) is a homomorphism. Each \(x\)-component maps bijectively
to the indicated matrix space. The embedding \(u\mapsto(u,\psi(u))\)
restores the original diagonal action. Let \(t'\) be the image of \(t\).
As in Lemma~\ref{res:4.3}, the Brauer map and the Cartan matrix show
that \(t'\) is a source idempotent, with source algebra isomorphic
to \(A\). Finally \(\nu(G_1)\leq |M/Z|<\nu(G)\), since the kernel of \(G_1\to M/Z\)
is a \(p'\)-group. Minimality proves the assertion.
\end{proof}

\begin{lemma}\label{res:5.4}
Let \(K\unlhd Y\), \(J\unlhd X\) and identify \(Y/K=X/J=T\).
Let \(e,f\) be invariant sums of block idempotents of \(kK,kJ\),
respectively. If a Morita bimodule \(V\) between \(kKe\) and \(kJf\)
extends to \(Y\times_T X=\{(y,x)\mid yK=xJ\}\), then
\(\operatorname{Ind}_{Y\times_T X}^{Y\times X}V\) induces a Morita
equivalence between \(kYe\) and \(kXf\).
\end{lemma}
\begin{proof}
By choosing cosets on the two sides, the induced bimodule is
\(kY\otimes_{kK}V\) on the left and \(V\otimes_{kJ}kX\) on the right.
Tensor it over \(kX\) with the analogous construction for \(V^\vee\),
where \(((x,y)\alpha)(v)=\alpha((y,x)^{-1}v)\).
The component of degree one is \(V\otimes_{kJ}V^\vee\). Indeed tensors
of degrees \(t,t^{-1}\) can be moved to degree one in both factors
by a group unit of degree \(t\). Changing that unit amounts precisely
to balancing over \(kJ\). Explicitly, evaluation in degree one is
\[
 V\otimes_{kJ}V^\vee\longrightarrow kK,\qquad
 v\otimes\alpha\longmapsto
 \sum_{g\in K}\alpha(g^{-1}v)g .
\]
The coefficient-of-identity trace identifies \(V^\vee\) with
\(\operatorname{Hom}_{kK}(V,kK)\) by this formula. Thus this is the
Morita evaluation onto the prescribed summand of \(kK\). It is
balanced over \(kJ\), and reindexing the sum by \(g\mapsto ygy^{-1}\)
shows that simultaneous transport by \((y,x)\in Y\times_T X\)
induces conjugation by \(y\). Translating on the left by group
units therefore gives an isomorphism in each degree respecting both
actions. Exchanging the groups gives the other evaluation.
No division by \(|T|\) is involved.
\end{proof}

\section{Descent to a Levi normalizer}\label{sec:levi}

We treat all components in one orbit simultaneously. The reduction
uses a Morita bimodule with a prescribed action of the stabilizer.
When the full dual centralizer lies in the Levi and the stabilizer
fixes a parabolic, the variety itself gives this action. This applies
to the exceptional isogenies in Proposition~\ref{res:6.3}. In the
general case we allow an extension with \(p'\)-kernel. For the
extension problem in type \(D\) see \cite{r49}.

\subsection{The comparison operators}
A semisimple element \(s\) is \emph{isolated} if
\(C_{\mathbf G^*}^{\circ}(s)\) lies in no proper Levi subgroup of
\(\mathbf G^*\). Equivalently, the connected centre of this centralizer
is central in \(\mathbf G^*\). The parameter of a block is the rational
semisimple \(p'\)-class indexing the Brou\'e--Michel idempotent containing
it. When cohomology is first taken over a finite splitting field, we
extend scalars to \(k\).

In Lemmas~\ref{res:6.1} and~\ref{res:6.2} let \(L=\mathbf G^F\), where
\(\mathbf G\) is connected reductive in characteristic \(r\ne p\)
and a power of \(F\) is Frobenius. The map \(F\) may permute the
simple factors. For a semisimple \(p'\)-element
\(s\in(\mathbf G^*)^{F^*}\) take an \(F\)-stable Levi \(\mathbf J\)
dual to \(\mathbf J^*=C_{\mathbf G^*}(Z^\circ(C^\circ_{\mathbf G^*}(s)))\).
Put
\[
 J_0=\mathbf J^F,\qquad E=e_s^{J_0},\qquad J_1=N_L(\mathbf J,E).
\]
Choose a parabolic \(\mathbf J\mathbf V\) with unipotent radical
\(\mathbf V\), not necessarily \(F\)-stable.

Write \(\operatorname{Int}(J_i)\) for the image of \(J_i\) acting on
\(L\) by conjugation. Let \(\operatorname{Int}(J_1)\leq U\leq\operatorname{Aut}(L)\).
Assume its action lifts to algebraic automorphisms of \(\mathbf G\)
commuting with \(F\), preserving \((\mathbf J,E)\) and acting by
the prescribed conjugations for \(J_1\). Suppose
\(U_0=\operatorname{Stab}_U(\mathbf V)\) has \(p'\)-index in \(U\)
and that one of the following holds.
\begin{enumerate}[label=\textup{(\roman*)},leftmargin=2em,itemsep=1pt,topsep=3pt]
\item \(C_{\mathbf G^*}(s)\leq\mathbf J^*\) and \(U_0=U\).
\item The action extends to a regular embedding
\(\mathbf G\subseteq\widetilde{\mathbf G}\), commuting with the
extended endomorphism \(F\) and with the same prescribed inner
actions.
\end{enumerate}
\begin{lemma}\label{res:6.1}
Under \textup{(i)} or \textup{(ii)}, put \(d_{\mathbf V}=\dim Y_{\mathbf V}\), where
\[
 Y_{\mathbf V}=\{g\mathbf V\in\mathbf G/\mathbf V\mid
 g^{-1}F(g)\in\mathbf V F(\mathbf V)\}.
\]
Let \(M=H_c^{d_{\mathbf V}}(Y_{\mathbf V},k)E\).
There are an extension
\(U^\sharp\to U\) with finite abelian \(p'\)-kernel, split over \(U_0\),
and an action \(\beta\) of \(U^\sharp\) on \(M\), geometric on
the specified lift of \(U_0\), such that
\(\beta_h(gxj)={}^ug\,\beta_h(x)\,{}^uj\) for \(x\in M\), \(g\in L\),
\(j\in J_0\) and \(h\) over \(u\in U\). Put \(J^\sharp=J_1\times_U U^\sharp\),
where \(J_1\to U\) is conjugation. The action
\[
 x\cdot(n,h)=\beta_h^{-1}(nx)\qquad ((n,h)\in J^\sharp)
\]
makes \(M\) a Morita bimodule between \(kLe_s^L\) and a central
summand of \(kJ^\sharp\). In case \textup{(i)} one may take
\(U^\sharp=U\) and \(J^\sharp=J_0\).
\end{lemma}
\begin{proof}
Put \(B=kJ_0E\). The variety \(Y_{\mathbf V}\) has left and
right actions of \(L\) and \(J_0\), respectively.
The description of the rational normalizer in \cite[\S\,7.A, (7.1)]{r8}
gives
\[
 J_1/J_0\simeq C_{\mathbf G^*}(s)^{F^*}/C_{\mathbf J^*}(s)^{F^*}.
\]
Indeed a relative normalizer element on the dual side stabilizes
the \((\mathbf J^*)^{F^*}\)-class of \(s\) precisely when a
representative can be chosen to centralize \(s\). In particular
\(J_1=J_0\) if \(C_{\mathbf G^*}(s)\leq\mathbf J^*\).

In case (i), \(U\) acts on \(Y_{\mathbf V}\) by
\(g\mathbf V\mapsto u(g)\mathbf V\). Since \(E\) is fixed, this
induces the required action on \(M\). For \(j\in J_0\) the action
of \(\operatorname{Int}(j)\) is \(x\mapsto jxj^{-1}\). The formula
for \(x\cdot(j,\operatorname{Int}(j))\) therefore gives \(xj\).
As \(J_1=J_0\), the assertion follows from the Bonnaf\'e--Rouquier
equivalence \cite[Theorem~B$'$]{r10}.

Assume (ii). For \(u\in U\) let \(\alpha_u=\Theta_{\mathbf V,u\mathbf V}\circ u\),
using the comparison from the second radical to the first in
\cite[Corollary 6.5, Remark 6.7 and Example 6.8]{r8}. The connected
centralizer condition suffices and the two dimensions agree. We
record two functorialities.

Write \(\widetilde L=\widetilde{\mathbf G}^F\),
\(\widetilde J_0=(\mathbf J Z(\widetilde{\mathbf G}))^F\) and
\(\Theta=\widetilde L/L=\widetilde J_0/J_0\). Make the comparisons
first in the larger group on the sum \(E\) of lifted series
idempotents in \cite[Lemma 7.4]{r8}. In a configuration of successive
radicals \(\mathbf V_i\), the conditions
\(g_i^{-1}g_{i+1}\in\mathbf V_i\mathbf V_{i+1}\), with
\(g_{j+1}=F(g_1)\) at the last position, imply that the images of
all \(g_i\) in the quotient torus coincide and are \(F\)-fixed.
Hence the configuration is a disjoint union of open and closed pieces
indexed by \(\Theta\). Cyclic shift and deletion of a position preserve
the index. The restriction and trace maps defining the comparisons
preserve it as they operate on these pieces. The sum \(E\) has degree
one, even though individual lifted idempotents need not. Every map
inverted on this sum is invertible by the connected centralizer
condition for the lifts, and its inverse also preserves the grading.

Simultaneous algebraic transport commutes with the same maps by base
change for restriction and for the trace of the affine space fibres.
The trace uses the canonical top compactly supported class with
its Tate twist, preserved by isomorphisms. The two deletion maps
in the comparison have the same relative dimension, since cyclic
shift preserves dimension and \(d_{u\mathbf V}=d_{\mathbf V}\).
Their twists therefore cancel.
Restricting to the component of degree one gives the operators on
\(M\). For \(h\in U_0\) the comparison for two equal radicals is
the identity, so \(\alpha_h=h\) on \(M\). Naturality under \(h\)
gives
\[
 h\Theta_{\mathbf V,u\mathbf V}h^{-1}
     =\Theta_{\mathbf V,hu\mathbf V}.
\]
It follows that \(\alpha_{hu}=\alpha_h\alpha_u\). On the other hand
\(uh\mathbf V=u\mathbf V\), so \(\alpha_{uh}=\alpha_u\alpha_h\).
In particular, for \(j\in J_0\) we have
\(\alpha_{\operatorname{Int}(j)}(x)=jxj^{-1}\).
These identities use only transport by an automorphism fixing
\(\mathbf V\). Transitivity of comparison for three varying radicals
can fail \cite[Remark~6.10]{r8}.

\smallskip\noindent\emph{The endomorphism algebra.}
For \(n\in J_1\) put \(T_n(x)=\alpha_{\operatorname{Int}(n)}^{-1}(nx)\).
With right operator multiplication we claim
\[
 \operatorname{End}_{kL}(M)^{\mathrm{op}}=
 \bigoplus_{nJ_0\in J_1/J_0} BT_n . \tag{6.1}\label{eq:6.1}
\]
As a left \(k\widetilde L\)-module,
\(\widetilde M=H_c^{d_{\mathbf V}}(Y_{\mathbf V}^{\widetilde{\mathbf G}},k)E\)
identifies with \(\operatorname{Ind}_L^{\widetilde L}M\)
by \(g\otimes m\mapsto gm\), respecting the coset grading.
By \cite[Lemma 7.4]{r8} the lifts of the right series over any one
left series form a free transitive \(J_1/J_0\)-set. The full dual
centralizer of each lift lies in the dual Levi by connectedness of
semisimple centralizers on the dual side of the regular embedding.
By \cite[Theorem~B$'$]{r10} the cohomology for each right series
is concentrated in degree \(d_{\mathbf V}\) and gives a Morita
equivalence with the corresponding left series. Thus its left
endomorphisms are exactly the right multiplications from that
summand of \(k\widetilde J_0 E\).
There are no homomorphisms between distinct left series. By
right equivariance of comparison the lifted \(T_n\) are invertible
left-linear maps. More precisely, if \(f\) is a right series
idempotent, then \(T_n(xf)=T_n(x)\,{}^{n^{-1}}\!f\).
Together with the diagonal endomorphism algebras, these maps give
all homomorphisms between summands belonging to the same left series.
The matrix entries in each row form a direct sum. This proves the larger version of \eqref{eq:6.1}.

Taking degree-preserving maps now gives \eqref{eq:6.1}. Indeed a left-linear
endomorphism of the induced module preserving coset degrees is
determined freely by its restriction to degree one. Each \(T_n\)
preserves degrees and a homogeneous coefficient shifts them by its
own degree. Moreover \(M\) is a projective generator on the left. The larger
module generates the indicated sum of left series and restricts to
copies of \(M\) by right translation by \(\widetilde J_0\).
Restriction preserves projectivity, and the restriction of the
corresponding regular summand contains \(kLe_s^L\).

\smallskip\noindent\emph{The factor set.}
On the larger module \(\alpha_u\) sends the component of
degree \(\theta\in\Theta\) to the one of degree \(u(\theta)\).
Thus \(\alpha_u\alpha_v\alpha_{uv}^{-1}\) preserves degrees and
commutes with both group actions. It preserves each right lifted series. The
Morita equivalence on each summand identifies it with right
multiplication by a central unit of \(k\widetilde J_0E\). Faithfulness
and the grading place this unit in \(Z(B)^\times\). Writing \(R_z\)
for right multiplication gives
\[
 \alpha_u\alpha_v=R_{c(\bar u,\bar v)^{-1}}\alpha_{uv},\qquad
 c\in Z^2(\Delta,Z(B)^\times),\qquad
 \Delta=U/\operatorname{Int}(J_0).
\]
Indeed associativity gives the cocycle identity with the induced
action on \(Z(B)^\times\). To see that the factor set descends to \(\Delta\), first regard it
as a cocycle on \(U\). The two formulas for \(h\in U_0\) give value
one whenever either argument belongs to \(U_0\). Put
\(D_0=\operatorname{Int}(J_0)\unlhd U\). For \(d\in D_0\) the
cocycle identity gives \(c(u,vd)=c(u,v)\) and
\(c(ud,v)=c(u,dv)=c(u,v)\), since \(dv\in vD_0\).
Here \(D_0\) acts trivially on the coefficients. Thus the cocycle
on \(\Delta\) has value one when either argument lies in
\(\Delta_0=U_0/D_0\).

Put \(m=[\Delta:\Delta_0]\) and
\(b(x)=\prod_{z\Delta_0\in\Delta/\Delta_0}c(x,z)\). The cocycle
identity gives \(c(x,zh)=c(x,z)\) for \(h\in\Delta_0\).
Multiplying
\(c(x,y)c(xy,z)={}^{x}c(y,z)c(x,yz)\) over the cosets and using the
permutation \(z\Delta_0\mapsto yz\Delta_0\) gives \(\delta b=c^m\).
Choose \(w(x)^m=b(x)\), with \(w=1\) on \(\Delta_0\). This is possible
on residue fields by algebraic closedness and on
\(1+\operatorname{rad}Z(B)\) by unique \(m\)-divisibility.
No compatibility between these roots is needed. Since
\((\delta w)^m=\delta b=c^m\), the cocycle \(a=c/(\delta w)\)
has values in
\[
 T=Z(B)^\times[m]=\prod_{f\in\Pi}\mu_m ,
\]
where \(\Pi\) is the set of blocks of \(B\). Inflate \(a\) to \(U\)
and put \(U^\sharp=T\times_a U\). With the product
\((z,u)(z',v)=(z\,{}^uz'\,a(\bar u,\bar v),uv)\), substitution gives
an action \(\beta_{(z,u)}=R_{z^{-1}w(\bar u)}\alpha_u\).
The section over \(U_0\) is \(u\mapsto(1,u)\).

The right action in the statement is associative by semilinearity.
On \(J_0\), lifted by \(j\mapsto(j,(1,\operatorname{Int}(j)))\),
it is the original right action. On \(T\) it is right multiplication
by \(z\). Hence the idempotent
\[
 \eta=\sum_{f\in\Pi}e_{\chi_f}^{T}f,\qquad \chi_f(z)=z_f,
\]
acts as the identity. It is central in \(kJ^\sharp\) because
conjugation permutes the matched factors together. The summand
\(k(T\times J_0)\eta\) maps isomorphically to \(B\), and each remaining
coset maps onto the corresponding term of \eqref{eq:6.1} by a unit times
\(T_n\). This identifies \(kJ^\sharp\eta\) with the opposite
endomorphism algebra and proves the claim.
\end{proof}

\subsection{The source of the comparison bimodule}
\begin{lemma}\label{res:6.2}
Under the hypotheses of Lemma~\ref{res:6.1}, let \(d\) be a
\(U\)-invariant block of \(kLe_s^L\). There are an extension
\(U'\to U\) with finite \(p'\)-kernel and a Morita bimodule \(X'\)
from \(kLd\) to a block of \(kJ'\), where \(J'=J_1\times_U U'\).
An action \(\beta'\) of \(U'\) on \(X'\) gives the right action
\(x\cdot(n,h)=(\beta'_h)^{-1}(nx)\).
As an \(L\rtimes U'\)-module, \(X'\) is a summand of a permutation
module on a set mapping equivariantly to \(L\), with
\((g,h)y=g\,{}^uy\) for \(h\) over \(u\in U\).
\end{lemma}
\begin{proof}
Take the cohomology bimodule \(M\) and the extension
\(U^\sharp\to U\) of Lemma~\ref{res:6.1}. Set \(X=dM\),
\(\Gamma=L\rtimes U^\sharp\) and \(\Gamma_0=L\rtimes U_0\),
using the given section over \(U_0\). Any
\(\Gamma\)-endomorphism of \(X\) commutes with the right action by the
formula in that lemma. Since \(X\) induces a Morita equivalence between two blocks,
its bimodule endomorphism ring is local. Thus \(X\) is indecomposable
over \(\Gamma\).

Put \(\mathbf H=\mathbf G\rtimes U_0\) and
\(\mathbf D=\mathbf J\rtimes U_0\), with \(F\) acting trivially
on \(U_0\). Then \(\mathbf D\) is a Levi complement in
\((\mathbf J\mathbf V)\rtimes U_0\). Write \(\widehat C\) for
Rickard's complex of \(p\)-permutation modules for
\(Y_{\mathbf V}^{\mathbf H}\) \cite[\S\,2.C]{r8}. We restrict the
action to \(\Gamma_0\) by
\[
 (x,u)\longmapsto ((x,u),(1,u))
       \quad\text{in }\mathbf H^F\times\mathbf D^F ,
\]
with inverse right action. The open and closed piece represented
by elements of \(\mathbf G\) is \(Y_{\mathbf V}\)
\cite[(3.1)]{r8}. It is stable under \(\Gamma_0\), left \(L\)
and right \(J_0\). Since \(d,E\) are \(U_0\)-invariant they are
central idempotents in the respective disconnected group algebras.
The complex \(C\) of this piece projected by \(d\) and \(E\) is
therefore a direct summand of
\(\operatorname{Res}_{\Gamma_0}(d\widehat C E)\).
Since \(C^\circ_{\mathbf G^*}(s)\leq\mathbf J^*\), its cohomology
is concentrated in degree \(d_{\mathbf V}\)
\cite[Corollary~10.9 and Lemma~11.6]{r10}. There it is \(X\)
with the stated \(\Gamma_0\)-action by Lemma~\ref{res:6.1}.

Let \(S\leq\Gamma_0\) be a \(p\)-subgroup for which the Brauer
complex of \(C\) is not contractible. By the fixed point formula
\cite[\S\,2.C]{r8}, \(S\) fixes a point \(y\mathbf V\) with
\(y\in\mathbf G\). Write \(A\) for its image
in \(U_0\). In \(\mathbf G\rtimes U_0\) we have
\(y^{-1}Sy\leq\mathbf V\rtimes A\), and projection onto \(A\)
is injective since \(r\ne p\). As in \cite[Lemma~3.7]{r8}, we
can replace \(y\) by \(yv\), with \(v\in\mathbf V\), so that
\(y^{-1}Sy=A\). Indeed, both complements lie in a finite subgroup
\(\mathbf V^{F^m}\rtimes A\) for a sufficiently divisible \(m\),
and are conjugate by \(\mathbf V^{F^m}\).

For each \(a\in A\), the element \(yay^{-1}\) is \(F\)-fixed.
Consequently
\[
 y^{-1}F(y)\in(\mathbf V F(\mathbf V))^A
 =\mathbf V^A F(\mathbf V^A)\subseteq C_{\mathbf G}(A)^\circ
\]
by \cite[Proposition~3.4]{r8}. Lang's theorem gives
\(z\in C_{\mathbf G}(A)^\circ\) with \(y^{-1}F(y)=z^{-1}F(z)\).
Then \(yz^{-1}\in L\) and \((yz^{-1})^{-1}S(yz^{-1})=A\).
Thus the conjugating element lies in \(L\), as required.

Let \(A\leq U_0\) be a \(p\)-subgroup. Its image under the
displayed embedding is diagonal. We now forget the centralizer
actions. By \cite[Proposition~3.4(e)]{r8}, in the homotopy category
\(\operatorname{Br}_A(C)\) is a direct summand of
\[
 \brmap_A(d)\,
 G\Gamma_c\bigl(Y^{C_{\mathbf H}(A)}_{\mathbf V^A},k\bigr)\,
 \brmap_A(E).
\]
Here \(G\Gamma_c\) denotes the complex of \cite[\S\,2.C]{r8}.
The two projections induce multiplication by the indicated
Brauer images, since the nontrivial \(A\)-orbits of group
elements give proper relative traces.

A series idempotent for a disconnected group is the sum of the
distinct conjugates of the corresponding idempotent for its
identity component \cite[Lemma~2.17]{rRuh}. In particular \(E\)
is itself a series idempotent for \(\mathbf D^F\). Its series
is regular for \((\mathbf G,\mathbf J)\), since
\(C^\circ_{\mathbf G^*}(s)\leq\mathbf J^*\)
\cite[Lemma~11.6]{r10}. By \cite[Proposition~4.11 and
Theorem~4.14]{r8}, \(\brmap_A(E)\) is a sum of series idempotents
regular for \((C_{\mathbf H}(A)^\circ,C_{\mathbf D}(A)^\circ)\).
By \cite[(3.1)]{r8} the fixed variety is a disjoint union of
translates of the variety for the identity component, compatibly
with the right action of \((C_{\mathbf D}(A)^\circ)^F\).
On each translate we may therefore apply
\cite[Corollary~10.9 and Lemma~11.6]{r10} to the connected series
in this sum. Thus \(\operatorname{Br}_A(C)\) has zero cohomology
outside degree
\[
 h(A)=\dim \mathbf V^A-\dim(\mathbf V\cap F(\mathbf V))^A
     =\dim\bigl(\operatorname{Lie}\mathbf V/
             \operatorname{Lie}(\mathbf V\cap F(\mathbf V))\bigr)^A .
\]
Indeed \(F(\mathbf V^A)=F(\mathbf V)^A\) on geometric points.
The intersection is smooth, being a product of common root groups.
Since \(r\nmid |A|\), the fixed loci are smooth and taking
\(A\)-fixed points on tangent spaces is exact.

At \(A=1\) we have \(h(1)=d_{\mathbf V}\).
The endomorphism complex \(C\otimes C^\vee\) consequently has Brauer
cohomology concentrated in degree zero, since the Brauer construction
commutes with tensor products and duals of permutation modules.
By \cite[Lemma A.3]{r8} it is homotopy equivalent to
\(\operatorname{End}_k(X)\) in degree zero. Thus this module is
\(p\)-permutation. Its Brauer quotients vanish away from subgroups of
conjugates of \(U_0\), so its vertices belong to this family. The maps \(x\mapsto 1_X\otimes x\) and
\(f\otimes x\mapsto f(x)\) exhibit \(X\) as a summand of
\(\operatorname{End}_k(X)\otimes X\), giving the same relative
projectivity for \(X\). Both conclusions pass from \(\Gamma_0\) to
\(\Gamma\) by restriction and induction since the index is prime to
\(p\). Choose a vertex \(R\leq U_0\) of \(X\). Then \(X|_R\) is endopermutation
and contains a source of vertex \(R\), so it is capped. Its class
\(v\) is \(U^\sharp\)-stable by the action on \(X\).

We prove that \(2v=0\). Since \(r\nmid |R|\), the Brauer character
of \(R\) on
\(\operatorname{Lie}\mathbf V/\operatorname{Lie}(\mathbf V\cap F\mathbf V)\)
is an ordinary character of \(R\). Choose a complex representation
affording it. For each \(A\le R\), the multiplicity of the trivial
character on restriction to \(A\) is \(h(A)\). Let \(S\) be the
augmented simplicial cochain complex over \(k\) computing the reduced
cohomology of the one-point compactification of the underlying real space.
For an equivariant triangulation, take the boundary of an invariant
full-dimensional convex polytope containing zero in its interior in
the real representation plus a trivial real line. Radial projection
and stereographic projection give the required sphere. Barycentric
subdivision makes simplex stabilizers act pointwise and the ordering
by face dimension gives permutation bases.

For \(A\le R\) the Brauer complex of \(S\) is the reduced cochain
complex of the fixed sphere. Its cohomology lies in degree \(2h(A)\),
also when this sphere is \(S^0\). The top cohomology at \(A=1\)
is trivial as an \(R\)-module by the complex orientation. Consequently
\[
  (C|_R)^{\otimes 2}\otimes_k S^\vee
\]
has Brauer cohomology zero outside degree \(2h(A)-2h(A)=0\) at
every subgroup \(A\), by the K\"unneth formula. This includes the
case in which the first factor has zero Brauer cohomology.
By \cite[Lemma A.3]{r8} the complex is homotopy equivalent to its
degree-zero cohomology \((X|_R)^{\otimes 2}\). This module is a
summand of the degree-zero term and is therefore permutation, since
\(R\) is a \(p\)-group. Its Dade class is \(2v\), as required.

Apply Lemma~\ref{res:4.2} to \(U^\sharp\) at \(R\), obtaining \(K,W\). Set
\(U'=K\rtimes U^\sharp\) and \(X'=X\otimes W^\vee\). The matrix
isomorphism of Lemma~\ref{res:4.3} for \(J'=K\rtimes J^\sharp\) gives the
asserted Morita bimodule. Indeed \(h\in U'\) acts by \(\beta_{\bar h}\)
on \(X\), where \(\bar h\) is its image in \(U^\sharp\), and
contragrediently on \(W^\vee\). For the right action its inverse
acts on the second factor by multiplication of a row vector by
\(\rho_W(h)\), exactly the required matrix factor.

Put \(N=(X|_R)\otimes(W|_R)^\vee\). Its Dade class is \(v-v=0\),
so \(N\) contains \(k\) as a summand. Thus \(N\) is a summand of
its permutation endomorphism module \(N\otimes N^\vee\), and hence
is permutation since \(R\) is a \(p\)-group. By relative projectivity
and the tensor identity, \(X'|_\Gamma\) is a summand of
\(\operatorname{Ind}_R^\Gamma N\). As
\(\Gamma'=L\rtimes U'\) contains \(\Gamma\) with index \(|K|\)
prime to \(p\), \(X'\) is a summand of
\(\operatorname{Ind}_R^{\Gamma'}N\). Each transitive set here has
the form \(\Gamma'/B_0\) with \(B_0\leq R\). The map
\(gB_0\mapsto g\cdot 1\) is well defined since \(R\leq U_0\)
fixes \(1\in L\).
\end{proof}

\subsection{The stabilizer in the original group}
\begin{proposition}\label{res:6.3}
Let \(a\) be the block of \(kY\) in Proposition~\ref{res:5.1} and
\(K\) the product of the \(Y\)-conjugates of a component \(L_1\).
Suppose \(L_1\) is a central quotient
of a standard simply connected group \(L=\mathbf G^F\) of Lie type
in characteristic \(r\ne p\). Suppose the action of \(N_Y(L_1)\)
on \(L_1\) lifts to standard automorphisms of \(L\).
Let \(d\) be the block of \(kL\) above the block of \(kL_1\)
covered by \(a\), chosen with trivial character on the \(p'\)-part
of the kernel. Then the parameter of \(d\) is isolated.
\end{proposition}
\begin{proof}
Suppose that the parameter is not isolated. The stabilizer of the
chosen component induces a group \(\Gamma\) of automorphisms of
\(L\) containing \(\operatorname{Int}(L)\). Indeed the lifts are
unique, since two lifts of the same automorphism differ by a
homomorphism from the perfect group \(L\) to the central kernel.
By the proof of Proposition~\ref{res:5.1} the block of \(K\)
covered by \(a\) is \(Y\)-stable. Its component blocks are
therefore permuted with the components. The lift \(d\) of the
chosen component block is specified by the
trivial character on the \(p'\)-part of the covering kernel and
the central \(p\)-quotient correspondence. Thus \(\Gamma\) fixes
\(d\) and hence its series idempotent.

\smallskip\noindent\emph{The action on a product of algebraic groups.}
To apply Lemmas~\ref{res:6.1} and~\ref{res:6.2} we first realize
the standard automorphisms of \(L\) by algebraic automorphisms
commuting with a common endomorphism. We use the decomposition
of the standard automorphism group into the inner-diagonal group
and its complement generated by field and graph automorphisms
\cite[Theorems~2.5.12 and~2.5.14]{r25}, \cite{r55}.

Call the cases \((B_2,2),(F_4,2),(G_2,3)\), where the second
entry is \(r\), exceptional. We treat both split and twisted
groups in these cases. In all other cases write \(F=\gamma F_r^a\)
with \(\gamma\) a pinned diagram automorphism. On \(a\) copies
of \(\mathbf G\) put
\[
 \kappa(g_0,\ldots,g_{a-1})=(\gamma(g_{a-1}),g_0,\ldots,g_{a-2}),
 \qquad \widehat F=\kappa\circ F_r^{\times a}.
\]
For \(a=1\) this means \(\kappa=\gamma\). Projection onto
the first factor identifies the fixed points with \(L\). The tuple corresponding to \(g\in L\) is
\((g,F_r(g),\ldots,F_r^{a-1}(g))\). On these tuples \(\kappa\)
induces the inverse of the field automorphism \(F_r\).
The relation \(\kappa^a=\gamma^{\times a}\) realizes the relation
\(F_r^a=\gamma^{-1}\) on \(L\). The pinned diagram automorphisms
commuting with \(\gamma\) act on all factors simultaneously.

In the exceptional cases write
\(F=\sigma^t\) with \(\sigma^2=F_r\). Use \(t\) copies and let
\(\kappa\) be the ordinary cyclic shift. Put
\(\widehat F=\kappa\circ\sigma^{\times t}\). Then
\(\widehat F^{2t}=(F_r^t)^{\times t}\). On the fixed tuple
\((g,\sigma(g),\ldots,\sigma^{t-1}(g))\), the shift induces the
inverse of \(\sigma|_L\). Thus the lift uses the algebraic
automorphism \(\kappa\) and requires no inverse of
\(\sigma\) as a morphism of algebraic groups. This construction
includes the Suzuki and Ree endomorphisms.

We check that the lifts satisfy the relations in the complement.
In the untwisted ordinary case the shift of order \(a\) commutes
with the diagonal action of the diagram group. In the twisted
ordinary case the diagram group centralizing \(\gamma\) is
\(\langle\gamma\rangle\), so the shift alone generates the action.
Its order is \(a|\gamma|\). In the exceptional case its order is
\(t\). These orders are unchanged on restriction to the fixed points.
Indeed, quotient the unipotent radical of the pinned Borel by
the subgroup generated by the nonsimple positive root groups.
The map onto the fixed points of this quotient is surjective
by Lang's theorem, since the kernel is connected. For a diagram
orbit of length \(b\) the fixed simple root coordinates in the
ordinary case are parametrized by \(\mathbb F_{r^{ab}}\), with
\(F_r\) acting by the \(r\)-th power. An orbit of length
\(|\gamma|\) gives the assertion. In the split case a nontrivial
diagram permutation moves a simple root group, whereas field
automorphisms preserve each one. In the exceptional cases choose
a pair of simple root groups exchanged by \(\sigma\). They have independent
coordinates over \(\mathbb F_{r^{t/2}}\) for even \(t\), and an
odd power of \(\sigma\) exchanges them. For odd \(t\) one coordinate
determines the other and ranges over \(\mathbb F_{r^t}\).
In both cases \(\sigma^2=F_r\) gives the asserted order.

Write \(\widehat{\mathbf G}\) for the product. Conjugations by
\((\widehat{\mathbf G}_{\rm ad})^{\widehat F}\) give the inner-diagonal
group. The shifts and the simultaneous diagram automorphisms
conjugate these actions by applying the same maps to the adjoint
elements. Thus the two parts of the standard automorphism group
act together on \(\widehat{\mathbf G}\), commuting with \(\widehat F\).
Conjugation by an element of \(L\) is conjugation by its fixed tuple.

\smallskip\noindent\emph{The parameter in the product.}
The projections onto the first factors of the product and of the
dual product identify the rational
Lusztig series for the product with those for the original group
\cite[1.23 and Corollary~8.8]{rTaylor}. The hypothesis here is that
a Steinberg endomorphism permutes the factors cyclically. This
holds in both constructions above, including \(F=\sigma^t\) with
\(t\) odd. Projection on dual fixed points is a group isomorphism,
so it also respects the \(p'\)-part of every semisimple element.
Taking the union of the ordinary series with a given \(p'\)-part
and reducing the corresponding idempotent gives the same
Brou\'e--Michel idempotent in \(kL\).

Let \(\widehat s\) be the dual fixed tuple with first coordinate the
original parameter. Its connected centralizer is the product of the
connected centralizers of the coordinates. Taking connected centres
and then their centralizers commutes with this product. In particular
the first factor of the resulting dual Levi is proper. All factors
are proper since the dual endomorphism permutes them transitively.
From now on choose the Levi and its series \emph{in the product}
as at the beginning of this section. We omit the hats.

\smallskip\noindent\emph{The stabilizer of the Levi and its series.}
Put \(U=\operatorname{Stab}_\Gamma(\mathbf J,E)\). We claim that
\begin{equation}\tag{6.2}\label{eq:pair-stabilizer}
 \Gamma=\operatorname{Int}(L)U,\qquad
 U\cap\operatorname{Int}(L)=\operatorname{Int}(J_1).
\end{equation}
We prove the first equality by finding a single rational element
transporting both \(\mathbf J\) and \(E\). Choose a pair
\((\mathbf T,\theta)\) in the series of \(E\), where \(\mathbf T\)
is an \(F\)-stable maximal torus of \(\mathbf J\) and \(\theta\) has
\(p'\)-order. The ambient series of this pair is the series of \(d\).
Use the norm \(N:Y(\mathbf T)\to\mathbf T^F\) on cocharacters
from \cite[\S\,4.A]{r8}. Take a common splitting exponent and
the same generator of the multiplicative group of the splitting
field for \(\mathbf G,\mathbf J\) and the transported tori. Put
\[
 \theta^Y=\theta\circ N,\qquad
 \Psi=\{\alpha^\vee\in\Phi^\vee(\mathbf G,\mathbf T)
                       \mid\theta^Y(\alpha^\vee)=1\}.
\]
In dual coordinates \(\Psi\) is the root system of
\(C^\circ_{\mathbf G^*}(s)\). Hence
\[
 \Phi^\vee(\mathbf J,\mathbf T)
   =\Phi^\vee(\mathbf G,\mathbf T)\cap\mathbb Q\Psi .
\]
Indeed a dual root is trivial on the connected centre of
\(C^\circ_{\mathbf G^*}(s)\) exactly when it belongs to the
rational span of \(\Psi\). In particular \(W^\circ_{\mathbf J}(\mathbf T,\theta)
=W(\Psi)=W^\circ_{\mathbf G}(\mathbf T,\theta)\) in the notation
of \cite[\S\,4.A]{r8}.

For \(u\in\Gamma\), transport characters by
\({}^u\theta=\theta\circ u^{-1}\). This transport commutes with
the norm since \(uF=Fu\). It preserves the ambient series of our
pair, since \(u\) fixes \(d\) and transports the Deligne--Lusztig
varieties and their torus actions \cite[\S\,2.9]{rRuh}.
By \cite[Proposition~4.1]{r8}
there is \(x\in\mathbf G\) such that
\[
 {}^u(\mathbf T,\theta^Y)={}^x(\mathbf T,\theta^Y),\qquad
 x^{-1}F(x)\mathbf T\in W(\Psi).
\]
The root formula gives \(u(\mathbf J)={}^x\mathbf J\), and
\(x^{-1}F(x)\in\mathbf J\). By Lang's theorem choose \(j\in\mathbf J\)
with \(j^{-1}F(j)=x^{-1}F(x)\), and set \(l=xj^{-1}\in L\).
Then \({}^l\mathbf J=u(\mathbf J)\). Put
\(v=\operatorname{Int}(l)^{-1}u\). We have
\[
 {}^v(\mathbf T,\theta^Y)={}^j(\mathbf T,\theta^Y),\qquad
 j^{-1}F(j)\mathbf T\in W(\Psi).
\]
Applying the same proposition in \(\mathbf J\) shows that
\(v\) fixes \(E\). This proves the
first equality of \eqref{eq:pair-stabilizer}. The second follows
from the definition of \(J_1\).

\smallskip\noindent\emph{The exceptional cases.}
In \(F_4\) and \(G_2\) the dual group is simply connected.
In \(B_2\) in characteristic two the simply connected covering
of each dual factor is bijective on geometric points, since its
kernel is \(\mu_2\). An element centralizing a semisimple element
therefore lifts to an element centralizing its unique lift.
The connectedness theorem for semisimple centralizers in simply
connected groups now gives, in all three cases,
\[
 C_{\mathbf G^*}(s)=C^\circ_{\mathbf G^*}(s)\leq\mathbf J^*,
 \qquad J_1=J_0 .
\]
The diagonal quotient is trivial as well. In type \(B_2\) the
unique geometric lift of a rational adjoint element is \(F\)-fixed,
and in the other two types the centre is trivial. The quotient of the standard automorphism group
by inner automorphisms is generated by the shift of order \(t\),
which acts regularly on the \(t\) factors. By
\eqref{eq:pair-stabilizer} the stabilizer in \(U\) of any one
factor is precisely \(\operatorname{Int}(J_0)\). It fixes every
parabolic in that factor having the prescribed Levi.

In each \(U\)-orbit of factors choose one such parabolic and
transport it by \(U\). The stabilizer calculation makes this
independent of the transporter. Their product has Levi \(\mathbf J\)
and radical \(\mathbf V\) with \(U_0=U\). Thus hypothesis \textup{(i)}
of Lemmas~\ref{res:6.1} and~\ref{res:6.2} holds. In particular
the action on \(H_c^{d_{\mathbf V}}(Y_{\mathbf V},k)E\) is the
geometric action of \(U\) itself. This argument uses neither an
extension of the exceptional isogeny to a regular embedding nor
comparisons between different radicals.

\smallskip\noindent\emph{The ordinary cases.}
Use the regular embedding obtained in each factor \(\mathbf G_i\)
by taking
\[
 \widetilde{\mathbf G}_i=(\mathbf G_i\times\mathbf T_i)/
 \{(z,z^{-1})\mid z\in Z(\mathbf G_i)\},
\]
where \(\mathbf T_i\) is the pinned torus and the quotient uses
the full central subgroup scheme. Its centre is the image of
\(1\times\mathbf T_i\) and is connected. Frobenius and the pinned
maps act on both entries and preserve the indicated subgroup.
The shift with its pinned twist and the simultaneous diagram
automorphisms extend with the same relations. The adjoint group
acts by conjugation on the regular embedding, since central
elements act trivially. This gives exactly the action required
in \textup{(ii)}.

By the normalizer formula preceding Lemma~\ref{res:6.1},
\(J_1/J_0\) is a subquotient of the component group of
\(C_{\mathbf G^*}(s)\), hence a \(p'\)-group \cite[\S\,7.A]{r8}.
Choose \(S\in\operatorname{Syl}_p(U)\). It suffices to choose an
invariant parabolic for the stabilizer \(T\) in \(S\) of one factor
in each orbit. A power of the shift fixing one factor fixes them
all and is a simultaneous diagram automorphism. Thus \(T\) acts
through inner-diagonal and diagram automorphisms. Its subgroup
with trivial diagram image fixes every parabolic with the prescribed
Levi. Indeed, for an inner-diagonal element of \(T\), choose
a representative \(g\in\mathbf G\) with \(g^{-1}F(g)=z\in Z(\mathbf G)\).
Choose \(t\in\mathbf T\) with \(t^{-1}F(t)=z\), by Lang's theorem.
Conjugation by \(t\) commutes with \(F\), fixes \((\mathbf T,\theta)\)
and preserves every parabolic with Levi \(\mathbf J\). Hence
\(gt^{-1}\in J_1\) induces the same permutation of the parabolics
as \(g\). The permutation group induced by these elements of \(T\)
is thus both a \(p\)-group and an image of a subgroup of \(J_1/J_0\),
so is trivial.

A nontrivial diagram image for odd \(p\) requires \(p=3\) and
type \(D_4\). In each dual factor the connected centralizer is
contained in a proper Levi. All simple factors of such a Levi
have type \(A\), so the connected centralizer there is itself a
Levi, by the eigenspace decomposition and passage through central
isogenies. It is also a Levi of the ambient group. Hence
\(\mathbf J^*=C^\circ_{\mathbf G^*}(s)\), and \(s\) belongs to
\(Z(\mathbf J^*)\), a torus since the dual group is adjoint.

Write \(\mathbf Z_i^*\) for the centre of the dual Levi in the
chosen factor and \(s_i\) for the corresponding coordinate.
For \(u\in T\) apply \cite[Proposition~4.1]{r8} in \(\mathbf J\)
to the pair \((\mathbf T,\theta)\) and its image under \(u\),
since \(u\) fixes \(E\). Thus for some \(j_u\in\mathbf J\),
\(\operatorname{Int}(j_u)^{-1}u\) fixes \((\mathbf T,\theta^Y)\).
On the dual torus the induced transport is the inverse of the
dual map and fixes \(s\), since \(\theta^Y\) is evaluation at \(s\)
on \(Y(\mathbf T)=X(\mathbf T^*)\). The ambiguity in \(j_u\)
acts through the Levi Weyl group, which acts trivially on the
dual centre. We thus have an action of \(T\) on \(\mathbf Z_i^*\)
fixing \(s_i\). For a root \(\alpha\) outside
this dual Levi put \(\chi=\alpha|_{\mathbf Z_i^*}\). Then
\[
       \left(\sum_{u\in T}u\chi\right)(s_i)
           =\alpha(s_i)^{|T|}\ne1 ,
\]
since \(\alpha(s_i)\ne1\) has order prime to three.
If \(\chi\) vanished on the entire \(T\)-fixed real cocharacter
space, its orbit sum with multiplicities would vanish on every
cocharacter, by averaging. This would contradict the displayed
inequality. Choose a fixed point off the finitely
many root hyperplanes. A Weyl- and diagram-invariant inner product
identifies the real root space with its dual and carries the
hyperplanes to the corresponding ones for the original group.
The signs at this point specify a \(T\)-stable parabolic with
the required Levi. Transporting the chosen parabolics round the
\(S\)-orbits gives \(S\leq U_0\), as required.

\smallskip\noindent\emph{Passage to the component orbit.}
In both cases the Levi is proper. Its rational points contain \(Z(L)\) and have
smaller defining-characteristic part than \(L\), by the order formula.
Moreover \(J_0\) cannot be central. Otherwise \(J_1/Z(L)\) is a
\(p'\)-group, and \(J^\sharp\to J_1\) in Lemma~\ref{res:6.1}
has \(p'\)-kernel. Every block of \(J^\sharp\) then has defect
groups of order at most \(|Z(L)|_p\). Morita equivalence preserves
the largest elementary divisor of the Cartan matrix, so the same
bound holds for \(d\). Its defect group contains \(Z(L)_p\) and
would be central, contrary to Proposition~\ref{res:5.1}. Thus \(J_1<L\), for otherwise \(J_0\) would be a
proper noncentral normal subgroup of the quasisimple group \(L\).

Identify the \(n\) components by conjugation and write
\(\pi:L^n\to K\) for multiplication with central kernel \(C\).
Let \(M\) be the preimage of \(U\wr\mathfrak S_n\) under the
transport map \(Y\to\Gamma\wr\mathfrak S_n\). Applying
\eqref{eq:pair-stabilizer} in each coordinate gives
\[
 Y=KM,\qquad K\cap M=\pi(J_1^n),\qquad Z\leq M<Y .
\]
Using Lemma~\ref{res:6.2}, put
\[
 X=M\times_{U\wr\mathfrak S_n}(U'\wr\mathfrak S_n),\qquad
 \rho:X\longrightarrow M,\qquad J=\rho^{-1}(K\cap M).
\]
Then \(\ker\rho\) is a \(p'\)-group and \(J=(J')^n/C\), using
\(z\mapsto(z,1)\) in each coordinate. Indeed \((J')^n\) maps onto
\(J\) by applying \(\pi\) to its first tuple and retaining the second
tuple. Its kernel is precisely this copy of \(C\).

For \(z\in Z(L)\) the conjugation automorphism is trivial, so
the right action formula of Lemma~\ref{res:6.2} gives
\(x\cdot(z,1)=(\beta'_1)^{-1}(zx)=zx\) on \(X'\).
Hence the two actions of \(C\) on the tensor power coincide. The two augmentation ideals of \(C\) therefore have
the same image, also on the inverse bimodule. Quotienting both balanced
evaluation isomorphisms gives inverse Morita bimodules for the quotient
algebras. Explicitly, if \(I\) and \(I'\) are the ideals on the two
sides and \(IV=VI'\), \(I'V^\vee=V^\vee I\), the quotient tensor
product is \((V\otimes V^\vee)/I(V\otimes V^\vee)\), with the original
balance understood. This requires no division by \(|C|\).
The \(p'\)-part of \(C\) acts trivially on the left block
\(d^{\otimes n}\), since its component characters are those of
the block of \(K\) covered by \(a\). Factoring out the \(p\)-part
of \(C\) then uses the central \(p\)-quotient correspondence.
Thus the left algebra is the specified block of \(K\) and the
right algebra is its corresponding block of \(J\).

For the permutation assertion take the product of the sets from
Lemma~\ref{res:6.2}, with \(X\) acting through \(U'\wr\mathfrak S_n\).
Tensoring the same splitting maps in all positions gives a
splitting compatible with permutations. Taking left \(C\)-coinvariants
preserves it and gives the permutation module on the \(C\)-orbits,
with their induced map to \(L^n/C=K\).

Under
\[
 K\rtimes X\overset{\sim}{\longrightarrow}Y\times_{Y/K}X,\qquad
 (u,x)\longmapsto(u\rho(x),x),
\]
the action is left multiplication by \(u\) after the tensor action
of \(x\). By the right action formula in Lemma~\ref{res:6.2},
the restriction to \(1\times J\) on the bimodule is inverse
right multiplication. Indeed, over a tuple \((n,h)\) in
\((J')^n\) it sends \(v\) to \(n^{-1}\beta'_h(v)\), the inverse
of \(v\mapsto(\beta'_h)^{-1}(nv)\), with the actions taken
coordinatewise. The action on the target \(K\) is
\(z\mapsto yz\rho(x)^{-1}\) for \((y,x)\) in the fibre product.
The right block of \(J\) is \(X\)-stable, since simultaneous
transport preserves the annihilator of the quotient bimodule
in \(kJ\), which determines its supporting block.
Apply Lemma~\ref{res:5.4} and take the direct summand on which \(a\)
acts as the identity. If \(m\) denotes the map on the
original set, the induced set has the equivariant map
\[
 [(y,x),\omega]\longmapsto y\,m(\omega)\rho(x)^{-1}.
\]
Lemma~\ref{res:5.3} now gives the required contradiction.
\end{proof}

\newpage
\section{Fusion in a covering block}

Let \(a\) be the block of \(kY\) in Proposition~\ref{res:5.1}, with
defect group \(P\) and hyperfocal subgroup \(Q\). Fix a component
\(L\), its covered block \(d\) and a compatible maximal \(d\)-Brauer
pair \((R,f)\), with \(R\leq P\). Write \(\mathcal F_a\) and
\(\mathcal E=\mathcal F_d\) for the fusion systems on \(P\) and \(R\),
respectively. The \emph{allowed automorphisms} of \(L\) form the
image \(\Gamma\) of \(N_Y(L)\) in \(\operatorname{Aut}(L)\).

\begin{lemma}\label{res:7.1}
Let \(U\leq R\) be \(\mathcal E\)-centric, with
\((U,f_U)\leq(R,f)\), and let \(R^*\) be the product of the other
component defect groups. Set
\[
 C=C_L(U),\qquad N=N_L(U,f_U),\qquad
 T=\{\sigma\in\Gamma\mid\sigma|_U=\mathrm{id}_U,\ {}^\sigma f_U=f_U\}.
\]
Write \(T_{\rm inn}=T\cap\operatorname{Int}(L)\). Thus \(T_{\rm inn}\cong C/Z(L)\). There is a pairing, multiplicative in both variables,
\[
 \kappa_U:N/(UC)\times T/T_{\rm inn}\longrightarrow k^\times
\]
such that each \(n\in N\) whose class lies in the left kernel
induces an automorphism of \(UR^*\) in \(\mathcal F_a\) fixing
\(R^*\) pointwise. This applies in particular to every class in
the derived group of \(N/(UC)\) and to every \(p\)-element of
\(N/(UC)\).
\end{lemma}
\begin{proof}
For \(V\leq R\) write \((V,f_V)\) and \((VR^*,e_V)\) for
the subpairs of the chosen maximal pairs for \(d\) and \(a\),
respectively. First \(e_Uf_U\ne0\). This holds at \(R\) by
Proposition~\ref{res:5.1}. For \(U\unlhd V\leq R\), the subpair
relations give
\[
 \brmap_{VR^*}(e_U)e_V=e_V,\qquad \brmap_V(f_U)f_V=f_V .
\]
Since \(R^*\) centralizes \(L\), the second Brauer map on \(f_U\)
agrees with \(\brmap_{VR^*}\). As \(e_V\) is central in the
upper centralizer algebra, we obtain
\(\brmap_{VR^*}(e_Uf_U)e_Vf_V=e_Vf_V\).
Descend a subnormal chain in \(R\).

By centricity every \(\mathcal E\)-conjugate \(U'\) satisfies
\(C_R(U')=Z(U')\). Thus \(U\) is fully centralized, and the
centralizer block \(f_U\) has defect group \(C_R(U)=Z(U)\). Denote its
unique simple representation by \(\rho\) and its matrix algebra after
division by \(Z(U)\) by \(S\). Let \(u_n\in S^\times\) implement the
action of \(n\in N\), and let \(\sigma_*\) denote the induced action
on \(S\). Define
\[
 \kappa_U(n,\sigma)1_S=
 u_n^{-1}\rho\bigl(n\sigma(n)^{-1}\bigr)\sigma_*(u_n).
 \tag{7.1}\label{eq:7.1}
\]
Indeed \(n\sigma(n)^{-1}\in C\), since \(\sigma\) fixes \(U\)
pointwise and \(n\) normalizes \(U\). In the \(f_U\)-summand for
\((C/Z(U))\rtimes T\) the centralizer of \(S\) in each homogeneous
component is spanned by a unit obtained by correcting the group unit
by an implementing matrix. Conjugation by \(n\) in \(L\rtimes T\)
preserves the grades. After correction by \(u_n^{-1}\) it fixes \(S\),
so acts on each centralizing line by a scalar. Evaluating this action
on the group unit gives \eqref{eq:7.1}. Products of centralizing units give
multiplicativity in \(\sigma\), and composition of corrected actions
gives multiplicativity in \(n\), since two implementing matrices differ
by a scalar. Substitution gives one on \(C\) and
\(T_{\rm inn}\), and the value on \(U\) is one by its order.

Put \(H=C_Y(UR^*)\) and \(B=C_Y(L)\cap C_Y(R^*)\).
Since the defect group of each of the other components is noncentral,
every element of \(H\) normalizes each of them and hence also \(L\).
The kernel of the map
\(H\to\operatorname{Out}(L)\) is \(CB\). Indeed an inner action
fixing \(U\) has a representative in \(C\), which centralizes
\(R^*\). Removing it leaves an element of \(B\). Choose a block of \(CB\)
under \(e_U\) with first factor \(f_U\), and pass to its inertia group
in \(H\). Here \(C\cap B=Z(L)\) and \(Z(U)\cap B=Z(L)_p\),
since \(Z(L)_p\leq Z(R)\leq Z(U)\) by centricity. The factors of
\(CB/Z(U)\) are \(C/Z(U)\) and \(B/Z(L)_p\), amalgamated over the
\(p'\)-part of \(Z(L)\). On the common central character we thus have
the tensor product of \(S\) with the corresponding block algebra
of \(B/Z(L)_p\). Since \(n\)
centralizes \(B\) and \([n,x]\in C\) for \(x\in H\), it stabilizes
this block of \(CB\) and normalizes its inertia group. For each inertia
coset representative \(x\), its restriction \(\sigma\) to \(L\) lies
in \(T\). After correction by \(u_n^{-1}\) the action on that entire
coset component is multiplication by \eqref{eq:7.1}, since the corrected action
fixes the identity component. If all these scalars are one, the
specified inertia block is fixed. Fong--Reynolds correspondence and
the central quotient bijection give \({}^n e_U=e_U\). As \(n\)
centralizes \(R^*\), this proves the assertion.
\end{proof}

\begin{lemma}\label{res:7.2}
Let \(\kappa_R\) be the pairing of Lemma~\ref{res:7.1} for \(U=R\).
There are a finite \(p'\)-group \(J\) acting on \(L\) by allowed
automorphisms fixing \(R\) pointwise and a block \(a_1\) of
\(k[L\rtimes J]\) covering \(d\) with defect group \(R\) such that
\[
 \mathcal F_{a_1}\subseteq\mathcal E,\qquad
 \mathcal F_{a_1}\subseteq\mathcal F_a|_R,\qquad
 \operatorname{Out}_{\mathcal F_{a_1}}(R)=\ker\kappa_R .
\]
Here \(\mathcal F_a|_R\) is the full subcategory on the subgroups
of \(R\), and the kernel is taken on the left. If a subgroup of \(R\)
is \(\mathcal E\)-conjugate into a characteristic subgroup \(B\) of
\(R\), it is \(\mathcal F_{a_1}\)-conjugate into \(B\).
\end{lemma}
\begin{proof}
In \(T\) for \(U=R\) choose a minimal subgroup mapping onto the image
in \(\operatorname{Hom}(\operatorname{Out}_{\mathcal E}(R),k^\times)\).
Its kernel lies in its Frattini subgroup. Hence the subgroup is soluble
and a Hall \(p'\)-subgroup still maps onto the image. Take a finite
central \(p'\)-cover \(J\) of this Hall subgroup on which the
implementing matrices on the unique simple \(f\)-module give a
representation. One may use determinant-one matrices, whose scalar
kernel is finite of order prime to \(p\). The extended simple module
of \((C_L(R)/Z(R))\rtimes J\) is projective since the index is prime
to \(p\). Its defect-zero block lifts through the central subgroup \(Z(R)\)
to a block \(\widehat f\) of \(C_L(R)\rtimes J\) with
\(f\widehat f=\widehat f\). The pair \((R,\widehat f)\) determines a
block \(a_1\) of \(L\rtimes J\). Since \(J\) stabilizes \(d\) and
\(\brmap_R(d)\widehat f=\widehat f\), this block covers \(d\).
The pair is maximal by the normal subgroup defect formula and
\(p\nmid|J|\). Every normalizer element has the form \(nj\) with
\(n\in N_L(R)\), \(j\in J\). The second factor centralizes \(R\)
and fixes the extended block. Preservation of the covered block
requires \(n\in N_L(R,f)\). An intertwiner for \(n\) on the original
simple module is unique up to scalars. On each \(j\) its discrepancy
with the extended action is precisely \eqref{eq:7.1}. Thus the outer
automorphism group of the extended pair is the stated left kernel.

For \(U\le R\) let \(\widehat f_U\) be the local block below
\((R,\widehat f)\). Descending as in Lemma~\ref{res:7.1} gives
\(f_U\widehat f_U\ne0\). Uniqueness of subpairs makes \(f_U\)
\(J\)-stable, so it is the only block of \(C_L(U)\) covered by
\(\widehat f_U\). A transporter in \(L\rtimes J\) between two
such pairs therefore transports the corresponding lower pairs.
Removing its \(J\)-factor does not change its action on the
subgroups of \(R\) or on the source pair below. This proves
\(\mathcal F_{a_1}\subseteq\mathcal E\).

Conversely, all local \(p\)-automorphisms of \(\mathcal E\) at
\(\mathcal E\)-centric subgroups occur in \(\mathcal F_{a_1}\).
We give the argument also for an arbitrary normal inclusion
\(L\unlhd X\) with compatible local blocks at \(U\), the lower one
\(f_U\) of defect \(Z(U)\). Put \(H=C_X(U)\), \(C=C_L(U)\) and
\(I=H_{f_U}\). Take a \(p\)-element \(n\in N_L(U,f_U)\) inducing
the required automorphism, by taking the \(p\)-part of a
representative. Since \([n,H]\leq C\), the element \(n\) normalizes
\(I\) and centralizes \(I/C\). Modulo \(Z(U)\), correct its action
by an implementing matrix on the matrix algebra of \(f_U\), as
in Lemma~\ref{res:7.1}. On the lines centralizing that algebra
the corrected action gives a character of \(I/C\) of \(p\)-power
order. Indeed \(n\) fixes its own implementing matrix and the
\(|n|\)-th power of that matrix is scalar. As \(k^\times\) has
no nonidentity \(p\)-elements, the character is trivial, even if
\(p\mid|I:C|\). Thus \(n\) fixes every inertia block and hence the
specified upper block by Fong--Reynolds correspondence and the
central quotient bijection.

We recall the generation argument. In a saturated system on \(R\)
every isomorphism is the restriction of an automorphism of \(R\)
following a composite of restrictions of local \(p\)-automorphisms
at centric subgroups. Apply Alperin's theorem. At a fully normalized
centric radical \(V\) put \(A_V=\operatorname{Aut}_{\mathcal E}(V)\),
\(S_V=\operatorname{Aut}_R(V)\). The Frattini argument gives
\[
 A_V=O^{p'}(A_V)N_{A_V}(S_V).
\]
The first factor is generated by \(p\)-elements. To see the
factorization, note that \(S_V\) is Sylow in this normal subgroup
as well as in \(A_V\). Elements of the second
extend to \(N_R(V)\), which is larger when \(V<R\). Descend on
\(|V|\), moving automorphisms of \(R\) to the left by conjugation.
Discarding the final automorphism of \(R\) proves the assertion about
the characteristic subgroup \(B\).

In fact every local \(p\)-automorphism in \(\mathcal E\) belongs to
the category generated by restrictions of the centric ones
and inclusions (cf.\ \cite[\S I.7]{r6}). For a \(p\)-element \(\delta\) at \(A\leq R\),
transport \(A\) to a fully normalized conjugate and conjugate there
to put \(\delta\) in the Sylow group induced by \(R\). Factor this
transport as \(\tau\psi\), with \(\tau\) an automorphism of \(R\)
and \(\psi\) a composite of restrictions of centric local
\(p\)-automorphisms. Conjugating a restriction of an inner automorphism
of \(R\) by \(\tau^{-1}\) gives another such restriction. Conjugating
back by \(\psi\) proves the assertion. Thus all local
\(p\)-automorphisms in \(\mathcal F_{a_1}\) belong to
\(\mathcal F_a|_R\) by Lemma~\ref{res:7.1}, even at subgroups which are
centric only in \(\mathcal F_{a_1}\). Applying the generation argument
in \(\mathcal F_{a_1}\) and Lemma~\ref{res:7.1} at \(R\) gives the second
inclusion.
\end{proof}

\begin{lemma}\label{res:7.3}
Let \(a\) be a block of \(kX\) covering an \(X\)-stable block
\(d\) of \(kN\), where \(N\unlhd X\). Suppose \(a\) has a single simple
module up to isomorphism. Then \(X\) acts transitively on the
simple \(kNd\)-modules up to isomorphism. If \(X\) permutes the
direct factors of \(N=\prod_i N_i\) and \(d=\bigotimes_i d_i\), the same
holds for the stabilizer of \((N_i,d_i)\) acting on the simple
\(kN_i d_i\)-modules.
\end{lemma}
\begin{proof}
As a bimodule for the normal block, the covering algebra is a summand
of a sum of twisted regular bimodules. Each is indecomposable since
the centre of a block is local. By Krull--Schmidt the restriction on
the left is a nonzero free module over the block. Every simple module
therefore occurs as a composition factor, so Clifford theory gives one
orbit. For a nonstable covered block first use its inertia group.
For a direct product, suppose that the stabilizer of one factor has
two orbits on the simple modules of its block. Form a tensor product
using the first orbit on all conjugate factors, and then replace just
one tensor factor by a module from the second orbit. The two products
cannot be conjugate. The same argument works for central products with fixed
compatible central characters.
\end{proof}

Return to the block \(d\) of the component \(L\) in
Lemma~\ref{res:7.2}, with defect group \(R\) and fusion system
\(\mathcal E\). Let \(Q\) be the hyperfocal subgroup of the
covering block \(a\) of \(kY\).
If \(d\) is principal then \(R\leq Q\). Indeed at every centric
subgroup the local simple module is trivial and \eqref{eq:7.1} gives the trivial
pairing. Alperin's theorem and the group hyperfocal theorem now apply
since \(L\) is perfect. If \(R\) is abelian and \(\ker\kappa_R=1\),
control of fusion at \(R\) makes \(a_1\) nilpotent. In particular the
simple modules of \(d\) form one orbit in this case.

\newpage
\subsection{A character degree criterion}

For a fusion system \(\mathcal E\) on \(R\), the focal subgroup
\(\operatorname{foc}(\mathcal E)\) is generated by
the \(u^{-1}\varphi(u)\) for \(u\in U\leq R\) and
\(\varphi\in\operatorname{Hom}_{\mathcal E}(U,R)\).

\begin{proposition}\label{res:7.4}
Let \(T\) consist of the allowed automorphisms of \(L\) fixing
\(R\) pointwise and stabilizing \(f\). Put \(K=\ker\kappa_R\)
on the left and let \(\mathcal F_K\) be the fusion system of
\(a_1\) in Lemma~\ref{res:7.2}. For each \(p'\)-element \(\sigma\in T\),
let \(\mathcal F_\sigma\) be the fusion system of the block
\(a_\sigma\) of \(L\rtimes\langle\sigma\rangle\) obtained by
extending the simple \(kC_L(R)f\)-module as in that lemma.\par\nopagebreak
For each \(\langle\sigma\rangle\)-orbit \(\Omega\) on the height-zero
characters \(\operatorname{Irr}_0(d)\), let \(n_\Omega\) be their
common degree. For each positive integer \(t\) put
\[
 b_\sigma(t)=
 \sum_{|\Omega|n_{\Omega}=t}|\Omega|^{-1}\in\mathbb Z_{(p)}.
\]
Then, with \(\sigma\) ranging over the \(p'\)-elements of \(T\),
\[
 \operatorname{foc}(\mathcal F_K)=
 \bigcap_\sigma\operatorname{foc}(\mathcal F_\sigma),\qquad
 v_p\bigl(|R:\operatorname{foc}(\mathcal F_\sigma)|\bigr)
 \leq v_p(b_\sigma(t))\quad\text{if } b_\sigma(t)\ne0 .
\]
In particular \(R\leq Q\) if for each \(\sigma\) some \(b_\sigma(t)\)
is a \(p\)-adic unit. A unique least degree in \(\operatorname{Irr}_0(d)\)
suffices without any restriction on the outer automorphism group.
\end{proposition}
\begin{proof}
Put \(\mathcal E=\mathcal F_d\), \(E=\operatorname{Out}_{\mathcal E}(R)\)
and \(\Delta=E/K\). For \(\sigma\in T\) of \(p'\)-order let
\(\lambda_\sigma\) be the character of \(\Delta\) induced by
\(\kappa_R(-,\sigma)\). An implementing matrix for \(\sigma\) on
the local simple module can be rescaled to satisfy the cyclic power
relation. Comparing the extension with its conjugates as in
\eqref{eq:7.1} gives \(\operatorname{Out}_{\mathcal F_\sigma}(R)\)
equal to the preimage of \(\ker\lambda_\sigma\) in \(E\).

By Lemma~\ref{res:7.2} and its proof, both \(\mathcal F_K\) and
\(\mathcal F_\sigma\) contain all local \(p\)-automorphisms of
\(\mathcal E\) and are contained in \(\mathcal E\). By the generation argument of
Lemma~\ref{res:7.2}, adjoining to \(\mathcal F_K\) the automorphisms of \(R\)
over \(\ker\lambda_\sigma\) gives precisely \(\mathcal F_\sigma\).
The group \(\operatorname{Aut}_{\mathcal E}(R)\) permutes the local
\(p\)-automorphisms by conjugation and normalizes the preimage of
\(K\), since \(K\unlhd E\). It therefore normalizes \(\mathcal F_K\).
The preimage of \(K\) acts trivially on the abelian group
\(M=R/\operatorname{foc}(\mathcal F_K)\), so the action factors
through \(\Delta\). Adjoining an automorphism of \(R\) adds precisely
its commutators on \(M\) to the image of the focal subgroup, since
the commutator of a composite factors into the contributions of its
successive maps. Thus for \(H=\ker\lambda_\sigma\),
\[
 R/\operatorname{foc}(\mathcal F_\sigma)
 \cong M/[M,H]\cong M^H.
\]
The last map sends the class of \(x\) to
\(|H|^{-1}\sum_{\gamma\in H}\gamma x\) in additive notation.

The image of \(T\) in the character group of the finite abelian
\(p'\)-group \(\Delta\) separates points. Hence it is the full
character group, and every character is attained on a \(p'\)-element
by taking the \(p'\)-part. The averages have zero common kernel on
\(M\). Otherwise the common kernel would contain an element of order
\(p\). On \(M[p]\otimes_{\mathbb F_p}k\) the average for each
character acts as the identity on its eigenspace, and all averages
preserve the eigenspace decomposition. Thus a vector in all
kernels has zero projection to every eigenspace. This proves the intersection
formula.

Write \(m=|\sigma|\) and let \(h\) be the number of blocks covering
\(d\). Twisting by linear characters of the cyclic quotient permutes
these blocks transitively. Indeed the sum in any orbit is invariant
under all twists and hence lies in \(kL\). It is a nonzero central
idempotent under \(d\), so equals \(d\). In particular \(h\mid m\).
An ordinary character extends to its inertia group since the quotient
is cyclic. Clifford theory gives \(m/|\Omega|\) characters above
the orbit, all of degree \(|\Omega|n_{\Omega}\). The ordinary linear characters of the quotient reduce bijectively
to its \(k\)-valued characters since \(p\nmid m\). Twisting
preserves the orbit below and permutes the blocks transitively, so
each block receives \(m/(h|\Omega|)\) of these characters. Heights are unchanged since
the index is prime to \(p\) and the defect order is unchanged.
Consequently the multiplicity of degree \(t\) among the height-zero
characters of \(a_\sigma\) is \((m/h)b_\sigma(t)\).
The free Brou\'e--Puig star action preserves degrees
\cite[\S 3]{r33}. Its orbits have length
\(|R:\operatorname{foc}(\mathcal F_\sigma)|\), and \(m/h\) is a
\(p\)-adic unit. This proves the inequality.

Finally
\[
 \operatorname{foc}(\mathcal F_K)
 =\operatorname{hyp}(\mathcal F_K)[R,R]\leq(R\cap Q)[R,R]
\]
by Lemma~\ref{res:7.2}. If this focal subgroup is \(R\), the \(p\)-group
\(R/(R\cap Q)\) is perfect and therefore trivial. For a unique least
degree \(n\) on \(\operatorname{Irr}_0(d)\), the singleton orbit gives
\(b_\sigma(n)=1\) for each \(\sigma\).
\end{proof}

We record two consequences for \(p=3\). Suppose that the minimum
degree \(n\) occurs twice and \(2n\) does not occur among the
height-zero degrees. If \(\sigma\) fixes both characters of degree
\(n\), then \(b_\sigma(n)=2\). If it interchanges them, then
\(b_\sigma(2n)=1/2\), since no orbit of length greater than two
can contribute by minimality of \(n\).

If the outer automorphism group has exponent two, every orbit has
length at most two. The same argument applies to any degree \(n\)
of multiplicity two for which neither \(n/2\) nor \(2n\) occurs.
For a degree \(n\) of multiplicity one it suffices that \(n/2\)
does not occur.

\smallskip\noindent\emph{Central quotients.}
Recall how fusion passes to a central \(p\)-quotient
\cite[Proposition~4.2]{r34}. Let \(Z_0\leq Z(G)\) be a \(p\)-subgroup
and write \(q:kG\to k(G/Z_0)\). For \(Z_0\leq U\leq P\), let
\(K_U\) be the preimage of \(C_{G/Z_0}(U/Z_0)\).
Commutation embeds \(K_U/C_G(U)\) in
\(\operatorname{Hom}(U/Z_0,Z_0)\). The \(K_U\)-orbit sum of the
subpair block \(e_U\) of \(C_G(U)\) is therefore a block of \(K_U\)
and deflates to the corresponding local block in the quotient.
Indeed on \(U\)-invariants we have
\(q\brmap_U(x)=\brmap_{U/Z_0}(qx)\), since nonsingleton orbits in a
fixed coset have length divisible by \(p\). The image of \(e_U\)
is nonzero by nilpotence of the kernel and lies under the image of
the orbit sum. Denote this sum by \(e_U^*\). If
\(Z_0\le U\unlhd V\le P\), then \(V\) fixes both \(e_U\) and
\(e_U^*\). Since \(e_U^*e_U=e_U\), we have
\[
 \brmap_V(e_U^*)e_V=\brmap_V(e_U^*)\brmap_V(e_U)e_V=e_V.
\]
Applying \(q\) shows that \(\brmap_{V/Z_0}(q(e_U^*))\) acts
as the identity on \(q(e_V)\ne0\). Its product with the block
\(q(e_V^*)\) is therefore nonzero, since
\(q(e_V^*)q(e_V)=q(e_V)\). Both factors are central idempotents
in the quotient centralizer algebra, so this product equals
\(q(e_V^*)\). This is the subpair relation in the quotient. A subnormal chain suffices.

A transporter of quotient pairs therefore lifts after correction
by an element of \(K_U\) at the target \(U\), by conjugacy of
the covered blocks. This correction is trivial on \(U/Z_0\).
Conversely, a transporter extends over \(Z_0\), since
\(C_G(VZ_0)=C_G(V)\) and the corresponding local blocks agree.
Hence both focal and hyperfocal subgroups map onto those in the
quotient. For the latter assertion take the \(p'\)-part of a lift
of a local automorphism of \(p'\)-order.

Passing to a central \(p'\)-quotient by the kernel of the central
character preserves all degrees. For a block of full defect on a
perfect group, a central \(p\)-quotient preserves the multiset of
height-zero degrees. Indeed the determinant of an irreducible
representation is trivial. A central \(p\)-element acting by a scalar
in dimension prime to \(p\) must therefore act trivially. Apply the
central block correspondence. We use the latter observation only for
full defect.

\section{Cyclic defect and the defining characteristic}

Let \(d\) be the block of a component \(L\) of \(Y\) covered by
\(a\) in Proposition~\ref{res:5.1}. Fix a compatible maximal
\(d\)-Brauer pair \((R,f)\), \(R\le P\), and write \(Q\) for the
hyperfocal subgroup of \(a\).

We shall use the following special case of the cyclic defect
theorem. In characteristic three a block with defect group
\(D_*\) of order three and inertial index two has source algebra
\[
 \operatorname{End}_k(V_*)\otimes_k k[D_*\rtimes C_2],
 \qquad V_*=k\ \text{or}\ \Omega_{D_*}(k),
\]
as a \(D_*\)-interior algebra, with diagonal structural map and
inversion action of \(C_2\). Here \(\Omega\) denotes the kernel
of a projective cover. Indeed the Brauer tree has two edges and
exceptional multiplicity one, so the block is Nakayama. Apply
\cite[Theorems~2.4 and~2.6]{rKosh} to a lift of the block and
its source idempotent in a splitting modular system. The lattice
in Theorem~2.4 is indecomposable and trivial on the subgroup of
order three, hence is the trivial lattice. Its first syzygy reduces
to the augmentation ideal of \(kD_*\), giving the second possibility.
Inversion is induced in the semidirect product and preserves the
two modules up to isomorphism, so the identification of \(D_*\)
may be prescribed.

\begin{proposition}\label{res:8.1}
Let \(\Gamma\) be the image of \(N_Y(L)\) in \(\operatorname{Aut}(L)\).
Suppose \(p\nmid|\Gamma:\operatorname{Int}(L)|\).
Then \(R\leq Q\) if the defect group \(R\) of \(d\) is cyclic
or if \(p=3\), \(R\cong C_3^2\) and \(3\mid |Z(L)|\).
\end{proposition}
\begin{proof}
Fix a source idempotent \(i_d\) belonging to \((R,f)\), and put
\(A_d=i_d(kLd)i_d\). Suppose first that \(R\) is cyclic and
\(R\nleq Q\). Every nonidentity
$p'$-automorphism $\alpha$ of $R$ satisfies $[R,\alpha]=R$.
By Lemmas~\ref{res:7.1} and~\ref{res:7.2} the auxiliary covering
block is nilpotent. Applying \cite[\S\S\,2.14--2.16 and Theorem~3.13]{r47} to
$L\unlhd L\rtimes J$ in Lemma~\ref{res:7.2}, we see that $d$ is
inertial. We use the source algebra description over \(k\)
by reduction as in Proposition~\ref{res:4.4}. The permutation
basis of the Dade algebra ensures that its fixed algebra reduces
onto the fixed algebra over \(k\), preserving primitivity.
Write $E=\ffOut_{\ffE}(R)$. The source algebra of $d$ has the form
\[
 A_d\cong \ffEnd_k(V)\otimes_k B,\qquad
 B=k[R\rtimes E],\qquad x\longmapsto \rho_V(x)\otimes x .
\]
Here the scalar twist splits since $E$ is cyclic. The indecomposable capped endopermutation module $V$ has torsion class since the Dade group of a cyclic $p$-group has torsion-free rank zero \cite{r11}.

Suppose next that $R\cong C_3^2$ and put $Z_1=O_3(Z(L))$.
As $R$ is noncentral, $|Z_1|=3$. The $3'$-group $E$ fixes $Z_1$
pointwise. Hence $|E|\leq2$ and $R=Z_1\times R_1$ with $R_1$
invariant under $E$. Control of fusion at $R$ gives
$\ffhyp(\ffE)=[R,E]\leq R_1$. Coarsen a hyperfocal grading of $A_d$
\cite{r46} to $R/R_1$ and let $B_1$ be the identity component.
Since $Z_1$ acts by central units, multiplication gives
$A_d\cong B_1\otimes_k kZ_1$. Use bars
for images in $k[L/Z_1]$. Factoring out the augmentation ideal of
$kZ_1$ identifies $B_1$ as an $R_1$-interior algebra with
$\bar i_d(k[L/Z_1]\bar d)\bar i_d$.

We claim that $\bar i_d$ is a source idempotent of $\bar d$.
Indeed $A_d^R=B_1^{R_1}\otimes_k kZ_1$ is local, so $B_1^{R_1}$
is local. Also $A_d(R)=B_1(R_1)\otimes_k kZ_1\ne0$, since the
action factors through $R_1$ and traces from subgroups not containing
$Z_1$ vanish. The map $x\mapsto\bar i_d x\bar i_d$ splits the
inclusion of $B_1$ into $k[L/Z_1]\bar d$ for conjugation by $R_1$.
Thus $\bar i_d$ has nonzero Brauer image at $R_1$, as claimed.
By the central quotient argument in Section~7 the natural map
from \(E\) onto \(\operatorname{Aut}_{\mathcal F_{\bar d}}(R/Z_1)\)
is surjective. Its kernel is trivial since \(E\) fixes \(Z_1\)
and preserves \(R_1\). Thus the quotient
fusion system has inertial quotient \(E\). If $|E|=2$
apply the calculation above. For $E=1$ use the
nilpotent block theorem. Its indecomposable capped source has
dimension one or two, since these are the only nonprojective
indecomposable modules for $C_3$. In either case
\[
 B_1\cong \ffEnd_k(V_1)\otimes_k k[R_1\rtimes E],
 \qquad V_1\cong k\ \text{or}\ \Omega_{R_1}(k).
\]
Inversion extends to the semidirect product, so we can use the prescribed identification of $R_1$. Inflation now gives the same description of $A_d$ as in the cyclic case, with $[V]$ torsion.

\smallskip\noindent\emph{The action on the source.}
Choose a $p'$-subgroup $U$ of the stabilizer $D_0$ of $(R,f)$ in $\Gamma$ mapping onto $\Gamma/\ffInt(L)$. Indeed $D_0$ maps onto this quotient by conjugacy of maximal pairs. For $D_1=D_0\cap\ffInt(L)$ and $S\in\ffSyl_p(D_1)$ the Frattini argument gives $D_0=D_1N_{D_0}(S)$. The subgroup $S$ is a normal Sylow subgroup of this normalizer. A Schur--Zassenhaus complement has the required property. Let \(\varphi:U\to\ffAut(R)\) be restriction. Its image normalizes
\(E\) since \(U\) fixes \((R,f)\), and hence centralizes \(E\)
since either \(R\) is cyclic or \(|E|\leq2\). For each \(u\in U\) choose a unit \(a_u\) of \((kLd)^R\)
carrying \(u(i_d)\) to \(i_d\) by conjugation. Such a unit exists
by conjugacy of the source idempotents belonging to \((R,f)\).
The restriction \(\theta_u\) of \(\operatorname{Int}(a_u)u\)
to \(A_d\) induces \(\varphi(u)\) on \(R\). The unit
\(a_u u(a_v)a_{uv}^{-1}\) commutes with \(i_d\). Multiplying it by \(i_d\)
gives a unit of \(A_d\) implementing \(\theta_u\theta_v\theta_{uv}^{-1}\), so the
outer classes give a homomorphism independent of the choices.

Under matrix Morita equivalence this class is represented by an automorphism of $B$ inducing $\varphi(u)$ on $R$. To see this, conjugate the two systems of matrix units into one another. Their diagonal right ideals are isomorphic by Krull--Schmidt cancellation in the two decompositions of the regular module into $\dim V$ isomorphic summands. The adjusted map is $1\otimes\beta$. Restricting simple modules to $R$ gives $\,{}^{\varphi(u)}V\cong V$, since $R$ acts trivially on every simple $B$-module and $E$ is cyclic. Thus $V\otimes M_1\cong V\otimes M_2$ as $(kR,B)$-bimodules, where $M_1,M_2$ are $B_B$ with left actions via $\beta|_R$ and $\varphi(u)$, respectively.

Tensor with $V^\vee$. In $\ffEnd_k(V)$ the trivial module occurs, and the remaining nontrivial transitive permutation summands are induced from proper subgroups. Write $H=R\rtimes E$. The endomorphism ring of either
$(kR,B)$-bimodule is isomorphic to $B^R$. This algebra is local.
Its image in $kE$ consists of scalars, since the conjugation orbits
on $Re$ have length greater than one for $1\ne e\in E$. The kernel
is nilpotent. Neither $M_i$ is relatively $R_0\times H$-projective
for $R_0<R$. For the usual bimodule this follows from its nonzero
Brauer quotient at $\Delta R$. Applying $\beta^{-1}$ moves a twist
of the left embedding to a right algebra twist. The other change of
embedding extends to an automorphism of $H$ fixing $E$, since
$\varphi(U)$ centralizes $E$ by cyclicity of $R$ or $|E|\leq2$.
Right twists and their inverses commute with induction on the left.
In contrast, $k[R/R_0]\otimes_k M_i$ is induced from $R_0\times H$.
In $\ffEnd_k(V)\otimes_k M_i$ the summands whose vertices project
onto $R$ are therefore copies of $M_i$, with the same positive
multiplicity on both sides. Krull--Schmidt gives $M_1\cong M_2$.
A right $B$-linear isomorphism is left multiplication by a unit, giving the desired inner adjustment.

Remove the automorphism of $B$ acting as $\varphi(u)$ on $R$ and fixing $E$. The ratios of the images of the units of $E$ to those units form a cocycle in $(B^R)^\times$. Modulo the radical this gives a linear character. The remaining cocycle is a coboundary by induction on the radical powers and coprime averaging. Write \(\widehat E=\operatorname{Hom}(E,k^\times)\). For
\((u,\chi)\in U\times\widehat E\), let \(\beta_{u,\chi}\) act
on \(B\) by \(x\mapsto\varphi(u)(x)\) for \(x\in R\) and
\(e\mapsto\chi(e)e\) for \(e\in E\). These maps form an action.
The pairs for which \([\beta_{u,\chi}]\) equals the outer class
of \(\theta_u\) under matrix Morita equivalence form a subgroup
\(T_0\), by the two homomorphism laws. It is a \(p'\)-group and
projects onto \(U\) by the preceding cocycle calculation. Set
\[
 J=R\rtimes(\mu_{|E|}\times E),
\]
where the roots of unity act trivially. On \(J\) let \((u,\chi)\) send \((x,z,e)\) to
\((\varphi(u)(x),z\chi(e),e)\). On the summand for the natural
faithful character of \(\mu_{|E|}\) this induces \(\beta_{u,\chi}\).

\smallskip\noindent\emph{Realizing the matrix factor.}
In both cases let $Z_1=O_p(Z(L))$. The structural units of $Z_1$ are central in $A_d$, so $\rho_V(Z_1)$ consists of scalars and is trivial. Write $V$ as the inflation of $\bar V$ on $R/Z_1$. This is a capped endopermutation module with torsion class, by deflation. The simple-module argument above gives stability under $U$ and $E$, hence under $J\rtimes T_0$ since $R$ is a normal Sylow subgroup. Apply Lemma~\ref{res:4.2} to $(J\rtimes T_0)/Z_1$ and inflate. With $K,W_1$ as there, put $J_1=K\rtimes J$. Thus $Z_1$ is central in $J_1$, with the prescribed $T_0$-action. Let $e_V$ be an $R$-equivariant projection of $W_1$ onto $V$.
As in Lemma~\ref{res:4.3}, the idempotent $e_V\otimes 1_B$ of the
block $\ffEnd_k(W_1)\otimes_k B$ of $J_1$ gives a source algebra
isomorphic to $A_d$. For the corresponding source idempotents $i,j$,
the equivalence is induced by the bimodule
\[
 M=kLi\otimes_{A_d}jkJ_1.
\]
The splitting of multiplication over $kR$ makes $M$ a summand of $kLi\otimes_{kR}jkJ_1$, hence of $k[(L\times J_1)/\Delta R]$.

After the matrix equivalences on both sides, $M$ corresponds to the regular $B$-bimodule. On the right the action on $\ffEnd_k(W_1)$ is inner, implemented on $W_1$. Thus the action on $B$ is the chosen scalar twist and the specified action on $R$. On the left it has the same outer class by the cancellation argument. Twisting both actions on the regular bimodule by the same automorphism preserves its isomorphism class. Hence $M$ is $T_0$-invariant. The obstruction to an action is a cocycle in $Z(B)^\times$, the bimodule automorphism group. Its principal-unit part vanishes in cohomology by the radical filtration, and its scalar part is killed by a finite central $p'$-extension $T$ of $T_0$. The extension of $M$ is $p$-permutation since the index is prime to $p$.

\smallskip\noindent\emph{Replacing the orbit.}
Let $K_L$ be the product of the $n$ components in the orbit, and $\pi:L^n\to K_L$ the product map. Identify the components in this orbit with \(L\) by conjugation
with chosen elements of \(Y\). These identifications transport
\(d\) to the chosen blocks by Proposition~\ref{res:5.1} and give
a homomorphism \(Y\to\Gamma\wr S_n\). Form the fibre product
\[
 S_0=Y\times_{\Gamma\wr S_n}(T\wr S_n).
\]
An element is a pair consisting of $y\in Y$ and a choice of lift
to $T$ of the automorphism of $L$ induced at each coordinate by $y$. The multiplication map $Y^*=L^n\rtimes S_0\to Y$ is surjective, since multiplication by elements of $L^n$ changes each of these automorphisms by an inner automorphism. On the kernel the permutation is trivial and the labels lie in the $p'$-group $T^n$. The kernel of the label map there consists of tuples from $Z(L)^n$ with $Y$-coordinate determined by the tuple. Put $X^*=J_1^n\rtimes S_0$. The two groups have a common normal $p$-subgroup
\[
 C=\{(z,(\pi(z)^{-1},1)):z\in Z_1^n\}.
\]
Thus $Y^*/C\to Y$ has $p'$-kernel. Put $X=X^*/C$. Take the tensor product of the extended bimodules, let the permutation group act on its factors and apply Lemma~\ref{res:5.4}. The two actions of $z\in Z_1$ on $M$ agree by the balanced tensor description. In degree $h\in S_0$ of the induced bimodule, left multiplication by $c\in C$ equals right multiplication by $h^{-1}ch$, since the actions on $C$ agree. The two augmentation ideals therefore have the same image, also on the inverse bimodule. Both evaluation isomorphisms descend. Indeed, balancing the
quotient bimodules over the quotient algebra identifies their
tensor product with the original product modulo the common
augmentation ideal. On the two regular bimodules this is just
passage to the two quotient groups. On the left, take the summand corresponding to the trivial
character of the remaining kernel and then apply the block idempotent $a$.

Choose $U_0\in\ffSyl_p(S_0)$. By a change of coordinates using \(T^n\) we may suppose that
\(U_0\) acts by permutations alone. Use the given actions of \(T\)
on \(L\) and \(J_1\) simultaneously. Indeed, the stabilizer in $U_0$ of any coordinate has trivial
image in the $p'$-group $T$. The identification obtained from an orbit
representative is therefore independent of the chosen element of $U_0$. Now $\Sigma=R^n\rtimes U_0$ is Sylow in $X^*$. It contains $C$ since the image of $C$ in $S_0$ is a normal $p$-subgroup. Thus $\Sigma/C$ is Sylow in $X$ and embeds in $Y$. Before induction the restriction to the base groups extended by
diagonal \(U_0\) is a summand of the tensor power of the coset
permutation module above with simultaneous permutation. Take the
same split inclusion and retraction for \(M\) in each coordinate.
Their tensor powers commute with permutations, so this splitting
is \(U_0\)-equivariant without averaging over \(U_0\). The point stabilizers of this permutation module are conjugate
into \(\Delta\Sigma\). At the tuple of identity cosets the stabilizer is $(\Delta R)^n\rtimes U_0$ and the base is transitive. Inducing across the $p'$-index and applying diagonal induction preserves the vertex bound. Passing to orbits under the two copies of $C$ sends each stabilizer to its image. The resulting bound is $\Delta(\Sigma/C)$.
For the last projection let $D_*=\ker(Y^*/C\to Y)$.
Averaging over this normal $p'$-subgroup identifies the
trivial-character summand of the permutation module with the module
on $D_*$-orbits. The stabilizer of an orbit modulo $D_*$ is the image
of a point stabilizer. As $\Sigma/C$ embeds in $Y$, the resulting
stabilizer is still a graph. Multiplication by $a$ selects a direct summand.
Write \(\iota:\Sigma/C\hookrightarrow Y\) for the resulting
embedding. Apply the vertex argument of Lemma~\ref{res:5.3} to
the selected Morita bimodule. The vertex after multiplication by
\(i_0\) projects onto \(P\) and is contained in a conjugate of the
graph of \(\iota\). It is therefore the graph of an injection
\(\psi:P\to X\). Conjugating on the \(X\)-side, we may assume
\(\psi(P)\leq\Sigma/C\) and
\[
                 u=y_0\iota(\psi(u))y_0^{-1}\quad(u\in P)
\]
for a single \(y_0\in Y\). The remainder of the source idempotent
argument in that lemma gives a realization of \(A_0\) in \(X\)
with structural map \(\psi\).

We show that all \(X\)-conjugations between subgroups of
\(\Sigma/C\) occur in \(Y\) via \(\iota\). Take the full preimage of the domain in $\Sigma$ and lift the conjugating element to $(j,s)\in X^*$. Project each coordinate of $j$ to $R\rtimes E$, writing it as $b_i e_i$. For an element of the domain with $S_0$-coordinate $t$, the new coordinate is $v=sts^{-1}\in U_0$. Since both $t$ and $v$ act by permutations alone, the $T$-labels of $s$ agree along each resulting orbit. The $E$-entry in position $i$ is $e_i e_{v^{-1}i}^{-1}=1$, by membership in $R^n$. Choose a single set section from $E$ to $N_L(R,f)$ and replace $b_i e_i$ by $b_i$ times the chosen lift of $e_i$. Indeed if \(a_i\in R\) is the \(i\)-th base coordinate after
applying \(s\), then conjugation by the chosen replacements has
\(i\)-th coordinate
\[
 b_i\widehat e_i\,a_i\,\widehat e_{v^{-1}i}^{-1}b_{v^{-1}i}^{-1}
       =b_i\,e_i(a_i)\,b_{v^{-1}i}^{-1}.
\]
Here \(\widehat e_i=\widehat e_{v^{-1}i}\) by the use of a single
section. This is exactly the projected coordinate in \(X^*\).
Since the result lies in \(\Sigma\), its projection determines it.
The same choice works for every element of the domain and gives
the required conjugation in \(Y^*\), hence in \(Y\).

Conjugating these transporters by \(y_0\) shows that the torsion
class of \(W|_P\) from Proposition~\ref{res:5.1}, transported by
\(\psi\), is \(X\)-stable. Transport \(t\) through the source
isomorphism just obtained. Lemma~\ref{res:4.3} now restores the
original matrix factor over \(X\) without changing \(\nu(X)\).

Finally map $X^*$ to $(R\rtimes\ffAut(R))\wr S_n$ by the affine actions and to $Y/K_LZ$ by the $S_0$-coordinate. Denote the common kernel by $D_0^*$. Its projection to $S_0$ has $y\in K_LZ$ and trivial permutation. If the $T$-labels are trivial then $y\in Z(K_L)Z$. Also $D_0^*\cap J_1^n$ is a $p'$-group. Thus the elements with trivial base entries, trivial labels and $y\in O_p(Z(K_L))$ form a Sylow $p$-subgroup of $D_0^*$. It is central there, so the unique Hall \(p'\)-subgroup \(D'\)
of \(D_0^*\) is normal in \(X^*\). Over the identity coset of $Y/K_LZ$ the actions on individual coordinates in the affine image come from $N_L(R,f)$, hence have linear parts in $E$. Since \(D'\cap C=1\) and \(D'C/C\leq O_{p'}(X)\), we have
\(\nu(X)\leq |X^*:D'|/|C|\). Using \(|C|=|Z_1|^n\) gives
\[
 \nu(X)\leq (|R||E|/|Z_1|)^n |Z(K_L)|_p\, |Y:K_LZ|<|Y:Z|,
\]
since $|R||E|/|Z_1|\leq |N_L(R,f):Z(L)|<|L:Z(L)|$, $K_L/Z(K_L)\cong (L/Z(L))^n$ and $K_L\cap Z$ is a $p'$-group. This contradicts minimality.
\end{proof}

\begin{lemma}\label{res:8.2}
If \(L/Z(L)\) is a finite simple group of Lie type in defining
characteristic \(p\), then the defect group \(R\) of the covered
block \(d\) lies in the hyperfocal subgroup \(Q\) of \(a\).
\end{lemma}
\begin{proof}
Write \(\pi:L\to S=L/Z(L)\). We first dispose of
\(S={}^2G_2(3)'\simeq\operatorname{PSL}_2(8)\) at \(p=3\).
Its Schur multiplier is trivial \cite{r15}, so \(L=S\).
A Sylow \(3\)-subgroup is the cyclic nonsplit torus of order nine.
Each nonidentity element in it has two distinct eigenvalues over
\(\mathbb F_{64}\) and centralizer this torus. Thus \(C_L(R)\)
is a \(3\)-group since \(R\ne1\). Its only block is principal,
so \(d\) is principal by Brauer's third main theorem. Section~7
gives \(R\leq Q\).

In the remaining cases \(S\) has local characteristic \(p\)
by Borel--Tits \cite[Section~3.1]{r25}. In particular
\(C_S(V)=Z(V)\) for every nontrivial \(p\)-radical subgroup
\(V\) of \(S\). First divide \(L\) by \(Z(L)_p\), writing
bars for the images. The group \(\bar R\) is a defect group
of \(\bar d\), hence radical by Brauer's first main theorem.
It remains radical in \(S\). Indeed the preimage of \(\pi(R)\)
in \(\bar L\) has a unique Sylow \(p\)-subgroup \(\bar R\),
since the remaining kernel is central of \(p'\)-order. The
normalizers thus map onto one another, and a larger normal
\(p\)-subgroup downstairs would lift to a larger one upstairs.
Now \(\pi(R)\ne1\) by noncentrality. It follows that
\(C_{\bar L}(\bar R)=Z(\bar R)\overline{Z(L)}\). The local
block there is determined by its central character, so the whole
normalizer fixes it. Its inertial quotient is a \(p'\)-group,
and the normalizer condition in a Sylow subgroup forces \(\bar R\),
hence \(R\), to be Sylow.

We next show that a \(p'\)-automorphism \(\alpha\) of \(S\)
fixing a nontrivial self-centralizing \(p\)-subgroup \(V\)
pointwise is trivial. For \(g\in N_S(V)\) we have
\(g^{-1}\alpha(g)\in Z(V)\). Since \(\alpha\) fixes this element,
its order divides \(|\alpha|\), hence it is trivial. Ascending
through normalizers in a Sylow subgroup \(S_p\) containing \(V\)
shows that \(\alpha\) fixes \(S_p\) pointwise. Each successive
subgroup is self-centralizing since it contains \(V\). In relative
rank at least two apply the same argument to the unipotent radicals
of the minimal standard parabolics containing the chosen Borel.
These radicals are nontrivial and \(p\)-radical, and their normalizers
generate \(S\). In rank one, \(\alpha\) acts on the cosets of
\(N_S(S_p)\) and fixes the base point. By the rank-one Bruhat
decomposition \(S_p\) is regular on the other cosets. The centralizer
of this regular action is a \(p\)-group, so \(\alpha\) fixes every
coset. Faithfulness of the coset action gives \(\alpha=1\).

Put \(S_p=\pi(R)\), \(\mathcal F=\mathcal F_{S_p}(S)\) and
\(H=\pi(R\cap Q)\unlhd S_p\). Let \(V\) be fully normalized, centric
and radical in \(\mathcal F\). Then \(O_p(N_S(V))=V\).
Indeed its image in \(\operatorname{Out}_{\mathcal F}(V)\) is
trivial, and \(VC_S(V)/V\) has \(p'\)-order by centricity.
Thus \(C_S(V)=Z(V)\).

Let \(V_1=R\cap\pi^{-1}(V)\), a Sylow \(p\)-subgroup of the
preimage. Then \(C_L(V_1)=Z(V_1)Z(L)_{p'}\). Indeed any element
of this centralizer projects into \(V\), hence belongs to
\(V_1Z(L)_{p'}\). The same calculation for all conjugates of
\(V_1\) in \(R\) proves \(\mathcal E\)-centricity. Its normalizer
maps onto \(N_S(V)\) and fixes the local block since the central
character determines it. Perfectness makes
\(\operatorname{Aut}(L)\to\operatorname{Aut}(S)\) injective.
By the preceding paragraph the second group of the pairing in
Lemma~\ref{res:7.1} is a \(p\)-group. Hence the pairing is trivial.
Every local \(p'\)-automorphism at \(V\) lifts, by taking the
\(p'\)-part of a representative in \(N_L(V_1)\), and its
commutators on \(V\) lie in \(H\).

Since \(V\) is fully normalized, \(\operatorname{Aut}_{S_p}(V)\)
is Sylow in \(\operatorname{Aut}_{\mathcal F}(V)\). Together with
the \(p'\)-elements it generates the latter group. Alperin's theorem
and the focal subgroup theorem therefore give
\[
 S_p=S_p\cap[S,S]=\operatorname{foc}(\mathcal F)
       \leq H[S_p,S_p].
\]
Thus \(S_p=H\), since \([S_p,S_p]\leq\Phi(S_p)\). We obtain
\(R=(R\cap Q) Z(L)_p\). Transfer from \(L\) to \(R/[R,R]\)
sends \(z\in Z(L)_p\) to \(z^{[L:R]}\) modulo \([R,R]\).
It is trivial since \(L\) is perfect. As \([L:R]\) is prime to
\(p\), this gives \(Z(L)_p\leq[R,R]\) and hence \(R\leq Q\).
\end{proof}

\section{Isolated series at good primes}
We take \(p\geq5\) except in Proposition~\ref{res:9.5}, which also
applies at three. As in Section~7, \(L\) is a component of \(Y\),
\(d\) is its covered block and \(\ffE\) is the fusion system of
\(d\) on its defect group \(R\leq P\). Our aim is to show that
\(R\leq Q\), where \(P\) and \(Q\) are the defect group and
hyperfocal subgroup of the covering block of \(kY\). Unless otherwise
specified, \(L=\ffG^F\) with \(\ffG\) simple and simply connected,
\(F\) an ordinary Frobenius endomorphism, and \(p\ne r\) good for
\(\ffG\), where \(r\) is the defining characteristic. The parameter \(s\) of \(d\) is isolated by
Proposition~\ref{res:6.3} in the cases to which it applies.

For a central quotient with \(p'\)-kernel, each \(p\)-subgroup has
a unique lift of the same order, since the kernel is central.
Normalizers and centralizers therefore lift surjectively. The
blocks with trivial kernel character give the quotient blocks
with their Brauer pairs. The allowed automorphisms lift to the
standard cover, and the local simple modules inflate, so the
pairing \eqref{eq:7.1} may be computed there. Central quotients
in type \(A\) with kernel divisible by \(p\) are treated separately
in Proposition~\ref{res:9.5}.

\subsection{The local order calculation}
\begin{lemma}\label{res:9.1}
Let \(\ffM\) be an \(F\)-stable Levi subgroup with simply connected
derived group, where \(F\) is an ordinary Frobenius endomorphism.
Suppose \(p\) is good for the derived group,
\(p\nmid|Z(\ffM)/\ffZ(\ffM)|\), and each rational factor of
\([\ffM,\ffM]^F\) is quasisimple or one of
\(\ffSL_2(2),\ffSL_2(3),\ffSU_3(2),\ffSp_4(2)\).
Let \(b_M\) be a block of \(M=\ffM^F\) with defect group \(B\)
and dual parameter \(t\). Suppose \(M\unlhd X\), where \(X\)
permutes the rational derived factors and induces standard
automorphisms on them. If a block of \(X\) covering \(b_M\)
has a single simple module up to isomorphism, then
\[
 |B|=|\ffZ(C^\circ_{\ffM^*}(t))^F|_p . \tag{9.1}\label{eq:9.1}
\]
\end{lemma}
\begin{proof}
Put \(\ffH=[\ffM,\ffM]\). Its rational group is a direct
product of groups \(H_i\), one for each \(F\)-orbit of simple
factors. By Lemma~\ref{res:7.3} the simple modules of each
factor block under \(b_M\) form a single automorphism orbit.
Indeed the covering block also covers the chosen block of
\(\ffH^F\), and we may first pass to its inertia group.

Choose a product \(\ffT_0\) of \(F\)-stable maximal tori of the
orbit products, containing \(Z(\ffH)\). Form the regular embeddings
\[
 \widehat{\ffM}=(\ffM\times\ffT_0)/\Delta^-Z(\ffH),\qquad
 \widehat{\ffH}=(\ffH\times\ffT_0)/\Delta^-Z(\ffH),
 \qquad \Delta^-z=(z,z^{-1}).
\]
Here we take the quotient by the full central subgroup scheme.
Both centres are connected since \(\ffM=\ffZ(\ffM)\ffH\).
Write \(\widehat M=\widehat{\ffM}^F\) and
\(\widehat H=\widehat{\ffH}^F=\prod_i\widehat H_i\).
Take a block of \(\widehat M\) covering \(b_M\), and a block
of \(\widehat H\) beneath it. Choose the latter compatibly by
restricting an ordinary character of the covering block having
a constituent in \(b_M\), and then taking a common constituent
on \(\ffH^F\). Thus the factor blocks on \(\widehat H_i\) cover
blocks of \(H_i\) of the kind just considered. By the first
identity of \cite[Lemma~7.4]{r8}, applied to the regular embeddings,
the parameter \(\hat t\) of the covering block maps to \(t\)
up to rational conjugacy, and its image on the dual of
\(\widehat{\ffH}\) has the factor parameters \(\hat t_i\).
Denote the defect groups upstairs by \(\widehat B,\widehat B_i\).

Write \(\mathbf C_i=C_{\widehat{\ffH}_i^*}(\hat t_i)\),
\(C_i=\mathbf C_i^F\), \(Z_i=\ffZ(\mathbf C_i)^F\). Here
\(\widehat{\ffH}_i\) denotes the corresponding orbit product.
We claim that
\[
             |\widehat B_i|=|Z_i|_p .
\]
For an orbit of length \(a\) we may first project onto one
factor with endomorphism \(F^a\). This identifies the fixed
groups and their series by \cite[Corollary~8.8]{rTaylor} and
also the rational connected centres of the centralizers, by
projection of the dual tuples.

Suppose \(H_i\) is quasisimple. We use the degree calculation in
the proof of Jiang, Zhang and Zhou \cite[Lemma~3.5]{rJZZ} with
the whole group as Levi. We spell out why this calculation works
for our choice of torus in the regular embedding. The intersection of the block of \(H_i\) with the specified
series is invariant under the block stabilizer, since standard
automorphisms permute the series for \(p'\)-parameters. Its
restrictions to \(p\)-regular elements are linearly independent,
as in the proof of \cite[Lemma~3.5]{rJZZ}. Thus the orbit hypothesis
and \cite[Lemma~3.2]{rmns} give a single orbit on this intersection. The group
induced by \(\widehat H_i\) on \(H_i\) is the full inner-diagonal
group by connectedness of the enlarged centre and Lang's theorem.
It is normal in the standard automorphism group. The inner-diagonal
orbits meeting this set therefore have equal lengths. Restriction
is multiplicity free \cite[Proposition~15.6 and Theorem~15.11$'$]{rCE}, so Clifford theory gives equal degrees in
the intersection of the lifted block with the series of \(\hat t_i\).
Here we use that the restrictions have constituents in the chosen
lower block, since the covered blocks are conjugate. This intersection
is a basic set by \cite[Lemma~3.7]{rmns}. Thus it contains a
height-zero character, since otherwise the degrees of all ordinary
characters in the lifted block would be divisible by an extra
factor \(p\). Hence every character in the intersection has height
zero. The centralizer
\(\mathbf C_i\) is connected. For a character \(\psi\) in this
intersection, the unipotent characters in the block of its Jordan
correspondent \(\eta\) all have equal degree. Indeed their Jordan
correspondents lie in the same lifted block by
\cite[Lemmas~3.3--3.5]{rJZZ}, including the exclusion of a
nontrivial twin block in type \(E_8\). By the proof of
\cite[Lemmas~3.1 and~3.2]{rJZZ}, the corresponding unipotent
block on the simply connected cover of the derived group of
\(\mathbf C_i\) has defect zero. Thus
\(\eta(1)_p=|C_i:Z_i|_p\). The Jordan degree formula gives
\[
 \frac{|\widehat H_i|_p}{|\widehat B_i|}
  =\psi(1)_p
  =|(\widehat{\ffH}_i^*)^F:C_i|_p\,|C_i:Z_i|_p
  =\frac{|\widehat H_i|_p}{|Z_i|_p}.
\]

For the small factors first work before the regular embedding.
The first three groups have order prime to \(p\), as does
\(\ffSp_4(2)\) unless \(p=5\). In \(S_6\simeq\ffSp_4(2)\)
a Sylow \(5\)-subgroup is self-centralizing with automizer \(C_4\).
There is just one block of positive defect, by Brauer correspondence.
It is principal with four simple modules, one trivial, contradicting
the orbit condition. The selected block thus has defect zero.
A rational element of order five in the connected centre of the
dual centralizer would commute with the \(5'\)-parameter in
\(S_6\), forcing that parameter to be \(1\). The unextended dual
group has trivial connected centre. Thus on both sides the
\(p\)-part before extension is one. The centres of these small
factors have order prime to \(p\). The central torus added by the
regular embedding therefore contributes the same factor
\(z_i=|Z(\widehat{\ffH}_i)^F|_p\) to both sides, by the central
product and dual torus calculations below.

For all \(i\) use this notation \(z_i\), and put
\(z_M=|\ffZ(\ffM)^F|_p\) and \(\hat z=|Z(\widehat{\ffM})^F|_p\).
On the group side we have
\[
 |\widehat B|=|B|\,\hat z/z_M
             =\hat z\prod_i (|\widehat B_i|/z_i).
\]
In fact \(MZ(\widehat{\ffM})^F\) has \(p'\)-index in \(\widehat M\)
since the obstruction lies in \(H^1(F,Z(\ffM))\), of order prime
to \(p\) by hypothesis and Lang's theorem. Also
\(\widehat H Z(\widehat{\ffM})^F=\widehat M\) since the intersection
of the two algebraic factors is the connected centre of
\(\widehat{\ffH}\). In each central product the defect order is
divided by the \(p\)-part of the intersection.

For \(\mathbf A=\ffM,\widehat{\ffH}\) let \(\mathbf D_A\) be
the connected centralizer of the image of \(\hat t\) in
\(\mathbf A^*\), and put
\(\widehat{\mathbf D}=C^\circ_{\widehat{\ffM}^*}(\hat t)\).
The dual map has central torus kernel
\(\mathbf S_A=(\widehat{\ffM}/\mathbf A)^*\) and gives an exact sequence
\[
 1\longrightarrow\mathbf S_A\longrightarrow
 \ffZ(\widehat{\mathbf D})\longrightarrow \ffZ(\mathbf D_A)
 \longrightarrow1 .
\]
Indeed the roots taking value one correspond under the map, so
the connected centralizers map onto one another and their derived
groups are isogenous. This gives surjectivity on connected centres
by dimension. Lang's theorem and equality of orders of dual tori give
\[
 |\ffZ(\widehat{\mathbf D})^F|_p
 =(\hat z/z_M)|\ffZ(\mathbf D_M)^F|_p
 =\hat z\prod_i (|Z_i|_p/z_i).
\]
Here the quotient tori have the indicated orders since the
maps from \(Z(\widehat{\ffM})\) onto them have kernels
\(Z(\ffM)\) and \(Z(\widehat{\ffH})\), respectively, and tori
isogenous over the ground field have equal rational orders.
Comparing the two formulas proves \eqref{eq:9.1}.
\end{proof}

\begin{lemma}\label{res:9.2}
Let \(L=\ffG^F\) be of type other than \(A\) and suppose the
parameter \(s\) of \(d\) is isolated. Let \((R,f)\) be the chosen
maximal \(d\)-Brauer pair and put \(\ffE=\mathcal F_d\).
Let \(B\leq R\) be abelian and \(\ffE\)-centric, and let
\((B,f_B)\leq(R,f)\) be the corresponding \(d\)-Brauer pair.
In \(\ffM=C_{\ffG}(B)\) choose a torus pair \((\ffT,\theta)\)
for the series of \(f_B\) and let \(t\) be its dual parameter
in the dual torus. For every root \(\alpha\) of \(\ffG\) relative
to \(\ffT\) with \(\alpha^\vee(t)=1\) and \(\alpha|_B\ne1\),
suppose \(U=\ker(\alpha|_B)\) is fully centralized in \(\ffE\)
and \(C_R(U)=B\). Then there exists \(W_0\leq\ffAut_{\ffE}(B)\) with
\[
 C_B(W_0)=1,\qquad [B,W_0]\leq Q.
\]
If \(B=R\), then \(R\leq Q\).
\end{lemma}
\begin{proof}
Since \(\ffG\) is simple of type other than \(A\), the good
prime \(p\) is very good. Thus for every set of roots, the
quotients of the character and cocharacter lattices by the
lattices generated by these roots and their coroots, respectively,
have no \(p\)-torsion \cite[Lemma~2.12]{r27}. Hence the common kernel of the roots has component group of order prime to $p$. Centralize the elements of $B$ successively. At each step the semisimple centralizer is connected because the derived group is simply connected. The element belongs to the connected centre of its centralizer by the lattice observation. Centralizing this torus gives the same group, a Levi with simply connected derived group. Thus $B$ is toral and both $\ffM$ and $\ffM_U=C_{\ffG}(U)$ are connected Levis. Since the block of $C_L(B)$ has central defect $B$, we have $B=(\ffZ(\ffM)^F)_p$. Along $U\leq B$ the same torus pair gives $t$ in both dual Levis and in $\ffG^*$ by \cite[Theorem~4.14]{r8}. Indeed \(\ffT\) contains \(B\) and is maximal in all three
groups. Centralize one element at a time. In each cyclic step
the torus already has full rank, so the construction in
\cite[\S\,4.C]{r8} leaves the torus pair unchanged.

Fix one of the indicated roots and put \(U=\ker(\alpha|_B)\).
By full centralization and \(C_R(U)=B\), the block \(f_U\) of
\(C_L(U)\) has maximal pair \((B,f_B)\). We have
\[
 C_{C_L(U)}(B)=C_L(B),\qquad
 N_{C_L(U)}(B,f_B)/C_L(B)=C_{\ffAut_{\ffE}(B)}(U),
\]
where the centralizer on the right fixes \(U\) elementwise.
It is a \(p'\)-group because the defect group \(B\) is abelian.

Let \(K_B\) be the left kernel of \(\kappa_B\).
Suppose \(C_{K_B}(U)=1\). Use the construction in the first
paragraph of the proof of Lemma~\ref{res:7.2} for \(f_U\).
Let \(T_B\) consist of the allowed automorphisms fixing \(B\)
pointwise and stabilizing \(f_B\). They preserve \(f_U\) by
uniqueness of subpairs. Use the group generated by their restrictions
to \(C_L(U)\) and the inner automorphisms of \(C_L(U)\). Its
pointwise stabilizer of \(B\) preserving \(f_B\) is precisely
the image of \(T_B\), since the inner automorphisms fixing \(B\)
pointwise come from \(C_L(B)\). The local simple representation and
each scalar in \eqref{eq:7.1} are unchanged on restriction,
so the new left kernel is \(C_{K_B}(U)\). Thus the construction
gives a covering block with abelian defect and trivial inertial
quotient. It is nilpotent and has one simple module. The induced
automorphisms permute the rational derived factors, since they
permute the algebraic factors of the centralizer compatibly with
\(F\). This also holds for an exceptional isogeny, which permutes
the factors on geometric points. The possible nonquasisimple
factors of these ordinary Levis are among the small groups in
Lemma~\ref{res:9.1}. Indeed a Levi factor of type \(G_2\) would
require the whole group to have that type, and \(G_2(2)\) is not
a quasisimple component. The lattice observation gives the condition
on the centres. Apply that lemma to \(f_U\) and to the block
\(f_B\) of central defect, which itself has one simple module.

For $X=B,U$ put $\mathbf D_X=C^\circ_{C_{\ffG}(X)^*}(t)$. In the common dual torus $\ffZ(\mathbf D_U)\leq\ffZ(\mathbf D_B)$ and $\ffZ(\ffM^*)\leq\ffZ(\mathbf D_B)$. All three rational \(p\)-parts have order \(|B|\) by
\eqref{eq:9.1} and duality of the central tori up to isogeny.
Since two of them lie in the third we obtain
\[
 (\ffZ(\mathbf D_U)^F)_p=(\ffZ(\mathbf D_B)^F)_p
                        =(\ffZ(\ffM^*)^F)_p .
\]
But \(\alpha^\vee\) is a root of \(\mathbf D_U\). Intersect
\(\ffZ(\ffM)\) with the kernels of the orbit of \(\alpha\)
under normalized Frobenius, and make the dual intersection with the orbit of
\(\alpha^\vee\). Their identity components have equal rational
orders. Indeed an invariant inner product identifies the defining
orthogonal subspaces over \(\mathbb Q\), and inversion of the
finite-order part of Frobenius preserves its characteristic
polynomial. Both intersections have component groups of order
prime to \(p\), since their component groups embed in those of the common
kernels for the Levi roots together with the indicated orbit,
or for the corresponding coroots. Apply the lattice observation. The first intersection
loses a nontrivial part of \(B\) since \(\alpha|_B\ne1\). The dual
one retains the entire \(p\)-part by the displayed equality and
\(F\)-stability of \(\mathbf D_U\), a contradiction.

Choose $1\ne w_\alpha\in C_{K_B}(U)$. An automorphism trivial on both \(U\) and \(B/U\) belongs to a
\(p\)-group, since the group of such automorphisms embeds in
\(\operatorname{Hom}(B/U,U)\). Hence \(w_\alpha\) acts nontrivially
on \(B/U\). The quotient is cyclic and \(w_\alpha\) has \(p'\)-order, so
\(C_B(w_\alpha)=U\). Lemma~\ref{res:7.1} puts its commutators in $Q$. The roots with $\alpha^\vee(t)=1$ span the rational root space by isolation, so their common kernel has order prime to $p$. Take $W_0=\langle w_\alpha\rangle$. If $B=R$, then $p\nmid|W_0|$ and coprime action gives $R\leq Q$.
\end{proof}

\subsection{The abelian subgroup in a nonabelian defect group}
\begin{lemma}\label{res:9.3}
Let \(\ffE\) be a saturated fusion system on the \(p\)-group \(R\),
where \(p\geq5\) and
\[
 R=\prod_i (A_i^{m_i}\rtimes S_i),\qquad B=\prod_i A_i^{m_i}. \tag{9.2}\label{eq:9.2}
\]
Here \(A_i\) is a nontrivial cyclic \(p\)-group and \(S_i\) a
\(p\)-subgroup of the symmetric group on the \(m_i\) coordinates,
acting by permutation.
Then \(B\) is characteristic in \(R\), centric in any fusion
system on \(R\), and determined as a subobject of \(R\) by the
category \(\ffE\) alone. If \(U\leq B\) and \(B/U\) is cyclic,
then \(C_R(U)=B\) and \(U\) is fully centralized in \(\ffE\).
Consequently an equivalence of Brauer categories for defect
groups of this isomorphism type preserves the property that
every subgroup of order \(p\) is conjugate into \(B\).
\end{lemma}
\begin{proof}
Put $m=\sum_i m_i$. For an abelian subgroup $A$ with nontrivial permutation image $V$, write $n_j$ for its orbit lengths. The image on each orbit is regular and $A\cap B\leq C_B(V)$. Hence the minimal number of generators satisfies
\[
 d(A)\leq \sum_j(1+\log_p n_j)<m-1,
\]
since a nontrivial orbit has length at least five. Thus $\Omega_1(B)$ is the unique elementary abelian subgroup of rank $m$. Every isomorphic copy of $U$ lies in $B$, since $d(U)\geq m-1$. A nonidentity $p$-permutation has fixed space of codimension at least $p-1$ on $\Omega_1(B)$, so the centralizer of each copy is $B$. The same holds for $B$ itself.

We may work below a fixed maximal pair. The resulting full
subcategory is equivalent to the Brauer category by conjugacy
of maximal pairs. Every fusion morphism is a monomorphism and factors as an isomorphism onto its image followed by inclusion. Hence the poset of subobjects of each object is its subgroup lattice. The maximum length of a strict chain is the base $p$ logarithm of the order. Thus an equivalence recognizes $R$ as the unique object of largest order up to isomorphism. It recognizes elementary abelian subgroups by the condition that the meet of their maximal proper subobjects is trivial. In particular $D_1=\Omega_1(B)$ is intrinsic. Saturation gives $O_p(\ffAut_{\ffE}(R))=\ffInt(R)$. Its subgroup fixing $D_1$ pointwise consists of conjugations by $C_R(D_1)=B$. The largest subobject on which all these conjugations are the identity is $C_R(B)=B$. These descriptions involve only equality of morphisms and inclusion of subobjects, so are preserved by equivalences. In particular fusion of an
object of order \(p\) into \(B\) is equivalent to the existence
of a morphism from it to \(D_1\).
\end{proof}

\begin{proposition}\label{res:9.4}
Let \(L\) have type \(B,C,D\) with natural Frobenius or type
\(E\) with ordinary Frobenius, and let \(p\geq5\) be good.
If the parameter of \(d\) on the simply connected cover is
isolated, then its defect group \(R\) lies in the hyperfocal
subgroup \(Q\) of the covering block.
\end{proposition}
\begin{proof}
By Lemma~\ref{res:9.2} we may assume that $R$ is nonabelian. We prove \eqref{eq:9.2} with the $S_i$ generated by elements of order $p$, and show that every subgroup of order $p$ fuses into $B$ in $\ffE$.

\smallskip\noindent\emph{Normal subgroups of \(p'\)-index.}
We first show that fusion into a characteristic subgroup of a defect
group passes in both directions between a block of \(X\) and a block
it covers in \(N\unlhd X\), when \(p\nmid|X:N|\).
Choose maximal pairs \((D,e_D)\), \((D,f_D)\) with \(e_Df_D\ne0\).
Indeed the sum of the \(X\)-conjugates of the covered block acts as
the identity on the covering block. Apply \(\brmap_D\) at an upper
defect group, choose a surviving product and conjugate back to the
given lower block. The normal subgroup defect formula gives maximality
below. Descending along normal steps as in Lemma~\ref{res:7.1} gives
\(e_Uf_U\ne0\) at each \(U\leq D\).

Put \(H=C_X(U)\) and \(K=C_N(U)\). An automorphism of \(p\)-power
order in the upper system at \(U\) is induced by a \(p\)-element
\(n\in N_X(U,e_U)\), by taking the \(p\)-part of a representative.
Then \(n\in N\). It permutes the \(H\)-orbit of \(f_U\), the blocks
covered by \(e_U\). It commutes on this orbit with \(H\) since
\([n,H]\leq K\). The orbit has \(p'\)-size, so \(n\) fixes a point
and hence every point. This gives the same automorphism below.

Conversely, if \(U\) is centric below, \(f_U\) has defect
group \(Z(U)\). The argument for arbitrary normal inclusions in
the proof of Lemma~\ref{res:7.2} lifts every local \(p\)-automorphism
at \(U\) from the lower system to the upper one. The generation argument
of Lemma~\ref{res:7.2} now applies in either direction. The final
automorphism of \(D\) may be discarded because the target subgroup
is characteristic.

\smallskip\noindent\emph{Reduction to unipotent blocks.}
For \(s=1\) work in \(L\). Otherwise we use
\cite[Theorem~1.4(A), (B.4)]{rEng} with the Mackey formula of
\cite{r9}. The field restrictions are checked below. This gives
both an isomorphism of defect groups and an equivalence of Brauer
categories with a unipotent block of the rational Jordan group \(J\).
Its algebraic identity component is dual to the full-rank semisimple
group \(C^\circ_{\ffG^*}(s)\). Let \(J_0\) be the image of the
rational points of the simply connected cover of the identity
component. Conjugation lifts to this cover, so \(J_0\unlhd J\).
The kernel and \(|J:J_0|\) have order prime to \(p\).
Indeed the Cartan determinant of the full-rank subsystem is prime
to \(p\) by \cite[Lemma~2.12]{r27} applied to roots and coroots.
The rational cokernel in the connected group embeds in the first
cohomology of the central kernel. The component group embeds in
the centre of the simply connected cover of \(\ffG^*\), also of
\(p'\)-order.

Choose a covered unipotent block on the connected side and a
unipotent character in it. Pullback along the central isogeny is
unipotent and irreducible by
\cite[Proposition~15.9 and Theorem~17.1]{rCE}. This gives a block
of \(J_0\) covered by the chosen block and, on inflation, a product
of unipotent factor blocks. The central \(p'\)-kernel preserves
Brauer pairs at the trivial kernel character. For a product we
can fuse the projections of a subgroup of order \(p\) independently,
omitting trivial projections. Once \eqref{eq:9.2} is established
on the product, the preceding argument and Lemma~\ref{res:9.3}
transfer fusion into \(B\) first to \(J\) and then to \(L\).

\smallskip\noindent\emph{Classical factors.}
On the natural dual space an eigenvalue other than $1,-1$ gives a general linear factor with positive-dimensional centre in the connected centralizer. The same holds for a two-dimensional special orthogonal factor. Isolation excludes both. In odd characteristic Frobenius may interchange the two eigenspaces after a central lift. Taking one factor per orbit gives natural classical groups over the corresponding extension fields, including the natural graph involution in even orthogonal type. In characteristic two isolation forces \(s=1\)
by \cite[Example~4.8]{rIso}. In type \(B\)
in this characteristic the special isogeny identifies the finite
group with the symplectic group. We use its symplectic module
throughout, including in the calculation with weights below.
Thus \(q=2\) requires no Mackey formula. For \(q>2\) we may apply
\cite{r9}.

Consider a unipotent block of a natural symplectic or special
orthogonal group over \(\mathbb F_{q_i}\), with nontrivial defect
group \(D\). Choose \(z_1\in Z(D)\) of order \(p\).
The natural module \(V\) is the orthogonal sum of its fixed space and
\([V,z_1]\), both nondegenerate, since \(z_1\) is semisimple and
the form pairs inverse eigenvalues. On the second summand, grouping
these pairs in Frobenius orbits gives rational centralizer factors
\(\ffGL_m^\epsilon(q_i^e)\), where \(e=\operatorname{ord}_p(q_i^2)\),
\(q_i^e\equiv\epsilon\pmod p\), and the negative sign denotes a
unitary group. The algebraic centralizer is connected. The local
block has defect group \(D\) and is unipotent by
\cite[Theorem~4.14]{r8}. Indeed a maximal torus of the centralizer
is still maximal in the ambient group, so the map on torus pairs
leaves the torus character unchanged. Each linear or unitary factor block is
principal by the core description \cite{r24,r13}, since its signed
field size is one modulo \(p\).

Repeat on the fixed summand whenever its factor block has positive
defect. Each step removes a nonzero subspace. The successive elements
\(z_j\) act on disjoint summands and are central in \(D\) by the
product decomposition of the local defect group. Thus for
\(A=\langle z_j\rangle\leq Z(D)\) the block at \(A\) has defect
group \(D\) and is the product of these principal blocks and a
remaining block of defect zero, if present. Its fusion is contained
in the original block fusion. Indeed the conjugating elements
centralize \(A\), and the local subpairs at \(AU\), \(U\le D\),
are the original subpairs there by transitivity of Brauer pairs.

A Sylow subgroup of each linear or unitary factor is
\(C^m\rtimes S\), with \(C\) cyclic of order \((q_i^e-\epsilon)_p\)
and \(S\in\ffSyl_p(S_m)\), by the order formula. Each element of
order \(p\) is conjugate into \(C^m\). In the unitary case the
eigenvalues have norm one, so distinct eigenspaces are orthogonal
and admit orthonormal bases. These conjugations give the required
fusion since the factor blocks are principal.

For a spin group use the central map to the natural special
orthogonal group. A unipotent character of the spin group is the
pullback of a unipotent character of the natural group by
\cite[Proposition~15.9 and Theorem~17.1]{rCE}. Thus the block on
the image \(\Omega\) is covered by the corresponding natural group
block. The kernel and the index of \(\Omega\) have order at most
two. Apply the normal subgroup argument above to \(\Omega\) and
then inflate through the central kernel. Types \(D_2,D_3\) give
products of rank-one groups or type \(A_3\), with the corresponding
twists and field extensions.

\smallskip\noindent\emph{Exceptional factors.}
For good primes the possibilities for nonabelian Sylow subgroups in type $E$ are $E_6,{}^2E_6,E_7$ at five and $E_7,E_8$ at seven, with $q\equiv\epsilon=\pm1\pmod p$. These restrictions apply to the ambient group and to the exceptional factors \cite[proof of Proposition~7.6]{r23}, by inspection of the $p$-parts of the order formula. In particular nonabelian $R$ in the ambient exceptional group forces $q>3$, so \cite{r9} gives the Mackey hypothesis of
\cite[Theorem~1.4]{rEng} before passage to the Jordan group. A unipotent block of such an exceptional factor with nonabelian defect is principal \cite[proof of Proposition~7.6]{r23}.

The Jordan factors are simply laced. Type $D$ was treated above, and the Weyl group of $D_4$ has order prime to $p$ in the triality case. For abelian factors take $S_i=1$. In type $A_{n-1}$ we have $n<2p$ and $p\nmid n$ by the rank bound and the Cartan determinant. If the signed field size has order \(h>1\) modulo \(p\), then
\(\lfloor n/h\rfloor<p\), so the Sylow subgroup lies in a product
of cyclic tori by the order formula. For signed field size $1$ modulo $p$ the unipotent block is principal. In the nonabelian case $p<n<2p$, so the determinant-one condition eliminates a coordinate fixed by the $p$-cycle. Diagonalization can be effected in the special group.

For an \(E\)-factor over \(\mathbb F_{q_i}\) with nonabelian
Sylow subgroup put \(q_i\equiv\epsilon\pmod p\) and choose a torus on which normalized Frobenius is $\epsilon$ times the identity. Use the longest element with the diagram involution in twisted $E_6$, and $-1$ in types $E_7,E_8$ for the negative sign. In split $E_6$ only the positive sign occurs. For rank $n$ the Sylow order is $p(q_i-\epsilon)_p^n$. The extended diagrams give a subsystem $A_p$, namely $A_5$ in $E_6,E_7$ or $A_7$ in $E_7,E_8$. The subsystem is \(F\)-stable since the normalized action on the
roots is scalar. On its simply connected cover we may take the
standard split or unitary action relative to the diagonal torus.
Indeed the remaining inner twist by the adjoint torus is removed
by Lang's theorem in that torus. The permutation matrix cycling
the first \(p\) coordinates has determinant one and is rational
in either model. Its image has order \(p\) and induces the
corresponding Weyl element. The coroot lattice of $A_p$ has determinant $p+1$, so it splits off orthogonally over $\mathbb Z_p$ with trivial action on the complement. Eliminate the last coordinate from the sum-zero lattice to obtain \eqref{eq:9.2}. Every element of order $p$ is geometrically conjugate into the $p$-torsion of the torus, which is rational. Connectedness of semisimple centralizers and Lang's theorem give rational conjugacy. The permutation Sylow groups are generated by elements of order $p$ by their iterated wreath product description on orbits of $p$-power length.

\smallskip\noindent\emph{Return to the component.}
Apply Lemmas~\ref{res:9.3} and~\ref{res:9.2} to the original block. We have $C_B(W_0)=1$. Since $p$ may divide $|W_0|$, we check that $[B,W_0]=B$.

In classical type decompose the natural module into weight spaces for $B$. Nontrivial weights occur in inverse pairs. The connected centre of the algebraic centralizer acts by independent inverse scalars on these pairs. A possible $\operatorname{SO}_2$ on the fixed space contributes no rational $p$-part by $B=(\ffZ(C_{\ffG}(B))^F)_p$. The rational normalizer permutes the Frobenius cycles of pairs, acting within a cycle by field powers and inversion. Thus it acts monomially on a cyclic decomposition of $B$. Central $2$-isogenies preserve these $p$-parts. In these coordinates $B/pB\cong B[p]$ as $W_0$-modules. On a transitive monomial summand invariants and coinvariants have equal dimension, one for a trivial stabilizer character and zero otherwise. The coinvariants therefore vanish.

In type $E$ let $Y_0$ be the cocharacter lattice of $\ffZ(C_{\ffG}(B))$ over $\mathbb Z_p$, with $F=q\tau$. Its rank is at least $p$ since some permutation is nontrivial. The complementary Levi root system has rank less than $p-1$. Its Cartan determinant is prime to $p$, so its coroot lattice splits off orthogonally for the normalized Weyl form. The ambient determinants are $3,2,1$. Thus the induced form on $Y_0$ is perfect and invariant under $\tau$ and $W_0$. The descriptions
\[
 B\cong Y_0/(q\tau-1)Y_0,\qquad B[p]\cong\ker(q\tau-1\mid Y_0/pY_0)
\]
give $(B/pB)^*\cong B[p]$, since $q\equiv q^{-1}\pmod p$. Again the coinvariants vanish. In both cases Frattini's argument gives $B=[B,W_0]\leq Q$.

By Lemma~\ref{res:7.2} every subgroup of $R$ of order $p$ is $\mathcal F_a$-conjugate to a subgroup of $B$. Strong closure of $Q$ and generation of $R$ by $B$ and elements of order $p$ give $R\leq Q$.
\end{proof}

\subsection{Type A}
\begin{proposition}\label{res:9.5}
Let \(p\) be odd and let \(L\) be a central quotient of
\(\ffSL_n(q)\) or \(\ffSU_n(q)\), with \(p\nmid q\).
If the parameter of the covered block \(d\) on the indicated
cover is isolated, then its defect group \(R\) satisfies \(R\leq Q\).
\end{proposition}
\begin{proof}
Write $\epsilon=1$ in the linear case and $-1$ in the unitary case. Put $\widetilde L=\ffGL_n^\epsilon(q)$ and $L_1=\ffSL_n^\epsilon(q)$. An isolated element of the adjoint dual group is trivial. More than one eigenvalue on lifting to the general linear group gives a proper Levi containing the connected centralizer. By \cite[Lemma~7.4]{r8} a covering block in \(\widetilde L\)
therefore has scalar \(p'\)-parameter. Twisting by the corresponding
inverse determinant character makes it unipotent and does not
change its restriction to \(L_1\). If \(p\mid q-\epsilon\), the
core classification \cite{r24} gives just one unipotent block of
\(\widetilde L\), the principal block. It covers the principal block
of \(L_1\) by the trivial character and covers no other block since
this one is invariant. Its image on every central quotient is again
principal, by the central block correspondence, including for a
central \(p\)-kernel. Now apply Proposition~\ref{res:7.4} to the
trivial character of the perfect component.

Suppose $e=\operatorname{ord}_p(\epsilon q)>1$. The determinant quotient and the centre of $L_1$ have order prime to $p$. We can thus work on \(L_1\). Choose a maximal pair of the covering
block compatible with the specified one on \(L_1\), as in the
normal subgroup argument of Proposition~\ref{res:9.4}, conjugating
by \(L_1\) if necessary. Let $w>0$ be the weight. Write the natural space as $V_0\oplus M$, orthogonally in the unitary case, with $\dim M=ew$, and put $J=\ffGL^\epsilon(M)$. By the maximal pair description \cite[3.6, 3.8, 4.17--4.19]{r13}, take $R\in\ffSyl_p(J)$. Its local block in the full group is the product of the defect-zero core block on $V_0$ and the principal block of $C_J(R)$. Here $R$ is the semidirect product of the $p$-parts of $w$ cyclic tori of order $q^e-\epsilon^e$ by a Sylow $p$-subgroup of $S_w$. Using the same element of order $p$ in every torus gives $z\in Z(R)$ without fixed points on $M$, since its eigenvalues are the $\epsilon q$-conjugates of a primitive $p$th root.

Let $U$ be centric in $\ffF_R(J)$. For $U\leq B\leq R$, the fixed space of $B$ is $V_0$ and $[V_0\oplus M,B]=M$, since $z\in U$. Thus
\[
 C_{\widetilde L}(B)=\ffGL^\epsilon(V_0)\times C_J(B).
\]
Successive subpairs inside this fixed decomposition again give the core block and a principal block at $U$. Since $Z(U)\in\ffSyl_p(C_J(U))$, the unique local simple module is trivial on $C_J(U)$.

Over the algebraic closure the centralizer of $U$ in the general linear group of $M$ is a product of general linear groups on multiplicity spaces. The determinant is $\prod_j\det_j^{d_j}$, where the dimensions $d_j$ of the irreducible constituents are powers of $p$. Write $g=\gcd_j d_j$. The character with exponents $d_j/g$ has connected kernel since this vector is primitive. Its $g$th power is the determinant, so torsion freeness of the character lattice implies equivariance for the same Frobenius on the target torus. Lang's theorem gives surjectivity on rational points. Taking $g$th powers permutes the group of order $q-\epsilon$. Hence $\det C_J(U)=\det\widetilde L$.

Consequently $C_{L_1}(U)$ maps onto $\ffGL^\epsilon(V_0)$. The local simple module remains irreducible on restriction. The unique covered local block has defect group $Z(U)$ since the index is prime to $p$. Compatibility along the chain of subpairs identifies this block with $f_U$. For any \(\ffE\)-conjugate \(U'\) of \(U\), the block \(f_{U'}\)
therefore has defect group \(Z(U')\). Since
\(U'\unlhd U'C_R(U')\), the subpair relation gives
\(\brmap_{C_R(U')}(f_{U'})\ne0\). Thus \(C_R(U')=Z(U')\),
which proves \(\ffE\)-centricity.

Each automorphism induced by $N_J(U)$ now has a representative $n$ of determinant one acting identically on $V_0$. It stabilizes \(f_U\) and induces the identity on the matrix
algebra of its simple module, so take \(u_n=1\) in \eqref{eq:7.1}. For every allowed $\sigma$ fixing $U$ pointwise, $\sigma(n)$ acts identically on $V_0$. Indeed semilinear maps transport the fixed and commutator spaces, and contragredience transports them to the corresponding dual summands. Hence $n\sigma(n)^{-1}$ acts trivially on the local simple module. Lemma~\ref{res:7.1} and Alperin's theorem put $\ffF_R(J)$ in the upper system. The determinant kernel is generated by elements of the defining characteristic and the determinant quotient has order prime to $p$. Thus \(O^p(J)=J\), and the group hyperfocal theorem gives
\(R=R\cap O^p(J)\leq Q\).
\end{proof}

\subsection{Small Weyl groups and exceptional Steinberg maps}
If $p\nmid |W(\ffG)|$, every finite $p$-subgroup of $\ffG$ is toral. Take a split field containing its elements and the $p$th roots of unity. By the order formula the split torus contains a Sylow $p$-subgroup, since $p$ divides none of the fundamental degrees. In types $G_2,F_4,{}^3D_4$ Lemma~\ref{res:9.2} with $B=R$ settles the isolated case.

\begin{proposition}\label{res:9.6}
Let \(p\geq5\) and let \(L\) have type \({}^2B_2(q)\), \({}^2G_2(q)\)
or \({}^2F_4(q)\), where \(q=r^{2a+1}\), \(a\geq1\), and \(r\) is the
defining prime. If the parameter \(s\) of \(d\) on the standard
cover is isolated, then its defect group \(R\) satisfies \(R\leq Q\).
\end{proposition}
\begin{proof}
The standard centres are trivial. The torus argument above applies after passage to a split extension. Thus $R$ is abelian. Centralizing its elements successively as in Lemma~\ref{res:9.2} gives a connected Levi centralizer. For an $F$-stable torus $\mathbf S$ of dimension $m$ we have
\[
 \dim_{\mathbb F_p}\mathbf S^F[p]\leq m/2.
\]
Indeed, on a containing rational maximal torus, $F/\sqrt q$ belongs to the extended Weyl group obtained by adjoining the normalized exceptional isogeny. Its order \(h\) has no prime divisor other than two or three. On the
cocharacter lattice of \(\mathbf S\) the operator \(F\) satisfies
\(F^{2h}=q^h\). The polynomial \(X^{2h}-q^h\) is separable modulo
\(p\), so different eigenvalues remain distinct on reduction.
The required dimension is the multiplicity of \(1\) on this
lattice modulo \(p\). Each eigenvalue in characteristic zero has
absolute value \(\sqrt q\), hence is nonrational and has a distinct
conjugate of the same multiplicity. This proves the bound.

In rank two the centralizer of a nontrivial $R$ is a torus. Otherwise it has roots of both lengths, hence full semisimple rank, whereas $R$ lies in its connected centre by the lattice criterion of Lemma~\ref{res:9.2}. The same argument in rank four applies to noncyclic $R$, since the centre would have dimension at most two. In these toral cases $R$ is the entire rational $p$-part of the torus. The local character has dual parameter conjugate to $s$ by \cite[Theorem~4.14]{r8}. For \(s=1\) the torus block is principal. Brauer's third main
theorem and Proposition~\ref{res:7.4} then give \(R\leq Q\).

For Suzuki groups the identity is the only isolated parameter
by \cite[Example~4.8]{rIso}, which applies to every isogeny type
of \(B_2\) in characteristic two. The two remaining dual groups, of types
\(G_2\) and \(F_4\), are simply connected with trivial centre.
By \cite[Proposition~4.9 and Table~I]{rIso} the nonidentity
possibilities come from nodes with highest-root coefficient greater
than one and prime to \(r\). The coefficients are respectively
\(3,2\) and \(2,3,4,2\). This leaves one
involution class for \({}^2G_2\), and one class of order three with
centralizer \(A_2A_2\) for \({}^2F_4\). Each surviving class is
\(F\)-stable by uniqueness and gives one rational class by
connectedness and Lang's theorem.

For \({}^2G_2\) with \(s\ne1\) the longest Weyl element acts by inversion. It is
rational since it is central and fixed under interchange of the
root lengths. It stabilizes the local character of order two. The
second group in the pairing of Lemma~\ref{res:7.1} embeds in
\(\operatorname{Out}(L)\), of odd order. Thus the inversion pairs
trivially and \(R=[R,-1]\leq Q\).

It remains to consider \({}^2F_4\). First suppose \(s=1\).
The torus case above gives the principal block when \(R\)
is noncyclic, so assume \(R\) cyclic and \(R\nleq Q\).
Every nonidentity \(p'\)-automorphism of the cyclic group \(R\)
acts without nontrivial fixed points. Thus Lemma~\ref{res:7.1}
forces \(\ker\kappa_R=1\). The auxiliary block of
Lemma~\ref{res:7.2} is nilpotent by fusion control for abelian
defect. Hence \(\ffIBr(d)\) is a single automorphism orbit by
Lemma~\ref{res:7.3}. As in the unipotent \({}^2F_4\) case in the
proof of \cite[Lemma~4.4]{rJZZ}, the unipotent characters in
\(d\) form an invariant basic set and a single orbit
\cite[Lemmas~3.2 and~3.7]{rmns}. Field automorphisms fix them
individually, so \(|\ffIBr(d)|=1\). Thus \(d\) is cyclic with
inertial index one and is nilpotent. Its ordinary characters
all have the same degree by the star construction, contrary to
\cite[Theorem~7.6]{r41}.

Now let \(s\ne1\), with no restriction on the rank of \(R\).
Put \(\mathbf C=C_{\ffG^*}(s)\). The simply connected cover
\(\ffSL_3\times\ffSL_3\to\mathbf C\) has kernel \(D\) of order
three. Indeed the coroot subsystem has two long and two short
simple coroots, as does the ambient system. The ratio of their
Gram determinants is therefore the ratio \(9/1\) of their Cartan
determinants, so the lattice index is three. The two factors are
exchanged by \(F\). On their centre \(\mu_3^2\) the action has
trace zero over \(\mathbb F_3\). It is the identity on
\(Z(\mathbf C)=\mu_3^2/D\) since \(s\) generates this quotient.
Hence \(F\) acts by \(-1\) on \(D\), giving \(D^F=H^1(F,D)=1\).
The eigenvalues \(1,-1\) are distinct over \(\mathbb F_3\), so
\(F^2\) is trivial on \(\mu_3^2\).
Projection onto one factor identifies \(\mathbf C^F\) with the
fixed group there under \(F^2\). This endomorphism fixes \(\mu_3\)
pointwise and has field size \(q\equiv-1\pmod3\). Its graph action
is therefore unitary, giving \(\mathbf C^F\simeq\ffSU_3(q)\).

Write \(m=|L^*:\mathbf C^F|_{2'}\). The three degrees in the
series of \(s\) are \(m,mq(q-1),mq^3\) by
\cite[\S\,2.3 and Table~A.2, \(\chi_{29}\)--\(\chi_{31}\)]{r28},
where \(q^2\) denotes our \(q\).
For a nonidentity \(p\)-element \(t\in\mathbf C^F\) the odd part
of its centralizer order there is at most \((q+1)(q^2-1)\).
Indeed \(t\) is noncentral and the eigenvalue multiplicities
are \(2+1\) or \(1+1+1\). The first case gives a unitary group
of degree two and the second a maximal torus of order at most
\((q+1)^2\). Since \(C_{L^*}(st)=C_{\mathbf C^F}(t)\), Jordan
decomposition gives the following bound for any character \(\psi\)
in the series of \(st\).
\[
 \psi(1)_{2'}\ \geq\
 m\,\frac{(q^3+1)(q^2-1)}{(q+1)(q^2-1)}
 = m(q^2-q+1)>m(q-1).
\]
Thus each of the three displayed degrees occurs only once in
the union of series for the \(p'\)-part \(s\).

By \cite[Lemma~3.7]{rmns} with the whole group as Levi, the
characters in \(d\) in the series of \(s\) form a basic set. At least one has height zero, since
every ordinary degree in \(d\) is an integral linear combination
of their degrees. Let \(n\) be its degree. Any orbit contributing
to \(b_\sigma(n)\) in Proposition~\ref{res:7.4} consists of
characters whose degree divides \(n\). The odd part of each such degree is at most
\(m(q-1)\), so these characters belong to the series of \(s\).
Uniqueness of their degrees forces the orbit to be a singleton,
necessarily the one of degree \(n\). Hence \(b_\sigma(n)=1\)
for every \(\sigma\) under consideration, and \(R\leq Q\).
\end{proof}

\section{Alternating and sporadic groups and exceptional covers}
Let \(L\) be a component of \(Y\) in Proposition~\ref{res:5.1} and
put \(S=L/Z(L)\). We show that the defect group \(R\leq P\) of
the covered block \(d\) lies in the hyperfocal subgroup \(Q\) of
the covering block on \(P\). We take \(p\geq5\) except in
Lemma~\ref{res:10.1}. For the alternating and sporadic groups, the Tits group and the exceptional covers listed in \cite[Ch.~5, Table~1]{r29}, the multiplier and outer automorphism group of $S$ have orders prime to $p$ \cite{r25,r15}. The outer group of a perfect central cover embeds in that of the simple quotient. Proposition~\ref{res:8.1} allows us to assume that $R$ is noncyclic. In particular alternating groups of degree at most seven are excluded.

\subsection{The support of the defect group}
\begin{lemma}\label{res:10.1}
Let \(p\) be odd and \(L/Z(L)\cong A_n\), \(n\geq8\).
Suppose the image of the defect group \(R\) of \(d\) moves
\(m=pw\geq5\) letters and is a Sylow \(p\)-subgroup of the
alternating group on those letters. Then \(R\leq Q\).
\end{lemma}
\begin{proof}
The centre of $L$ has order at most two. Let $J$ be the last derived subgroup of the preimage of $A_m$. Since $A_m$ is perfect, $J$ maps onto $A_m$. The central $p'$-kernel gives a unique $p$-lift of every $p$-subgroup. Thus $R\in\ffSyl_p(J)$. Denote images in $A_n$ by bars. For an $\ffF_R(J)$-centric subgroup $U$ we claim that
\[
 C_{S_m}(\bar U)=Z(\bar U).
\]
Each transitive orbit factor of $\bar R$ has a nonidentity central element acting without fixed points on its orbit. Their product lies in $Z(\bar R)\leq\bar U$. By centricity and oddness of $p$, the central Sylow $p$-subgroup of $C_{S_m}(\bar U)$ is $Z(\bar U)$. Two isomorphic $\bar U$-orbits would give a commuting $p$-element supported on just one of them by taking a nonidentity central element of the transitive image. This element would belong to $Z(\bar U)$, although the two actions have the same kernel. Thus the centralizer preserves every orbit. Its image on each orbit is semiregular of $p$-power order, proving the claim.

An element $x\in C_Y(U)$ fixes $L$ since $U$ has noncentral image there. Its action on $A_n$ is given by a permutation preserving the support of $\bar U$, the above $m$ letters. On these it agrees with a member of $Z(\bar U)$. Lift this member to $u\in Z(U)$. Then $u^{-1}x$ induces the identity on $A_m$, hence also on its perfect central cover $J$, since the deviation defines a homomorphism from $J$ to the central kernel. Thus
\[
 C_Y(U)=Z(U)C_{C_Y(U)}(J).
\]
Every element of $N_J(U)$ acts trivially on $C_Y(U)/Z(U)$ and preserves all blocks of $C_Y(U)$ by the central $p$-quotient block bijection. Alperin's theorem at the centric radical subgroups, including $R$, puts the fusion of $J$ on $R$ in the ambient block fusion. The group hyperfocal theorem gives $R=R\cap O^p(J)\leq Q$.
\end{proof}

For \(n\geq8\), a block of positive weight \(w\) of the symmetric
group or its double cover has defect groups projecting to Sylow
\(p\)-subgroups on \(pw\) letters. See \cite[\S\,11]{r45} for
ordinary blocks and \cite[Theorem~1.3]{rOls} for spin blocks.
Pass to the subgroup of index two and use the normal subgroup
defect formula. This proves the required containment for \(p\geq5\).

\subsection{Sporadic groups and exceptional multipliers}\label{sec:sporcensus}

The following consequence of Proposition~\ref{res:7.4} applies to all the remaining groups. Let $m$ be the
least height-zero degree, of multiplicity $t<p$. Suppose that none
of the numbers
\[
              am/b,\qquad 1\le b<a\le t,
\]
is a height-zero degree. For each $\sigma$ in Proposition~\ref{res:7.4} take
an orbit of length $a$ on the characters of degree $m$. Every orbit
contributing at $am$ has length at most $a$ by minimality of $m$,
and none has smaller length by hypothesis. Thus $b_\sigma(am)=c/a$,
where $c$ counts these orbits of length $a$ and $1\le c\le t/a$.
Thus $b_\sigma(am)$ is a $p$-adic unit.

Take the $26$ sporadic simple groups, the simple groups with
exceptional multiplier in \cite[Ch.~5, Table~1]{r29} and the Tits
group. Among the last two families the order formula leaves only
\[
\begin{array}{cl}
 5&G_2(4),\ F_4(2),\ \Omega_8^+(2),\ {}^2E_6(2),\ {}^2F_4(2)',\\
 7&F_4(2),\ {}^2E_6(2)
\end{array}
\]
with $p^2\mid |S|$. Here $p$ does not divide $|Z(L)|$, so the product of the conjugates of
$Z(L)$ is a normal $p'$-subgroup, contained in the central $p'$-subgroup $Z$ of $Y$. In particular $Z(L)$ is cyclic
and the central character of the block is faithful by Proposition~\ref{res:5.1}. For a fixed cyclic cover
the faithful characters are Galois conjugate. For $\Omega_8^+(2)$
and $\,{}^2E_6(2)$ the three involutions in the $2$-part of the
multiplier are permuted transitively. Indeed the first four columns
of the cover with centre $C_2^2$ fuse to $1,2,2,2$ in its extension
by the automorphism of order three \cite{r12}. This also identifies
the three choices of kernel for a sixfold cover of the latter group.

In the ordinary and projective tables \cite{r12}, fix the central
character and join distinct rows $\chi,\psi$ if
\[
   \sum_{x\ \text{$p$-singular}} |x^S|\,
   \chi(\widetilde x)\overline{\psi(\widetilde x)}\ne0,
\]
where $x$ runs through class representatives of $S$. The product is
independent of the lift $\widetilde x$ and the kernel is a $p'$-group.
By orthogonality this gives the same edges as summing over regular
classes. Brauer's block criterion identifies the connected components
with the blocks. In each component subtract the minimum valuation
of its degrees from $v_p(|S|)$ to obtain the defect exponent $d$.
Take the degrees attaining that minimum. The sum can be calculated
over the rationals. It is fixed by Galois automorphisms since
powering permutes the singular classes. Replace each root of unity
of order $j$ in the expanded sum by its normalized trace
$\mu(j)/\varphi(j)$.

For $d\ge2$ the numbers of components at $p=5,7,11,13$ are
$51,20,2,1$, respectively, with no other primes. We count one
central character per order. Table~\ref{tbl:1} lists the repeated minima.
\begin{center}
\begin{minipage}{\linewidth}\centering
\refstepcounter{table}\label{tbl:1}{\small\textbf{Table \thetable}\quad Repeated least height-zero degrees for primes at least five\par}\medskip

\begin{tabular}{@{}clrrr@{}}
\toprule
$p$&$L$&$d$&$m$&$t$\\ \midrule
5&$2.\mathrm J_2$&2&6&2\\
5&$2.\mathrm{Suz}$&2&364&2\\
5&$6.\mathrm{Fi}_{22}$&2&1728&2\\
5&$3.\mathrm{McL}$&3&126&2\\
5&$2.\mathrm{Ru}$&3&28&2\\
5&$\,{}^2E_6(2)$&2&2909907&3\\
7&$3.\mathrm O'\mathrm N$&3&342&2\\
7&$3.{}^2E_6(2)$&2&7194825&3\\ \bottomrule
\end{tabular}
\end{minipage}
\end{center}
In all eight rows $2m$ is absent, and in the two rows with $t=3$
so are $3m$ and $3m/2$. Hence $R\le Q$ in each case.

\section{The prime five in type \texorpdfstring{$E_8$}{E8}}
Let \(p=5\) and let \(L=\ffG^F=E_8(q)\) be a component of \(Y\)
in Proposition~\ref{res:5.1}, where \(F\) is split, \(q=r^a\)
and \(r\ne5\) is prime. Put \(e=\operatorname{ord}_5(q)\).
Let \(d\) be the covered block of \(kL\) and \((R,f)\) its
compatible maximal Brauer pair. Thus \(R\leq P\), where \(P\)
is the defect group of the covering block of \(kY\). Write \(Q\)
for its hyperfocal subgroup. The dual group again has type \(E_8\). By Proposition~\ref{res:6.3} the parameter $s$ of $d$ is isolated. Suppose, towards a contradiction,
that \(R\nleq Q\). For \(|s|\ne6\) we may assume \(R\) noncyclic.
Indeed if \(R\) is cyclic, Lemma~\ref{res:7.2} gives a nilpotent
covering block. The simple modules of \(d\) then form one
automorphism orbit by Lemma~\ref{res:7.3}, contrary to
\cite[Lemma~3.7]{rJZZ}. We treat the parameters of order six
separately, including their blocks of cyclic defect.

\subsection{The block containing the semisimple character}
Put $C=C_{L^*}(s)$ and $n=|L^*:C|_{r'}$. The semisimple character $\chi_s$ of degree $n$ has uniquely least degree in the entire $5$-series of $s$. For a $5$-element $t\in C$ and $\chi$ in the series of $st$, Jordan decomposition gives
\[
 \chi(1)=n|C:C_C(t)|_{r'}\eta(1)
\]
with $\eta$ unipotent \cite[Ch.~13]{r17}. The algebraic centralizer of $s$ is connected semisimple. Apart from $E_8$ its geometric types are
\[
 D_8,\quad E_7A_1,\quad D_5A_3,\quad A_7A_1,\quad A_8,\quad E_6A_2,\quad A_5A_2A_1
\]
by \cite[Tables~7--8]{r35} and \cite[Tables~5--6]{r37}. The simply connected cover has centre of order prime to five. Its rational image is normal of index prime to five by the central isogeny sequence. Lift $t$ to a $5$-element of the cover. Its class size there divides $|C:C_C(t)|$ since centralizers lift over the central $5'$-kernel. If $t\ne1$, some projection to a simple quotient is nontrivial. Indeed the small nonperfect factors $A_1(2),A_1(3),{}^2A_2(2)$ have order prime to five. Burnside's class size theorem \cite[Theorem~3.9]{r30} on the projection gives $|C:C_C(t)|_{r'}>1$. At $t=1$ only the trivial unipotent character is linear, by central isogeny and the unipotent degrees $1,q$ or $1,2,8$ in the small exceptions. This proves the claim. Every degree in the block of $\chi_s$ is divisible by $n$ and at least one has height zero. Thus $\chi_s$ has height zero, and Proposition~\ref{res:7.4} gives $R\leq Q$ for its block.

\subsection{A degree calculation for parameters of order six}

Suppose \(|s|=6\) and \(e=4\). Since \(s\) is semisimple,
\(\gcd(q,6)=1\), so \(q\geq7\). The group \(C\)
has rational type \(A_5(\epsilon q)A_2(\epsilon q)A_1(q)\)
for \(\epsilon=\pm1\) \cite[\S\,6.2]{r37}. We give a degree
argument that does not require the relative Weyl groups.
Put \(x=\epsilon q\), so \(\operatorname{ord}_5(x)=4\).
By \cite[Theorem~2.3]{r35}, \(d\) meets \(\mathcal E(L,s)\).
In this series the degrees are \(n\) times the unipotent degrees
of \(C\), unchanged on passing to the simply connected cover
\cite[Proposition~15.9]{rCE}.

Only the factor of type \(A_5\) contributes to \(|C|_5\).
For its label \(\lambda\vdash6\), write \(h(c)\) for the hook
length at the cell \(c\). The hook formula \cite[\S\,3]{rLMT}
gives the degree
\[
 q^{\sum_i(i-1)\lambda_i}
 \frac{N}{\prod_{c\in\lambda}|x^{h(c)}-1|},
 \qquad N=\prod_{i=1}^6|x^i-1|.
\]
Only the factor \(x^4-1\) of \(N\) is divisible by five.
Without a hook of length four the corresponding character of
\(L\) has defect zero and cannot belong to \(d\), since \(R\nleq Q\).
Otherwise there is exactly one such hook and the degree has \(5\)-part \(n_5\),
so it has height zero by divisibility of every degree in \(d\)
by \(n\). Up to transposition the possibilities with such a hook
are \((6),(5,1),(4,2),(3,3)\).

For \(j=3,5,6\) choose a prime \(\ell_j\) with
\(\operatorname{ord}_{\ell_j}(x)=j\). Indeed
\(\Phi_3(\pm x)>3\) is odd with \(3\)-part at most three,
and \(\Phi_5(x)\) is odd and prime to five.
The numbers of hooks divisible by \(3,5,6\), respectively, are
\[
 (2,1,1),\quad (2,0,1),\quad (0,1,0),\quad (2,0,0)
\]
in the indicated order. The remaining two factors contribute one
of the six distinct numbers \(1,q,q(q+\epsilon),q^2(q+\epsilon),
q^3,q^4\), all prime to the \(\ell_j\). Thus the primes at which
the \(\ell_j\)-part of the degree divided by \(n\) is smaller than
\(N_{\ell_j}\) determine \(\lambda\) up to transposition. Each
degree in \(\operatorname{Irr}(d)\cap\mathcal E(L,s)\) therefore occurs at most twice.

If \(1\ne t\in C\) is a \(5\)-element, its unique \(5\)-element lift to the
simply connected cover is supported on the six-dimensional factor.
Its nontrivial eigenvalues form one orbit of length four under
raising to \(x\), since every nontrivial orbit has length divisible
by four. In the full linear or unitary group the centralizer has
a two-dimensional factor and a torus of order \(q^4-1\).
Neither contributes any \(\ell_j\), nor does the determinant
quotient. By the class size argument above, \(N_{\ell_j}\)
divides \(|C:C_C(t)|_{r'}\) for each \(j\). Thus no degree from
\(\mathcal E(L,st)\) divides a degree from \(\operatorname{Irr}(d)\cap\mathcal E(L,s)\).

Let \(m\) be the least degree in this intersection. All characters of \(d\)
of degree \(m\) lie in it. They are fixed individually by every
\(\sigma\) in Proposition~\ref{res:7.4}, since there are at most
two and the outer group has odd order \(a\) when \(e=4\).
No smaller divisor of \(m\) occurs in \(d\). Hence
\(b_\sigma(m)\in\{1,2\}\), proving \(R\leq Q\).

\subsection{The action of the relative Weyl group}
For $s\ne1$, excluding the case settled in the preceding subsection,
use \cite[Lemma~6.9, Propositions~6.10--6.11]{r35} and the additional $A_5A_2A_1$ series of \cite[Theorem~6.5 and Remark~6.6]{r37}. The additional parameter
has order six, so this series occurs only for $q\equiv\pm1\pmod6$.
For $e=2$ we use the Ennola duals as specified in
\cite[\S6.3]{r35} and \cite[Remark~6.6]{r37}. Write $(\ffL,\lambda)$ for the indicated $e$-cuspidal pair and $W=N_L(\ffL,\lambda)/\ffL^F$. In the abelian cases used below the maximal pair satisfies
\[
 R=Z(\ffL)^F_5,\qquad C_L(R)=\ffL^F,\qquad f=b_{\ffL^F}(\lambda),\qquad
 W\leq E=N_L(R,f)/C_L(R).
\]
The Frattini kernel theorem gives a faithful action of $W$ on $V=R/\Phi(R)$. If the order polynomial of the central torus is a power of $\Phi_e$, each factor $\Phi_e(q)$ contributes one dimension. For $e=1,2$ the finite part of Frobenius is scalar. For $e=4$ it squares to $-1$, and its two eigenvalues are distinct modulo five, exactly one contributing to rational $5$-torsion. Every Levi here has connected centre since the simple roots form a lattice basis in type $E_8$.

If \(\dim V=2\) and \(W\) is nonabelian, then
\([V,W']=V\). Indeed the faithful representation is irreducible,
since a reducible representation of this \(5'\)-group in dimension
two is a sum of linear characters. Thus \(W'\) acts nontrivially
and its commutator space is \(V\).

We use two further properties of this action.
\begin{enumerate}
\item If $W$ contains the signed permutation group $C_2^j\rtimes S_j$ with $j=\dim V=3$ or $4$, then $[V,W']=V$. The $j$ weights of $C_2^j$ form an $S_j$-stable basis of its dual over $\mathbb F_2$. For $j=3$ the weight-two orbit is dependent, leaving only the weight-one orbit. For $j=4$ the orbit sizes in weights $0,1,2,3,4$ are $1,4,6,4,1$, so the basis has weight one or three. In both cases every character is nontrivial on the even sign changes, which lie in the derived group.
\item If $a$ is odd, all $2$-elements of $E$ lie in the left kernel of $\kappa_R$. A subgroup $C_2^{\dim V}$ suffices since faithfulness forces all its weights to be nontrivial. In dimension two a $2$-subgroup of order greater than four also suffices, since it cannot act faithfully on a complementary line.
\end{enumerate}
In each case Lemma~\ref{res:7.1} and the Frattini argument give $R\leq Q$.

\subsection{Unipotent blocks}
For $s=1$ omit the principal block and blocks of defect zero. The remaining pairs up to Ennola duality and algebraic conjugacy have the following data \cite[Table~1 and proof of Theorem~7.6]{r41}.
\[
 \begin{array}{clll}
 e&|\ffZ(\ffL)^F|&[\ffL,\ffL]\text{ of type}&W\\ \hline
 1,2&\Phi_e(q)^2&E_6&W(G_2)\\
 1,2&\Phi_e(q)^4&D_4&W(F_4)\\
 1,2&\Phi_e(q)&E_7&C_2\\
 4&\Phi_4(q)^2&D_4&G_8
 \end{array}
\]
To verify the centralizer condition put $R_0=Z(\ffL)^F_5$. Let $Y_0$ be the unimodular $E_8$ lattice with roots of square length two, $Y_1$ the Levi coroot lattice and $K=Y_0\cap Y_1^\perp$. Since $Y_1$ is primitive, $\det K=\det Y_1\in\{2,3,4\}$. For a root $\alpha$ trivial on $R_0$, its projection $x$ on the span of $K$ lies in $K^*$ and has square length at most two. For $e=1,2$ all central $5$-torsion is rational, so $x\in5K^*$. A nonzero vector in $K^*$ has square length at least $1/\det K$ by the inverse Gram matrix. Thus $x=0$.

For \(e=4\), primitivity and unimodularity give
\(K^*/K\simeq Y_1^*/Y_1\simeq C_2^2\), since \(Y_1\) has type \(D_4\).
Thus \(2K^*\subseteq K\). As \(K\) is even, every nonzero vector
of \(K^*\) has square length at least \(1/2\).
Write $\tau$ for the finite part of Frobenius, so $\tau^2=-1$. The two eigenspaces modulo five have dimension two and are paired perfectly. One is $R_0[5]$. Hence for one of $b=\pm2$ we have $(\tau-b)x/5\in K^*$. Its square length is $\|x\|^2/5\leq 2/5<1/2$ since $\tau$ is orthogonal and skew-adjoint. Again $x=0$, proving $C^\circ_{\ffG}(R_0)=\ffL$.

An element of $C_L(R_0)$ thus acts on $K$ by a finite-order isometry commuting with the finite part of Frobenius. It acts trivially modulo five. In the last case it fixes one eigenspace pointwise and hence also its dual. The congruence kernel modulo five is torsion free over $\mathbb Z_5$. Thus the element centralizes the connected centre and lies in $\ffL^F$. This proves $C_L(R_0)=\ffL^F$.

The central defect of $\lambda$ and the Brauer pair argument of \cite[proof of Lemma~2.8]{r36} give the pair $(R_0,b_{\ffL^F}(\lambda))$. The relative groups and the centres of the derived groups have order prime to five. Thus \cite[Proposition~2.7]{r35} gives $R=R_0$ up to conjugacy and the displayed relative action. In dimension two use the nonabelian action, in dimension four use the signed permutations in $W(F_4)$, and in dimension one use the cyclic case.

\subsection{Nonunipotent blocks}
For $s\ne1$ the row and table numbers in this section refer to \cite{r35}, supplemented by \cite{r37}. If $C_{\ffL^*}(s)$ is a maximal torus, regular semisimple induction in $\ffL$ gives $\lambda$ up to sign. Transitivity of Lusztig induction and Jordan decomposition show that $\chi_s$ occurs with nonzero coefficient in $R_{\ffL}^{\ffG}(\lambda)$, since the trivial character of $C$ has scalar product one with induction of the trivial character from the corresponding torus. By the block distribution in the cited tables this block contains $\chi_s$. This includes the case where $\ffL$ is a torus.

When $e=4$ we have already treated $|s|=6$, and $a$ is odd. In Table~8 row~25 the relative group $G(4,2,4)$ contains all four independent sign changes. In row~31 the group $G(4,1,2)\times C_4$ contains three. These are the dimensions of $V$. In rows $26,28,29,32,33,36,39,42$ the dimension is two and $W$ is one of $G(4,1,2),G_8,C_4\times C_4$, each with Sylow $2$-subgroups of order greater than four. Apply the second linear calculation. All other rows of Table~8 have cyclic or trivial defect.

For $e=1$ the following table records the cases settled so far in Table~7 and supplementary Table~5. For $e=2$ use their Ennola duals.
\[
 \begin{array}{lll}
 \text{Argument}&\text{Table 7}&\text{Table 5}\\ \hline
 \ffL\text{ a torus}&1,3,7,10,13,16&1\\
 C_{\ffL^*}(s)\text{ a torus, }\ffL\text{ nonabelian}&9,11,14,19&2\\
 \text{Cyclic or trivial defect}&6,22,23,24&\\
 \text{Signed permutations}&2,15,20&\\
 W'\text{ containing }C_3^2&17&\\
 \dim V=2,\ W\text{ nonabelian}&18&
 \end{array}
\]
In rows $2,15,20$ the signed permutation groups have ranks four, three and four. In row~17 the derived subgroup of $W(G_2)\times W(A_2)$ contains $C_3^2$. Each nontrivial simple $\mathbb F_5 C_3^2$-module has dimension two with kernel of order three. Faithfulness needs two distinct kernels, exhausting dimension four. Thus $[V,W']=V$. In row~18 the nonabelian group \(W\) acts in dimension two.

We still have to prove $R\leq Q$ in the following eight rows.
\[
 \begin{array}{ccll}
 \text{Table}&\text{Rows}&\dim\ffZ(\ffL)&W(\lambda)\\ \hline
 7&4&4&W(C_3)\times W(A_1)\\
 7&5,12,21&2&W(A_1)\times W(A_1)\\
 7&8&4&W(A_1)\times W(A_3)\\
 5&3&4&W(C_3)\times W(A_1)\\
 5&4&2&W(A_1)\times W(A_1)\\
 5&5&1&W(A_1)
 \end{array} \tag{11.1}\label{eq:11.1}
\]
Together these lists account for all $24$ original and five supplementary rows. We determine the scalar of Lemma~\ref{res:7.1} on suitable reflections, also for even field degree.

\section{Extension of characters and Harish--Chandra induction in rank one}
\begin{lemma}\label{res:12.1}
Let \((R,f)\) be the maximal Brauer pair of the block of
\(kL\) in Lemma~\ref{res:7.1}, with \(R\) abelian. Put \(L_0=C_L(R)\).
Let \(I\) consist of the allowed automorphisms of \(L\) fixing
\(R\) pointwise and stabilizing \(f\), and put \(C_0=I\cap\ffInt(L)\).
Let \(n\in N_L(R,f)\) and \(\sigma\in I\). If the unique simple
\(kL_0 f\)-module, viewed as a module for \(L_0/R\), has a
\(\sigma\)-invariant extension to \(\langle L_0,n\rangle/R\),
then \(\kappa_R(nL_0,\sigma C_0)=1\) in the pairing of that lemma.
\end{lemma}
\begin{proof}
Choose $u_n$ to be the matrix representing $n$ on the extended
module. Since $n\sigma(n)^{-1}\in L_0$, the automorphism $\sigma$
preserves $\langle L_0,n\rangle$. An intertwining operator for
$\sigma$ on this module conjugates $u_n$ to the matrix of
$\sigma(n)$. Substitution in \eqref{eq:7.1} gives the result.
\end{proof}

\begin{lemma}\label{res:12.2}
Let $M$ be the rational points of a connected reductive group, $P_+=LU_+$ a rational parabolic and $P_-=LU_-$ its opposite. Suppose $n\in N_M(L)$ interchanges $P_+$ and $P_-$ and $n^2\in L$. Let $\lambda\in\ffIrr(L)$ be $n$-stable and suppose $\operatorname{Ind}_{P_+}^M\operatorname{Inf}_L^{P_+}\lambda$ is a sum of two distinct irreducible characters of unequal degrees. Let $\sigma\in\ffAut(M)$ stabilize $L,\lambda$, the unordered pair of parabolics and the corresponding unipotent radicals, with $\sigma(n)\in Ln$. Every extension of $\lambda$ to $\langle L,n\rangle$ is $\sigma$-stable.
\end{lemma}
\begin{proof}
An extension exists since the quotient is cyclic. Fix a complex representation $\hat\rho$ affording any extension and put $\rho=\hat\rho|_L$. Composing $\sigma$ with $\ffInt(n)$ if necessary, we can assume it preserves $P_+$. This does not affect the conclusion. Choose $T$ with $T\rho(l)T^{-1}=\rho(\sigma(l))$ for $l\in L$. This also intertwines the inflated representations. The resulting action on the endomorphism algebra of the induced module fixes both primitive idempotents since their images have different dimensions. The algebra is $\mathbb C\times\mathbb C$, so the action is the identity.

In the Hecke function description take $h$ supported on $P_+nP_+$ with $h(n)=\hat\rho(n)$, extended by $h(agb)=\rho(a)h(g)\rho(b)$ for $a,b\in P_+$, with $\rho$ inflated. This is well defined since $P_+\cap nP_+n^{-1}=L$. Invariance of $h$ gives
\[
 T\hat\rho(n)T^{-1}=h(\sigma(n))=\hat\rho(\sigma(n)).
\]
Together with the equations on $L$, this proves invariance of the prescribed extension.
\end{proof}

\section{The remaining series in type \texorpdfstring{$E_8$}{E8}}
Let \(p=5\) and \(L=\ffG^F=E_8(q)\), with \(F\) split and
\(q=r^a\equiv\pm1\pmod5\) for a prime \(r\).
Let \(d\) be a component block in \eqref{eq:11.1} or its Ennola
dual, with Levi and character pair \((\ffL,\lambda)\) and
compatible maximal Brauer pair \((R,f)\).
Put \(L_0=\ffL^F\), \(\ffT=Z^\circ(\ffL)\) and \(V=R/\Phi(R)\).
Let \(I\) consist of the automorphisms of \(L\) induced by
\(N_Y(L)\) fixing \(R\) pointwise and stabilizing \(f\).
Put \(C_0=I\cap\ffInt(L)\), so \(I/C_0\) embeds in \(\ffOut(L)\).
Write \(\kappa=\kappa_R\) for the pairing in Lemma~\ref{res:12.1}
and \(E=N_L(R,f)/C_L(R)\) for the inertial quotient.
The local data are
\[
 \begin{gathered}
 R=Z(\ffL)^F_5,\qquad C^\circ_{\ffG}(R)=\ffL,\qquad C_L(R)=L_0,\\
 E=N_L(\ffL,\lambda)/L_0=W(\lambda).
 \end{gathered}\tag{13.1}\label{eq:13.1}
\]
These identifications follow from \cite[Lemma~6.9 and Propositions~2.7, 6.10]{r35} and \cite[Theorem~6.5]{r37}. The relative group has order prime to five and $\lambda$ has central $5$-defect. In the two congruences the tables give rational type $+1$ or $-1$, respectively, on the entire cocharacter lattice of $\ffT$. In particular $\ffT[5]\leq R$. Also $Z(\ffL)=\ffT$, since the simple roots in the adjoint $E_8$ root datum form a lattice basis and a Levi root lattice is generated by part of that basis. Thus $R$ is homocyclic of rank $\dim\ffT$. Choose $\epsilon\in\{1,-1\}$ with $q\equiv\epsilon\pmod5$ and set $5^h=(q-\epsilon)_5$. Raising to the power $5^{h-1}$ identifies $V$ equivariantly with $\ffT[5]$.

The character $\lambda$ is trivial on $R$ since its semisimple parameter has order prime to five. It is inflated from the unique ordinary character in the defect-zero quotient block. Every automorphism centralizing $R$ and stabilizing $f$ therefore fixes $\lambda$. This also explains the equality with the full inertial quotient in \eqref{eq:13.1}. An element normalizing $R$ normalizes its connected centralizer, and one stabilizing $f$ fixes the unique character of $f$ trivial on $R$. Conversely the stabilizer of $(\ffL,\lambda)$ normalizes $R$ and fixes $f$.

\begin{lemma}\label{res:13.1}
Let \(L=E_8(q)\) with \(q=r^a\equiv\pm1\pmod5\).
For a block in \eqref{eq:11.1} or its Ennola dual, put
\(R=Z(\ffL)^F_5\) as in \eqref{eq:13.1}.
Let \(\sigma\in\ffAut(L)\) fix \(R\) pointwise and have field
component given by the \(i\)th power of the prime-field Frobenius,
\(0\leq i<a\). Then \(r^i\equiv\pm1\pmod5\), and the corresponding
isogeny acts on \(Y(\ffT)\), \(\ffT=Z^\circ(\ffL)\), as
\(\pm r^i\) times the identity.
\end{lemma}
\begin{proof}
There are no diagonal or graph outer automorphisms of $E_8(q)$. The isogeny representing $\sigma$ preserves $\ffL=C^\circ_{\ffG}(R)$ and $\ffT$. Conjugate $\ffL$ over the algebraic closure to a standard Levi for a prime-field pinning. On its central torus the isogeny has the form $r^iw$, where $w$ is induced by an element of the normalizer of that Levi and has finite order. Triviality on $\ffT[5]$ gives $w\equiv r^{-i}I\pmod5$. The congruence kernel in $\ffGL_n(\mathbb Z_5)$ modulo five is torsion free, so $w^4=1$. The four roots of $X^4-1$ in $\mathbb Z_5$ are distinct modulo five. The spectral idempotents show that $w$ is scalar, since all but one eigensummand have rank zero modulo five. A finite-order integral scalar is $1$ or $-1$.
\end{proof}

\begin{proposition}\label{res:13.2}
Let \(d\) be a \(5\)-block of the component \(L=E_8(q)\) in
one of the eight cases of \eqref{eq:11.1} for \(q\equiv1\pmod5\)
or their Ennola duals for \(q\equiv-1\pmod5\).
Then its chosen defect group \(R\leq P\) lies in the hyperfocal
subgroup \(Q\) of the covering block of \(kY\).
\end{proposition}
\begin{proof}
\emph{The action on the Frattini quotient.}
By \eqref{eq:13.1}, $E$ acts faithfully on $R$ and hence on $V$, since the Frattini kernel in $\ffAut(R)$ is a $5$-group. Except in row~8, $E$ contains an elementary abelian $2$-group $T_2$ of rank $\dim_{\mathbb F_5} V$. Its weights on $V$ span the character group of $T_2$ over $\mathbb F_2$. Thus there are exactly that many distinct nontrivial characters, each occurring once. The common fixed space is zero.

In row~8 the dual centralizer root system is $D_5A_3$ and the Levi root subsystem is $D_4$ in $D_5$. The parameter is central in the dual Levi, since all Levi roots belong to the centralizer root system. A representative stabilizing $\lambda$ thus fixes the dual Levi class of $s$, which is a single point. The Levi Weyl group also fixes it. Duality of the normalizer actions on the two lattices embeds the relative group in
\[
 N_{W(D_5)\times W(A_3)}(W(D_4))/W(D_4).
\]
In the signed permutation model place $D_4$ on the first four coordinates of $D_5$. Its normalizer in $W(D_5)$ modulo $W(D_4)$ has order two, represented by reversing the first and fifth signs. The displayed group has order $2\cdot24=|E|$, giving equality. The Ennola twist changes the finite part of Frobenius on the central cocharacters by the scalar $-1$, leaving the normalizer action unchanged. The complement to $D_4$ is the fifth coordinate line and the reflection representation of $A_3$. These identifications hold over $\mathbb Z_5$, since the root lattice of $D_5A_3$ has index four in the $E_8$ lattice and orthogonal projection away from $D_4$ has denominator prime to five. Reduction modulo five identifies the latter summand with the sum-zero space of $\mathbb F_5^4$. The sign on the fifth line and the transpositions on the other summand have zero common fixed space. In all eight cases, therefore, $[V,\langle x\in E: |x|\text{ is a power of }2\rangle]=V$ by coprime action.

\smallskip\noindent\emph{The case $q\equiv-1\pmod5$.}
The image of $I/C_0$ in the field automorphism group has odd order. Otherwise $a$ is even and the image contains the involution with exponent $a/2$. Lemma~\ref{res:13.1} gives $r^{a/2}\equiv\pm1\pmod5$, contrary to $r^a\equiv-1$. Lemma~\ref{res:7.1} therefore puts every $2$-element of $E$ in the left kernel of $\kappa$. The preceding calculation yields $R=(R\cap Q)\Phi(R)$, so $R\leq Q$.

\smallskip\noindent\emph{The case $q\equiv1\pmod5$.}
These pairs are ordinary Harish--Chandra cuspidal pairs. The centre of $\ffG$ is connected. By Lusztig's reflection group theorem in the form of \cite[Section~3.1 and proof of Lemma~3.4]{r53}, $W(\lambda)$ is generated by rank-one reflections whose Harish--Chandra inductions have two constituents of different degrees. For each generating reflection choose a rational Levi $\ffM$ containing $\ffL$ in relative corank one and a representative $n\in\ffM^F$ normalizing $(\ffL,\lambda)$. It interchanges the two opposite parabolics of $\ffM$ with Levi complement $\ffL$, and $n^2\in L_0$.

Take $\sigma\in I$. By Lemma~\ref{res:13.1} it preserves every
subtorus of $\ffT$, hence $\ffZ(\ffM)$ and its centralizer $\ffM$.
It permutes the two parabolics and their unipotent radicals.
The elements $n$ and $\sigma(n)$ act identically on $Y(\ffT)$
since $\sigma$ acts there by a scalar. As $C_{\ffG}(\ffT)=\ffL$,
we have $\sigma(n)\in L_0n$. By Lemma~\ref{res:12.2}, an extension
$\widehat\lambda$ of $\lambda$ to $\langle L_0,n\rangle$ is
$\sigma$-invariant.

Since $\lambda$ has defect zero as a character of $L_0/R$, its
restriction to the $5$-regular elements is an irreducible Brauer
character. The Brauer character of $\widehat\lambda$ restricts to
this character and is therefore irreducible. It affords a
$\sigma$-invariant extension of the local simple module.
Lemma~\ref{res:12.1} gives $\kappa(nL_0,\sigma C_0)=1$.
This holds for each $\sigma\in I$ and each generating reflection,
so the left kernel is $E$. The calculation on $V$ and the Frattini
argument again give $R\leq Q$.
\end{proof}

\section{Alternating and sporadic groups at three}

Throughout Sections~14--18 let \(p=3\). In the setting of
Proposition~\ref{res:5.1}, \(L\) is a component of \(Y\), \(d\)
its covered block and \(R\leq P\) its compatible defect group.
We show that \(R\) lies in the hyperfocal subgroup \(Q\) of the
covering block on \(P\). We use the multiplier and outer
automorphism data in \cite{r25,r15}. Proposition~\ref{res:8.1} deals with cyclic defect
whenever the outer image has order prime to three.

\subsection{Alternating groups}

Suppose \(L/Z(L)\cong A_n\). For \(n\geq8\) let \(w\) be the
weight of a block of the symmetric group or its double cover
lying over \(d\). If \(3w\geq6\), apply Lemma~\ref{res:10.1}
and the support calculation following it, which holds also at
three. The defect is cyclic for \(w=1\), and also for \(n=5\).

For $n=6,7$ the outer group has exponent two. In the part on which the
central involution acts nontrivially, the full defect blocks of $6.A_6$
and $6.A_7$ have respective height-zero degree lists
\[
  4,4,8,8,10,10 \qquad\text{and}\qquad 4,4,14,14,20,20
\]
by \cite{r43}. Use $10$ and $14$, respectively, in Proposition~\ref{res:7.4}.
The same lists work for the double covers. In the part trivial on the
central involution the full defect block is principal. The other blocks
have central or cyclic defect, apart from a block of $3.A_7$ with
defect group of order nine containing the central subgroup of order three.
Proposition~\ref{res:8.1} applies to this block and its quotient.

\subsection{Sporadic groups}

Here the outer groups have order at most two. Omit principal blocks
and blocks of cyclic defect, and use Proposition~\ref{res:8.1} if $|R|=9$ and
$3\mid |Z(L)|$. In every remaining block the table gives a height-zero
degree $n$ of multiplicity one such that $n/2$ is absent among the
height-zero degrees. The character of degree $n$ is fixed by each
allowed automorphism and no orbit of length two contributes at $n$.
Thus $b_\sigma(n)=1$.

Table~\ref{tbl:2} gives one entry per block, with repetitions. When groups share an
entry the same list applies to each. Put $a=v_3(|R|)$.
\begin{center}
\begin{minipage}{\linewidth}\centering
\refstepcounter{table}\label{tbl:2}{\small\textbf{Table \thetable}\quad Height-zero character degrees for sporadic groups at $p=3$\par}\medskip
\small
\begin{tabular}{@{}lcl@{}}
\toprule
$L$ & $a$ & $n$\\ \midrule
$2.M_{12}$ & 3 & 32\\
$2.M_{22}$ & 2 & 56\\
$4.M_{22}$ & 2 & 56, 176, 176\\
$6.M_{22}$ & 3 & 56\\
$12.M_{22}$ & 3 & 56, 176, 176\\
$2.J_2$ & 3 & 14\\
$J_4$ & 2 & 4290927\\
$J_4$ & 3 & 230279749\\
$\mathrm{HS}$ & 2 & 175\\
$2.\mathrm{HS}$ & 2 & 56, 175\\
$\mathrm{He}$ & 2 & 1920\\
$2.\mathrm{Ru}$ & 3 & 48256\\
$\mathrm{Suz},\,2.\mathrm{Suz}$ & 2 & 15795\\
$2.\mathrm{Suz}$ & 7 & 220\\
$3.\mathrm{Suz},\,6.\mathrm{Suz}$ & 3 & 15795\\
$6.\mathrm{Suz}$ & 8 & 220\\
$\mathrm{O}'\mathrm N$ & 2 & 10944\\
$3.\mathrm{O}'\mathrm N$ & 3 & 10944\\
$\mathrm{Co}_1,\,2.\mathrm{Co}_1$ & 2 & 2816856\\
$\mathrm{Co}_1,\,2.\mathrm{Co}_1$ & 3 & 871884\\
$2.\mathrm{Co}_1$ & 9 & 2024\\
$2.\mathrm{Fi}_{22}$ & 9 & 352\\
$6.\mathrm{Fi}_{22}$ & 10 & 352\\
$\mathrm{Fi}'_{24}$ & 2 & 54234085491\\
$3.\mathrm{Fi}'_{24}$ & 3 & 54234085491\\
$\mathrm{HN}$ & 2 & 8910\\
$\mathrm B,\,2.\mathrm B$ & 2 & 635966233056, 7331420799495, 38348970335820\\
$2.\mathrm B$ & 13 & 96256\\
$\mathrm M$ & 3 & 19795913912408993711352\\ \bottomrule
\end{tabular}
\end{minipage}
\end{center}

Use the ordinary and projective rows of \cite{r12} for the
$26$ simple groups and their cyclic covers. First divide by the
central $3$-part and apply the calculation of Section~\ref{sec:sporcensus}.
Passing back up a central extension of order three preserves the
blocks and the heights of inflated characters, and increases $a$
by one. A character nontrivial on this central subgroup has a
distinct conjugate in its block of the same degree. Indeed the
cyclotomic automorphism inverting the $3$-power roots and fixing all
$3'$-roots leaves the Brauer restriction unchanged. For each degree $n$ in Table~\ref{tbl:2}, the additional projective rows have none of the degrees
$n/2,n,2n$, even before separation into blocks.
Discard the principal block,
blocks with $a<2$, and those with $a=2$ and $3\mid |Z(L)|$. In each
remaining block form the multiset of degrees of valuation $v_3(|L|)-a$.
Take the least degree of multiplicity one for which neither half nor
twice that degree occurs. The numbers of blocks for $a=2,3,7,8,9,10,13$
are $22,15,1,1,2,1,1$, respectively. Thus all $43$ blocks satisfy
the criterion of Proposition~\ref{res:7.4}.

\section{Classical groups and triality at three}

Let \(L\) be a component of Lie type in characteristic \(r\ne3\).
Write \(R\) for the defect group of its covered block \(d\)
and \(Q\) for the hyperfocal subgroup of the covering block.
We first consider the standard simply connected groups and their
central quotients. By
Proposition~\ref{res:6.3} we may suppose that the parameter is isolated.

We begin with an observation on cyclic defect. If $R$ were cyclic and
$R\nleq Q$, the argument at the start of Proposition~\ref{res:8.1} would give
a nilpotent covering block. By Lemma~\ref{res:7.3} the simple modules of $d$
would form one automorphism orbit. This property passes to the block
of the standard simply connected cover. Indeed central $3$-quotients
identify simple modules, central $3'$-quotients select the trivial
kernel character, and the automorphisms in question lift. For ordinary Frobenius maps in types
$G_2,F_4,E_6,E_7,E_8$ the prime is bad and isolation implies
quasi-isolation. Hence \cite[Lemma~3.7]{rJZZ} gives defect zero.
In the natural classical groups over fields of size at least four
and in $\,{}^3D_4(q)$ for $q\geq4$, when the centre has order prime
to three, apply the proof of Lemma~\ref{res:9.1} to the whole simply connected
group. Isolation makes the connected centre in \eqref{eq:9.1} trivial.
Both conclusions contradict noncentral defect. We treat the linear
and unitary groups and the small fields separately.

\subsection{The natural classical groups}

Proposition~\ref{res:9.5} applies for $p=3$. Its proof uses only that
$p$ is odd and, in the second case, that
$\operatorname{ord}_3(\epsilon q)=2$ and $3\nmid q-\epsilon$.
For $B,C,D,{}^2D$ and $q\geq4$ we explain the changes to Proposition~\ref{res:9.4}.
The nontrivial rational factors of the derived groups of the Levis
in Lemma~\ref{res:9.1} are quasisimple. The prime $3$ is good for these types and the
relevant lattice indices are powers of two. Thus the order calculation and Lemma~\ref{res:9.2}
apply, including in the abelian case. For a nontrivial isolated
parameter the classical Jordan calculation requires $q>2$. The
full-rank centralizer has only orthogonal and symplectic factors up
to central isogenies of $2$-power degree. For the linear and unitary factors we have
$\operatorname{ord}_3(q^{2i})=1$. The passage between the natural and spin groups in
Proposition~\ref{res:9.4} uses only indices and central kernels
of order at most two. This gives \eqref{eq:9.2} and fusion of subgroups of order three into
the base on the Jordan side.

We replace the strict rank estimate in Lemma~\ref{res:9.3}. For an abelian
subgroup $A$ with nontrivial permutation image $V$ we have
\[
 d(A)\leq\sum_j(1+\log_3 n_j)\leq m-1.
\]
Equality in the second inequality requires exactly one orbit of length
three and all others of length one. Hence $\Omega_1(B)$ is still
intrinsic, and so is $B$. If $U\leq B$ and $B/U$ is cyclic, then
$C_R(U)=B$ since the fixed space of a nonidentity permutation of
$3$-power order on $\Omega_1(B)$ has codimension at least two.
This also applies to every isomorphic copy of $U$ in $B$, by its rank.
Suppose $A\simeq U$ and $A\nleq B$. Since $d(U)\geq m-1$, both
inequalities are equalities and $V$ is cyclic of order three. Moreover
\[
 (A\cap B)[3]=C_{B[3]}(V),
\]
since the right side has dimension $m-2$ and the left side has
dimension at least $d(A)-1$. The fixed space contains the diagonal
line on the orbit of length three and each individual coordinate line
off that orbit. A permutation centralizing $A$ fixes all other
positions and preserves the exceptional orbit. The permutation image
of $C_R(A)$ therefore has order at most three. If each coordinate
group on that orbit has order $a$, then
\[
 |C_R(A)|\leq3|C_B(V)|=3|B|/a^2<|B|.
\]
Thus $U$ is fully centralized. This justifies the uses of Lemma~\ref{res:9.3}
at three. Lemma~\ref{res:9.2}, the monomial calculation and strong closure now
apply as in Proposition~\ref{res:9.4}. Even when outer triality is allowed, the
group $W_0$ used there consists of automorphisms induced by the
component itself.

\subsection{The field of two elements}

In natural types $B,C,D,{}^2D$ the inverse eigenvalue decomposition
shows that only $s=1$ is isolated. Identify type $B$ with type $C$
and use the usual isomorphisms in the nonsimple small ranks. We give
the local calculation since some small unitary factors are not perfect.

As in Proposition~\ref{res:9.4} successively centralize an element of order
three in the centre of the defect group on the remaining fixed space.
Its nontrivial eigenvalues are the roots of $X^2+X+1$. A moving
space of dimension $2a$ has unitary centralizer $\mathrm{GU}_a(2)$,
with its principal block since $3\mid 2+1$. In even orthogonal type
take the connected special orthogonal group on the fixed space.
The unitary factors have zero Dickson invariant, and in characteristic
two the spin isogeny has trivial kernel on points. We obtain a final
orthogonal decomposition into a fixed space $V_0$ and $m$ planes on which $T$ acts nontrivially, with
\[
 R=T\rtimes S,\qquad T=C_3^m,\qquad S=\prod_i S_i,\qquad
 S_i\in\operatorname{Syl}_3(\mathfrak S_{m_i}),\qquad \sum_i m_i=m.
\]
Each factor acts on its own set of planes. In the orthogonal case
the planes are anisotropic. Write $F_0$ for the isometry group of
$V_0$, taking the connected group in orthogonal type. Since
$C_L(T)=F_0\times T$, taking subpairs in the successive centralizers
gives at $T$ a defect-zero block of $F_0$ times the unique block of $T$.

The rank argument shows that $T$ is characteristic. By the iterated
wreath product description choose generators $x$ of order three for
the permutation factors, each a product of disjoint three-cycles.
For $U=T$ or $T\langle x\rangle$,
\[
 C_L(U)=F_0\times Z(U),\qquad Z(T\langle x\rangle)=C_T(x).
\]
By the subpair relation at $T$ the local simple module is the same
module on $F_0$ and is trivial on $Z(U)$. The local block has defect
group $Z(U)$, so $U$ is centric. We may invert one $C_3$ on the
planes in the symplectic case and any two in the orthogonal case.
Plane permutations have zero Dickson invariant, as a transposition
has moved space of dimension two. For $T\langle x\rangle$ choose a
permutation reversing every three-cycle of $x$. These representatives
$n$ act identically on $V_0$. They preserve the local block and we
may take $u_n=1$ in \eqref{eq:7.1}. A natural automorphism fixing $U$ pointwise
preserves $V_0$ and its orthogonal complement. Thus $n\sigma(n)^{-1}$ is in
$C_L(U)$ and acts trivially on $V_0$, so it lies in $Z(U)$.
The pairing is trivial.

For split $D_4(2)$ we must also allow triality. For $m=2,3$ the fixed
factor would be $\mathrm{SO}_4^+(2)\simeq\mathfrak S_3\times\mathfrak S_3$
or $\mathrm{SO}_2^-(2)\simeq C_3$, respectively. Neither has a
defect-zero block. For $m=4$ the local simple module is trivial.
For $m=1$ apply \cite[Lemmas~3.2 and~3.5]{rJZZ} to the whole group
as in the cyclic case above. This also works in the other natural
groups with $m=1$, since the ambient group is quasisimple and no
proper Levi occurs in this application of the order calculation.
For $m\geq2$ the inversions give $T\leq Q$. Reversing each generator
then puts its image in $Q$ modulo $T$, proving $R\leq Q$.

\subsection{The groups of rank two and the exceptional Steinberg maps}

Consider $G_2(q)$ and $\,{}^3D_4(q)$. For $\,{}^3D_4(2)$ the only
nonprincipal blocks of positive defect have defect group of order
three and a unique least height-zero degree $351$ \cite{r12}.
For $\,{}^2F_4(2)'$ only the principal block has positive defect
at three. For the standard simple groups in question the unipotent
blocks are principal or of defect zero
\cite[proof of Theorem 7.6 and Table 1]{r41}. This also applies to
$\,{}^2F_4(q)$, whose only nonidentity isolated parameter has order
three by the classification in the proof of
Proposition~\ref{res:9.6}, independently of the block prime
\cite[Section~5.4]{r28}. The Suzuki groups have order prime
to three. The small Ree groups are in defining characteristic. In
the exceptional low ranks use $G_2(2)'\simeq\mathrm{PSU}_3(3)$ and
$\,{}^2G_2(3)'\simeq\mathrm{PSL}_2(8)$.

For \(G_2(q)\) and \({}^3D_4(q)\) a nonidentity isolated
\(3'\)-parameter \(s\) is an involution, so \(q\) is odd.
By \cite[Lemma~6.13 and Table~9]{r35}, including the case \(e=2\)
in the proof, \(\mathcal E_3(L,s)\) is a single block.
The connected centralizer has rational type \(A_1(q)A_1(q^b)\)
with \(b=1,3\), respectively. In the triality case the component
group embeds equivariantly in the centre of the spin cover
by commutation with a lift of \(s\), so has no nontrivial fixed
points. Thus, for \(C=C_{L^*}(s)\), the map from
\(\mathrm{SL}_2(q)\times\mathrm{SL}_2(q^b)\) to \(C\) has central
kernel and cokernel of \(2\)-power order.

Put \(n=|L^*:C|_{r'}\). The degrees in \(\mathcal E(L,s)\) are
\(n,nq,nq^b,nq^{1+b}\) by Jordan decomposition. Every nonidentity
\(3\)-element \(t\in C\) lifts to a \(3\)-element with noncentral
projection on some factor. This projection has a torus as
centralizer, so \(|C:C_C(t)|_{r'}\geq q-1>1\). Indeed centralizers
lift through the central \(2\)-kernel by uniqueness of the
\(3\)-lift, and the class size in the normal image divides that in
\(C\). Since \(C_{L^*}(st)=C_C(t)\), each degree in
\(\mathcal E(L,st)\) is a multiple of \(n|C:C_C(t)|_{r'}\).
Thus \(n\) is the unique minimum in the block and divides every
degree. It has height zero, so Proposition~\ref{res:7.4} applies.

\section{Isolated nonunipotent series at three}

Let \(L\) be a component of type
\(F_4,E_6,{}^2E_6,E_7\) or \(E_8\). We start with the simply
connected form \(L=\mathbf G^F\). Let \(d\) be its covered block
with maximal pair \((R,f)\) and fusion system \(\mathcal E\) on
\(R\). We prove \(R\leq Q\), where \(Q\) is the hyperfocal subgroup
of the covering block of \(kY\). Write \(q=r^a\) for the field
size, with \(r\ne3\) prime. Choose \(\epsilon=\pm1\) with
\(q\equiv\epsilon\pmod3\) and put \(m=(q-\epsilon)_3\). We use the row numbers
of \cite[Tables 2, 3, 4 and 6]{r35}, including their Ennola duals,
with the corrections to block distribution in
\cite[Remark 6.8 and Proposition 6.9]{r37}. In particular the
unnumbered $E_6$-series for $E_7A_1$ in $E_8$ belongs to row 3.
We have already excluded parameters whose connected centralizer
lies in a proper Levi subgroup. In particular rows 8--11 and
15--20 of Table~4 have a positive-dimensional central torus in
the connected centralizer and are excluded by Proposition~\ref{res:6.3}.
For rows 6, 7 and 14 of Table~4 and rows 5 and 16 of Table~6,
apply the argument separately to the two block labels in each row.

\subsection{The smallest character degrees}

Let $s\ne1$ be the isolated semisimple $3'$-parameter, and put
\[
 \mathbf C=C_{\mathbf G^*}(s),\quad C=\mathbf C^F,\quad
 C_0=(\mathbf C^\circ)^F,\quad h=|C:C_0|,\quad
 n=|(\mathbf G^*)^F:C|_{r'} .
\]
We apply Proposition~\ref{res:7.4} to the blocks in the last column of Table~\ref{tbl:3}.
The row numbers in that column refer to the classification tables
in \cite{r35}.
\begin{center}
\begin{minipage}{\linewidth}\centering
\refstepcounter{table}\label{tbl:3}{\small\textbf{Table \thetable}\quad Isolated series at $p=3$ covered by Proposition~\ref{res:7.4}\par}\medskip

\begin{tabular}{@{}llcl@{}}
\toprule
 & Type of $\mathbf C^\circ$ & $h$ & Rows\\ \midrule
$F_4$ & $B_4,\ C_3A_1,\ A_3A_1$ & 1 & 3, 5, 7, 8\\
$E_6,{}^2E_6$ & $A_5A_1$ & 1 & 13, 14\\
$E_7$ & $D_6A_1,\ A_7,\ A_3^2A_1$ & 1, 2 & 3, 5, 6, 12, 13, 14\\
$E_8$ & $D_8,\ E_7A_1,\ D_5A_3,\ A_7A_1,\ A_4^2$ & 1 &
 1, 3, 6, 8, 9, 10, 12, 13, 15\\ \bottomrule
\end{tabular}
\end{minipage}
\end{center}
The centre of $\mathbf C^\circ$ is finite of order prime to three.
This follows from the simply connected root systems except in
type $E_6$. There the ambient dual group is adjoint and the root
lattice of $A_5A_1$ has index $\sqrt{6\cdot2/3}=2$ in that of $E_6$.

Suppose first that $\mathbf C$ is connected and let $\mathbf K$ be
dual to $\mathbf C$. The degrees in $\mathcal E_3(L,s)$, with
multiplicities, are $n$ times those in $\mathcal E_3(\mathbf K^F,1)$.
For each $C$-class of $3$-elements $t$, the Jordan formula for $st$
and for $t$ uses the same centralizer $C_C(t)$. The image on fixed
points of the simply connected cover of $\mathbf K$ is perfect and
has abelian $r'$-cokernel. Indeed parameters of even order require
$r\geq5$, and in the remaining type $A_4^2$ the factors are perfect
even over the field of two elements, including when Frobenius
interchanges them. By rational central duality
\cite[Proposition~2.7(ii) in the preprint]{r53} the linear characters are parametrized
by $Z(\mathbf C)^F$. Each lies in the series of its parameter.
Only the trivial character contributes, giving a unique degree $n$
and divisibility of all degrees by $n$.

For type $E_7$ we show more generally that the only degrees at most
$2n$ are $h$ copies of $n$. Here $r\geq5$. Take $\mathbf K$ dual to
$\mathbf C^\circ$. Characters in $\mathcal E_3(\mathbf K^F,1)$
are trivial on the central $2$-part by the central character formula for torus
induction. On the simply connected cover they therefore factor through
the simple quotients of the rational factors, whose centres are
$2$-groups. None of these simple groups has a nontrivial complex
representation of degree at most two. Indeed a nontrivial representation
would be faithful with determinant one. In degree two every involution
would have to map to $-I$. A character of degree at most two thus
factors through the abelian cokernel. Central duality leaves only the
trivial character. The same reasoning applies to the unipotent
characters of $C_0$.

Every $3$-element $t$ of $C$ lies in $C_0$. Its centralizer in
$\mathbf C^\circ$ is connected, since the simply connected covering
has $2$-kernel and a $3$-element lift is unique in its fibre.
Put $B=C_C(t)$ and $B_0=C_{C_0}(t)$. If $\eta$ is the unipotent
label in $B$ and $\eta_0$ a constituent on $B_0$, the Jordan
degree formula gives
\[
 \chi(1)/n=|C:B|_{r'}\eta(1)\ \geq\ |C_0:B_0|_{r'}\eta_0(1).
\]
The right side is a degree in $\mathcal E(\mathbf K^F,t)$, so it
exceeds two for $t\ne1$. At $t=1$ the labels of degree at most two
are precisely the $h$ linear characters of $C/C_0$ over the trivial
unipotent label.

We must locate these characters in individual blocks. In a block
containing a degree $n$ the defect group has order $|C|_3$, by
divisibility and the height formula. In $F_4$ the parameters of rows
3 and 5 each have one further block. Its defect groups have order
$m^2$, whereas $|C|_3=3m^4$. Rows 7 and 8 have no competitor
\cite[Proposition 3.5]{r35}. In $E_7$ the only competing rows are
4 and 7 for rows 3 and 6, respectively. Their defect groups have
orders $m^3,m$, by the centres of the Levis of types $D_4,D_6$
in \cite[Proposition 5.3]{r35}. The factors $q^{2i}-1$,
$1\leq i\leq5$, in type $D_6$, and $q^2-1,q^4-1$ in type $A_7$,
give strict inequalities in both cases.

By \cite[Remark 6.8]{r37}, each of rows 6, 7 and 14 of
\cite[Table 4]{r35} gives two blocks. In rows 6 and 14 let
\((\mathbf L,\lambda)\) be either of the two cuspidal pairs.
Take a regular embedding of \(\mathbf G\) in a group
\(\widetilde{\mathbf G}\) with connected centre and put
\(\widetilde{\mathbf L}=\mathbf L Z(\widetilde{\mathbf G})\).
The connected centralizer of \(s\) in the dual Levi is a torus
in both rows. Choose a rational lift \(\widetilde s\) by Lang's
theorem for the central torus kernel. Its centralizer in
\(\widetilde{\mathbf L}^*\) is connected and is a torus, so
\(\mathcal E(\widetilde{\mathbf L}^F,\widetilde s)\) is a singleton.
By \cite[Proposition~11.7(b)]{r7}, both labels in
\(\mathcal E(\mathbf L^F,s)\) occur in the restriction of this
one character. Hence they are conjugate under
\(\widetilde{\mathbf L}^F\) by Clifford theory. Equivariance
of Lusztig induction shows that the corresponding blocks are
interchanged by the same automorphism. Neither degree-\(n\)
character can belong to a competing block, so each of the two
blocks contains exactly one.

In $E_6,{}^2E_6,E_8$ the displayed rows have a label
$(\mathbf L,\lambda)$ with $C_{\mathbf L^*}(s)=\mathbf T^*$ a maximal
torus. The series of the Levi is a singleton and
$R_{\mathbf T}^{\mathbf L}(\theta)=\pm\lambda$. Transitivity and
$\langle R_{\mathbf T^*}^{\mathbf C}(1),1_C\rangle\ne0$ show that
the character with trivial Jordan label occurs in
$R_{\mathbf L}^{\mathbf G}(\lambda)$. Apply the block assignment
in \cite[Propositions 4.3, 6.7 and 6.11]{r35}, including $q=2$.
In type $E_6$ this character is trivial on the central $3$-part since
$\theta$ has order two. Its deflation still has height zero, as
both the order of the group and the defect group order are divided
by the order of the central kernel. It is again the unique minimum.
A central $3'$-quotient selects blocks with trivial kernel character.

All characters of degree $n$ have height zero. If both occur in
one block, each allowed $\sigma$ either fixes both, giving
$b_\sigma(n)=2$, or interchanges them, giving $b_\sigma(2n)=1/2$
by the gap. Proposition~\ref{res:7.4} proves $R\leq Q$ in all displayed rows.
Both blocks in row 7 of $E_7$ have cyclic defect. So does row 15 of
$E_6$ and its dual. Indeed the Levi has one-dimensional connected
centre and derived type $A_5$. On the possible central component
of order three Frobenius acts by $q$ in the split case and by
$-q$ in the unitary case, both $-1$ modulo three in these rows.
Thus the rational central $3$-part is cyclic. Section 15 excludes
these cases.

\subsection{Two local arguments}

For an abelian $\mathcal E$-centric subgroup $U$, Lemma~\ref{res:12.1} applies
with $U,f_U$ in place of $R,f$. An invariant extension of the
canonical ordinary character of $C_L(U)/U$ suffices. In fact, its
restriction to the $3$-regular elements is an irreducible Brauer
character by defect zero. The same is then true of the extension,
whose Brauer character is invariant. To apply the criterion in
$\mathcal F_K$, use the proof of Lemma~\ref{res:7.1} for the covering block of
Lemma~\ref{res:7.2}, with $L$ as the only component. The second variable
ranges over a subgroup of the allowed automorphisms.
Triviality for all allowed automorphisms therefore puts the action
in $\operatorname{Aut}_{\mathcal F_K}(U)$.

\begin{lemma}\label{res:16.1}
Let \(\mathcal E=\mathcal F_d\) on the defect group \(R\), and
let \(\mathcal F_K\) be the fusion system of the auxiliary block
in Lemma~\ref{res:7.2}, with \(K=\ker\kappa_R\) on the left.
Suppose \(U\unlhd R\) is abelian and \(\mathcal E\)-centric, with
\(R/U\) abelian. Let \(W\leq\operatorname{Aut}_{\mathcal F_K}(U)\)
contain \(\operatorname{Aut}_R(U)\). If the commutators of \(U\)
with the \(3'\)-elements of \(W\) span \(U/\Phi(U)\) and some
element of \(W\) normalizes and inverts \(\operatorname{Aut}_R(U)\),
then \(R\leq Q\).
\end{lemma}

\begin{proof}
The Frattini argument puts $U$ in $\operatorname{hyp}(\mathcal F_K)$.
Since $\mathcal F_K\subseteq\mathcal E$ and $U$ is $\mathcal E$-centric,
$U$ is fully centralized in $\mathcal F_K$ and $C_R(U)=U$.
The extension axiom extends the indicated element over $N_R(U)=R$.
Its action on $R/U\simeq\operatorname{Aut}_R(U)$ is inversion.
The $3'$-part of the extension still induces inversion and its
commutators cover $R/U$. Thus $R=\operatorname{hyp}(\mathcal F_K)\leq Q$.
\end{proof}

In the $E_8$ applications below take $U=Z(\mathbf L)^F_3$,
$C_L(U)=\mathbf L^F$, with $U$ abelian and centric. Let $\lambda$
be the local character of central defect trivial on $U$.
Write $\mathbf T=Z^\circ(\mathbf L)$. Frobenius acts on $\mathbf T$
by $\epsilon q$, and $W=N_L(\mathbf L,\lambda)/\mathbf L^F$ is
generated by reflections. We claim
\[
 W\leq\operatorname{Aut}_{\mathcal F_K}(U). \tag{16.1}\label{eq:16.1}
\]
For $\epsilon=-1$ the field degree $a$ is odd. The second variable
of the pairing modulo inner automorphisms therefore has odd order
and every involution survives. For $\epsilon=1$ repeat the proof
of Lemma~\ref{res:13.1} on $\mathbf T[3]\leq U$. The finite-order integral
matrix multiplying $r^i$ is congruent to $I$ or $-I$ modulo three
and hence equals that scalar. The local character is fixed by
uniqueness on the quotient. For each generating reflection of the
ordinary cuspidal pair use the rank-one parabolics in the last
part of the proof of Proposition~\ref{res:13.2}. The scalar action preserves the corank-one Levi and the
unordered pair of parabolics, and fixes the reflection coset.
The unequal degrees in \cite[proof of Lemma 3.4]{r53} give the
invariant extension by Lemma~\ref{res:12.2}. The preceding argument proves
\eqref{eq:16.1} also for $U<R$.

\subsection{The two remaining blocks of \texorpdfstring{$F_4$}{F4}}\label{sec:f4two}

Rows 4 and 6 have $R\simeq C_m^2$ and inertial quotients $D_8,C_2^2$,
respectively \cite[Tables 2 and 5]{r3}. For $D_8$ the derived
involution acts as $-I$ on $R/\Phi(R)$. Indeed the representation
is faithful and two distinct eigenspaces of this central element
would force the group to be diagonal. Now use Lemma~\ref{res:7.1}.

In row 6, $q$ is odd and the outer stabilizer is a field group.
The block has four simple modules and noncyclic defect. Its maximal
pair is relevant, as witnessed by the four weights at $R$ in
\cite[Table 5]{r3}. Thus Hypothesis 8.2 and Proposition 8.13 of
that paper give a maximal pair and an automorphism $\omega$ fixing
it, generating the stabilizer of $R$ modulo $N_L(R)$ in the block
stabilizer, and fixing an extension of the canonical character to
$N_L(R,f)$. Conjugate the pair back to the specified pair.
Every automorphism preserving the pair differs from a power of
$\omega$ by an element of $N_L(R,f)$. The extension is therefore
invariant under the entire second variable of the pairing.
Lemma~\ref{res:12.1} retains $C_2^2$. Its faithful action in dimension two has
independent weights, so again $R\leq Q$.

\subsection{Three root subgroups in \texorpdfstring{$E_7$}{E7}}

In row 4 the derived group of $\mathbf L$ has type $D_4$,
$\mathbf T=Z^\circ(\mathbf L)$, $R=\mathbf T^F_3\simeq C_m^3$ and
$C_L(R)=\mathbf L^F$. The relative group of the local character
$\lambda$ is $W(B_2)\times C_2$
\cite[Lemma 5.2 and Proposition 5.3]{r35}. The character has central
defect and is trivial on $R$. Its parameter is central in the dual Levi.

In Bourbaki numbering let $I=\{2,3,4,5\}$. The positive roots
orthogonal to $I$, in simple root coordinates, are
\[
 (0,0,0,0,0,0,1),\quad(0,1,1,2,2,2,1),\quad(2,2,3,4,3,2,1).
\]
Indeed in the usual \(E_8\) coordinates the orthogonal roots in
\(E_7\) are \(\pm e_5\pm e_6\) and \(\pm(e_7-e_8)\). The three roots are
mutually orthogonal and span the rational cocharacter space of
$\mathbf T$. The relative normalizer acts faithfully there and
permutes the three pairs of opposite roots. A subgroup of order
sixteen in $C_2^3\rtimes\mathfrak S_3$ is a Sylow $2$-subgroup and
contains all sign changes. This gives the reflection $s_\beta$ for
each listed root $\beta$. The rank-one group $\mathbf H_\beta$
generated by the opposite root groups centralizes
$[\mathbf L,\mathbf L]$, since sums of orthogonal roots in this
system are never roots. Its torus $\mathbf T_\beta$ belongs to
$\mathbf T$. These rank-one factors of the connected centralizer of
$[\mathbf L,\mathbf L]$ are $F$-stable since $F$ is scalar on
$\mathbf T$.

We have $\mathbf T_\beta^F\leq\ker\lambda$. Indeed the dual reflection
fixes the central parameter $s$, as it fixes its class. Its coroot
is primitive even in the adjoint cocharacter lattice, by pairing a
Weyl conjugate with a neighbouring simple root. The reflection
formula gives $\beta^\vee(s)=1$, with $\beta^\vee$ viewed as a root
on the dual side. Finite torus duality in an $F$-stable maximal
torus of $\mathbf L$ gives the claim by the central character formula.
Now $\mathbf L$ normalizes $\mathbf H_\beta$ and intersects it in
$\mathbf T_\beta$, as one sees by centralizing $\mathbf T$.
Thus $\lambda$ extends to $\mathbf L^F\mathbf H_\beta^F$ with
$\mathbf H_\beta^F$ acting trivially.

An automorphism fixing $R$ pointwise and stabilizing $f$ fixes
$\lambda$. It preserves each of the three factors. Indeed
inner-diagonal automorphisms are inner over the algebraic closure
and the argument on $\mathbf T[3]$ in the proof of \eqref{eq:16.1} still
applies. The extension is therefore invariant. By Lang's theorem
for $\mathbf T_\beta$ the reflection has a rational representative
in $\mathbf H_\beta^F$ for either rational form of the torus.
Restrict the extension to the group generated by this representative
and $\mathbf L^F$. Lemma~\ref{res:12.1} retains the reflection. The group of
three independent sign changes acts faithfully modulo $\Phi(R)$,
so its three weights are independent and its commutators generate
$R$. For a central quotient the preimage of a $3$-subgroup has a
unique Sylow $3$-subgroup. Normalizing and centralizing actions lift,
as do inner-diagonal and field automorphisms. The extensions are
trivial on the same central kernel as $\lambda$ and therefore descend. This proves
$R\leq Q$ in both forms.

\subsection{The remaining rows of \texorpdfstring{$E_8$}{E8}}

We use \cite[Lemma 6.6 and Propositions 2.5, 2.7, 6.7 and 6.11]{r35}.
In Table~\ref{tbl:4} root systems denote their Weyl groups and $t=\dim\mathbf T$.
\begin{center}
\begin{minipage}{\linewidth}\centering
\refstepcounter{table}\label{tbl:4}{\small\textbf{Table \thetable}\quad Relative Weyl groups for the remaining rows in type $E_8$\par}\medskip
\small
\begin{tabular}{@{}lcccccccc@{}}
\toprule
Row & 2 & 4 & 5 & 7 & 11 & 14 & 16 & 17 \\ \midrule
$W$ & $B_4$ & $C_3\times A_1$ & $A_1$ & $A_3\times A_1$ &
 $A_1^2$ & $A_1$ & $B_2\times A_1$ & $A_1^2$\\
$t$ & 4 & 4 & 1 & 4 & 2 & 1 & 3 & 2\\
$|R/U|$ & 3 & 3 & 1 & 3 & 1 & 1 & 1 & 1\\ \bottomrule
\end{tabular}
\end{minipage}
\end{center}
Here $U=\mathbf T^F_3\simeq C_m^t$ and $C_L(U)=\mathbf L^F$.
The label has central defect and gives a subpair with local block
of defect group $U$. Thus $U$ is centric, since the centralizer in
$R$ of any fusion conjugate is contained in a defect group of its
local block. We may take $U\unlhd R$ with $R/U$ a Sylow $3$-subgroup
of $W$. In particular $C_R(U)=U$ by centricity.

By \eqref{eq:16.1} all these actions survive. Except in row 7, $W$ contains
an elementary abelian $2$-subgroup of rank $t$. It acts faithfully
on $U/\Phi(U)$ since the Frattini kernel is a $3$-group. As in
Proposition~\ref{res:13.2} its weights form a basis. In row 7 use the $D_5A_3$
calculation at the start of its proof over $\mathbb Z_3$.
The lattice index and projection denominators are powers of two.
On the sum-zero subspace of $\mathbb F_3^4$ the transpositions
give all coordinate differences as commutators. The remaining line
has the independent sign action. In the three cases $R>U$ a
transposition in $\mathfrak S_4,\mathfrak S_3,\mathfrak S_4$,
respectively, inverts a Sylow $3$-subgroup. Conjugate it to invert
the specified subgroup. Lemma~\ref{res:16.1} gives $R\leq Q$ in all eight
cases.

\section{Unipotent blocks at three}

Let \(d\) be a unipotent block of a component
\(L\) of type \(F_4,E_6,{}^2E_6,E_7\) or \(E_8\) over the field
of size \(q\), with \(3\nmid q\). Choose \(\epsilon=\pm1\) with
\(q\equiv\epsilon\pmod3\) and put \(m=(q-\epsilon)_3\).
Write \((R,f)\) for the compatible maximal \(d\)-Brauer pair
and \(\mathcal E\) for its fusion system on \(R\). Our aim is
\(R\leq Q\) for the hyperfocal subgroup \(Q\) of the covering
block. For the principal block use the
trivial character in Proposition~\ref{res:7.4}. Omit central defect. By
\cite[Theorem A and tables]{r19} and \cite[Table 1]{r41} the
remaining labels in type $E$ are those in Table~\ref{tbl:5}, up to
Ennola duality and algebraic conjugacy. For the nonabelian defect
groups see \cite[Lemma 7.3 and Table 5]{r22}.
\begin{center}
\begin{minipage}{\linewidth}\centering
\refstepcounter{table}\label{tbl:5}{\small\textbf{Table \thetable}\quad Unipotent blocks of exceptional groups at three\par}\medskip

\begin{tabular}{@{}lccc@{}}
\toprule
$L$ & Type of $[\mathbf L,\mathbf L]$ & $W$ & $|R|$\\ \midrule
$E_6(-\epsilon q)$ & $A_5$ & $C_2$ & $m$\\
$E_6(\epsilon q)$ & $D_4$ & $\mathfrak S_3$ & $3m^2$\\
$E_7(q)$ & $D_4$ & $W(B_3)$ & $3m^3$\\
$E_8(q)$ & $D_4$ & $W(F_4)$ & $9m^4$\\
$E_8(q)$ & $E_7$ & $C_2$ & $m$\\ \bottomrule
\end{tabular}
\end{minipage}
\end{center}
A negative argument denotes the twisted form. The nonprincipal
unipotent block of positive defect in $F_4(q)$ has $R\simeq C_m^2$
and inertial quotient $D_8$ \cite[Table 1 and Proposition 8.18]{r3}.
The involution in the derived subgroup acts as $-I$ on $R/\Phi(R)$
by the argument in Section~\ref{sec:f4two}. Apply Lemma~\ref{res:7.1},
also for graph-field automorphisms. For the two rows with cyclic defect see
\cite[Section 4.2, Table 1]{r16} and
\cite[Proposition 8.3 and Table 10]{r35}, respectively.
Section 15 excludes them.

\subsection{The centralizer and the local pair}

For the three remaining rows of Table~\ref{tbl:5}, take the simply connected form and put
$I=\{2,3,4,5\}$, $\mathbf T=Z^\circ(\mathbf L)$ and $t=\dim\mathbf T$.
The $D_4$ factor is split and Frobenius acts on $\mathbf T$ by
$\epsilon q$. For the negative sign take $-w_I$ as the finite part on
the root space, where $w_I$ is the longest element of $W_I$.
It fixes the subsystem pointwise and negates its orthogonal complement.
This gives the graph coset for $E_6$ and a Weyl element for $E_7,E_8$.
Since the centre of the derived group is a $2$-group,
\[
 U=Z(\mathbf L)^F_3=\mathbf T^F_3\simeq C_m^t.
\]

We verify $C_{\mathbf G}(U)=\mathbf L$. Over $\mathbb Z_3$ the root
lattice splits orthogonally along $I$, since $D_4$ has determinant
four. The projections $v_j$ of the remaining simple roots, in the
order $1,6,7,8$ truncated to length $t$, form a basis of the
complementary lattice. Eliminating $I$ in the Cartan matrix $C$
gives twice their Gram matrix as the leading $t$-square submatrix
$B_t$ of
\[
 \begin{pmatrix}
 2&-1&0&0\\ -1&2&-2&0\\ 0&-2&4&-2\\ 0&0&-2&4
 \end{pmatrix}.
\]
Since the group is simply connected and simply laced, the root
lattice identifies with the cocharacter lattice. The complementary
lattice is the cocharacter lattice of $\mathbf T$ over $\mathbb Z_3$.
As $\mathbf T[3]\leq U$, a root $x$ trivial on $U$ satisfies
$B_t x_{I^c}=0\bmod3$. Write \(y=x_{I^c}\). Its projected
square length is \(y^{\rm tr}B_ty/2\leq2\). Since \(B_t\) has even
diagonal, this square length is integral. The congruence makes it
divisible by three, so it vanishes. Positive definiteness gives
\(y=0\).
Thus the identity component is $\mathbf L$. Every element of the
centralizer normalizes $\mathbf L$ and hence acts on $\mathbf T$ by
a finite-order integral matrix trivial modulo three. It centralizes
$\mathbf T$ and belongs to $\mathbf L$, proving equality.

Let $\lambda$ be the indicated unipotent character of $M=\mathbf L^F$.
The local description in \cite{r19}, recalled at the beginning of
\cite[Section 8]{r35}, gives the subpair $(U,b_M(\lambda))$.
The character has central defect and is inflated from a defect-zero
character of $M/U$. By \cite[Propositions 2.5 and 2.7]{r35} the
subpair is centric, $\operatorname{Aut}_{\mathcal E}(U)=W$, and
there is a pair over it normalizing it with group of order
$|U||W|_3$ and centralizer of $U$ equal to $U$. This order equals
the displayed $|R|$. Conjugating the chain into the specified maximal
pair gives $U\unlhd R$ with $\operatorname{Aut}_R(U)\simeq R/U$
a Sylow $3$-subgroup of $W$.

\subsection{Extension on the \texorpdfstring{$D_4$}{D4} factor}

For $E_6,E_7$ let $S=\mathrm P\Omega_8^+(q)$ and let $S_{\rm ad}$
be the rational points of the split adjoint group of type $D_4$.
Conjugation by $M$ on the simple quotient of its derived factor
factors through $S_{\rm ad}$. The unipotent character $\lambda$ is
the pullback of the corresponding unipotent character $\chi$ of
$S_{\rm ad}$, and $\psi=\chi|_S$ is irreducible. Here we use
compatibility of unipotent characters with connected central torus
quotients and central isogenies, as in the proof of
\cite[Theorem 7.7]{r41}. Both labels restrict to the same unipotent
character on the simply connected derived group.

Restriction identifies the unipotent characters of \(S_{\rm ad}\)
and \(S\) equivariantly. In particular \(\chi\) and \(\psi\)
have the same stabilizer in \(\operatorname{Aut}(S)\).
By \cite[Theorem~3.3]{rSpathII}, applied with both algebraic
groups equal to the split adjoint group of type \(D_4\), \(\chi\)
extends to this stabilizer. Indeed \(S_{\rm ad}\) together with
the field and graph automorphisms gives \(\operatorname{Aut}(S)\).
Write \(\widehat\psi\) for such an extension.

Pull the representation back along the conjugation action of
$N_L(U,f_U)$ on $S$. This extends $\lambda$. Each allowed automorphism
fixing $U$ pointwise and stabilizing $f_U$ fixes $\lambda$ by uniqueness
and induces an element of $\operatorname{Aut}(S)_\psi$. Its matrix
in $\widehat\psi$ intertwines the pulled-back representation.
The local argument preceding Lemma~\ref{res:16.1} proves \eqref{eq:16.1} in these two cases.
In $E_8$ we already have \eqref{eq:16.1}.

\subsection{Commutators and passage to the quotient}

For $E_6$ the representation modulo three need not be semisimple.
For $j=1,6$ the relative reflection $w_{I\cup\{j\}}w_I$ negates $v_j$.
Indeed the longest element of $D_5$ preserves the $D_4$ subsystem
and takes the added simple root to its negative. Both reflections
belong to \(W\). Indeed, in the usual \(E_8\) coordinates the
subsystem on \(I\) spans the first four coordinate directions.
The \(E_7\) space is cut out by \(x_7=-x_8\), and \(E_6\) imposes
also \(x_6=x_7\). Thus no \(E_6\) root is orthogonal to \(I\).
The pointwise stabilizer of its span is generated by reflections in
such roots, so the geometric relative group embeds in the diagram
group of \(D_4\) and has order at most six. The vectors $v_1,v_6$ are a basis,
so the two commutator images span modulo three. For $E_7$ the relative
group is the full signed permutation group on the three orthogonal
root lines, by its order. For \(E_8\), the subgroup \(C_2^4\)
of \(W(F_4)\) acts faithfully on \(U/\Phi(U)\), since it acts
faithfully on \(U\). Its four weights form a basis of the dual
group, so some element acts as \(-I\).

For $E_6,E_7$ a transposition in $\mathfrak S_3$ inverts a Sylow
$3$-subgroup of $W$. In $W(F_4)$ take two orthogonal subsystems
of type $A_2$ with simple roots
\[
 e_1-e_2,\ e_2-e_3\quad\text{and}\quad
 e_4,\ (e_1+e_2+e_3-e_4)/2.
\]
The two rotations generate a Sylow subgroup $C_3^2$ and the product
of one reflection from each factor inverts it. After Sylow conjugacy,
Lemma~\ref{res:16.1} applies to the specified subgroup in all three cases.

The extension in type $E_7$ factors through the central quotient
as in Section 16. In type $E_6(\epsilon q)$ let $Z_3=Z(L)$ of
order three and use bars for the quotient by $Z_3$. Here
$Z_3=Z(R)$ by \cite[Table 5]{r22}. Thus $Z_3\leq\Phi(R)$, since
a maximal subgroup missing $Z_3$ would split it off centrally,
giving a larger centre. For each cyclic extension of $\bar L$
in Proposition~\ref{res:7.4}, lift $\bar\sigma$ to an automorphism $\sigma$ of
$L$ of the same order. Indeed the action lifts uniquely to the
universal central cover and preserves the kernel of the map to $L$.
The extra kernel for $\,{}^2E_6(2)$ is the $2$-part of the centre.
The lift normalizes $R$ and acts trivially on $R/\Phi(R)$.
Its order is prime to three, so it fixes $R$ pointwise.

In particular \(Z_3\) is central in \(L\rtimes\langle\sigma\rangle\).
Lift the specified cyclic covering block through \(Z_3\) to a block
of \(L\rtimes\langle\sigma\rangle\). It covers the block of \(L\)
above the unipotent block of \(\bar L\) and has defect group \(R\).
Choose compatible maximal pairs as in the normal subgroup argument
of Proposition~\ref{res:9.4}, conjugating the chain at \(U\) in \(L\)
to lie below the chosen lower pair. At \(U\) the upper centralizer
block has defect group \(U\), since it covers \(f_U\) with index
prime to three. Thus \(U\) is centric also in the upper system.
Apply the proof of Lemma~\ref{res:7.1} with this cyclic overgroup.
The invariant extension on the \(D_4\) factor was obtained for
every automorphism fixing the local data, so \(W\) acts in this
upper system. The extension argument of Lemma~\ref{res:16.1}
now gives hyperfocal subgroup \(R\) upstairs and hence \(\bar R\)
downstairs by Section~7.
Thus the focal
subgroup of each of these covering blocks of $\bar L\rtimes
\langle\bar\sigma\rangle$ is $\bar R$. The intersection formula
of Proposition~\ref{res:7.4} gives the assertion in the original
covering block.

\section{Exceptional central extensions at three}\label{sec:covers}

In Proposition~\ref{res:5.1} let \(p=3\) and let \(d\) be the block
of a component \(L\) covered by \(a\), with defect group \(R\le P\).
Recall that \(Z=O_{3'}(Y)\) is central cyclic and that the
central character \(\lambda\) of \(a\) on \(Z\) is faithful.
The product of the $3'$-parts of the centres of the components
is a normal $3'$-subgroup of $Y$, hence contained in $Z$. These
parts are therefore cyclic and the block character is faithful on
each. This concerns $Y$ alone and places no restriction on the
centre of the original group.

\subsection{The character calculation}

Use the exceptional multiplier list in \cite[Table 2]{r22}. Omit
the simple quotients treated in defining characteristic, alternating
groups and groups of order prime to three. The small isomorphisms
include $L_3(2)\simeq L_2(7)$, $L_4(2)\simeq A_8$ and
$U_4(2)\simeq\mathrm{PSp}_4(3)$. Put $Z_3=O_3(Z(L))$,
$L_0=L/Z_3$ and let $d_0$ be the dominated block. For a fixed
faithful central character of $L_0$, Table~\ref{tbl:7} gives the full defect
block, the valuation of the defect group order, the number of
ordinary characters, the least height-zero degree and its
multiplicity. We use the group names of \cite{r12}, so $S_6(2)$
is symplectic. Here we need only the exceptional part of the
multiplier. With no such part in the cover, $3.L_3(4)$, $3.U_6(2)$
and $3.{}^2E_6(2)$ are standard simply connected groups and were
treated in Sections~15--17.
\begin{center}
\begin{minipage}{\linewidth}\centering
\refstepcounter{table}\label{tbl:7}{\small\textbf{Table \thetable}\quad Full-defect blocks of exceptional covers at three\par}\medskip

\begin{tabular}{@{}lrrrr@{}}
\toprule
$L_0$ & $v_3(|L_0|)$ & $k(d_0)$ & $n$ & Multiplicity\\ \midrule
$2.O_8^+(2)$ & 5 & 27 & 8 & 1\\
$2.U_6(2)$ & 6 & 28 & 56 & 1\\
$2.L_3(4)$ & 2 & 6 & 10 & 2\\
$4_1.L_3(4)$ & 2 & 6 & 8 & 2\\
$4_2.L_3(4)$ & 2 & 6 & 20 & 1\\
$2.G_2(4)$ & 3 & 14 & 104 & 2\\
$2.S_6(2)$ & 4 & 13 & 8 & 1\\
$2.F_4(2)$ & 6 & 46 & 52 & 1\\
$2.{}^2E_6(2)$ & 9 & 58 & 2432 & 1\\ \bottomrule
\end{tabular}
\end{minipage}
\end{center}
In the three double occurrences $2n$ is absent among the height-zero
degrees. Proposition~\ref{res:7.4} and the determinant argument following it
apply also to the full defect blocks above these rows.

Table~\ref{tbl:8} gives all other positive defect rows of $L_0$ in the same part.
Repetition in the last column indicates distinct blocks. Parentheses
give multiplicity within a block.
\begin{center}
\begin{minipage}{\linewidth}\centering
\refstepcounter{table}\label{tbl:8}{\small\textbf{Table \thetable}\quad Other positive-defect blocks of exceptional covers at three\par}\medskip

\begin{tabular}{@{}lcl@{}}
\toprule
$L_0$ & $|R/Z_3|$ & Least height-zero degrees\\ \midrule
$2.O_8^+(2)$ & 3 & 1296\\
$2.U_6(2)$ & 3 & 7776\\
$2.G_2(4)$ & 3 & 1260, 1800 (2), 3744 (2)\\
$2.F_4(2)$ & 3 & 1503684, 1503684\\
$2.F_4(2)$ & 9 & 55080, 55080\\
$2.{}^2E_6(2)$ & 9 & 90419328, 1361048832\\ \bottomrule
\end{tabular}
\end{minipage}
\end{center}

For both tables apply the character calculation of
Section~\ref{sec:sporcensus} to \(L_0\) at \(p=3\), using the
projective tables in \cite{r12} for the specified faithful
central character. The kernel \(Z(L_0)\) has order prime to three.
Conjugate faithful central characters give the same counts.

In the $G_2(4)$ rows of order three use Proposition~\ref{res:8.1}, since the
outer group has order two. All other rows with $Z_3=1$ follow from
the unique minimum. When $Z_3\ne1$ we are left with $6.U_6(2)$ and
$6.{}^2E_6(2)$. Table~\ref{tbl:8} gives degrees for the quotients by $Z_3$
only.

\subsection{Splitting the central subgroup}

In both groups $|Z_3|=3$, $|R/Z_3|=3$ or $9$, and $d_0$ has a unique
least height-zero degree. Suppose $R\nleq Q$. Use $K,\Delta,\mathcal F_K,
\mathcal F_\sigma$ from Section 7.1. Since $\sigma$ fixes $R$ pointwise,
$Z_3$ is central in $L\rtimes\langle\sigma\rangle$. The specified
cyclic covering block dominates a block over $d_0$ with defect group
$R/Z_3$. By the Clifford calculation in Proposition~\ref{res:7.4} the minimum
in this covering block has multiplicity prime to three. The free
star action gives full focal subgroup there. The central quotient
correspondence \cite[Proposition 4.2]{r34} gives
\[
 R=Z_3\operatorname{foc}(\mathcal F_\sigma).
\]
Here the correction of a lifted transporter in Section~7 is made
in the preimage of the quotient centralizer.

In $M=R/\operatorname{foc}(\mathcal F_K)$ the image $M_3$ of $Z_3$
is fixed pointwise by $\Delta$. The displayed equality says that each
averaging operator in Proposition~\ref{res:7.4} maps $M$ onto $M_3$. All these
operators vanish on $M/M_3$. Their kernels have trivial intersection
on this quotient as well, so $M=M_3$. Since
$\operatorname{hyp}(\mathcal F_K)\leq R\cap Q<R$, the nontrivial
$3$-group $R/\operatorname{hyp}(\mathcal F_K)$ has nontrivial
abelianization $M$. Thus $|M|=3$. A finite $3$-group with
abelianization of order three is cyclic of order three by the
Frattini argument. Hence $Z_3$ maps isomorphically onto this
quotient, and
\[
 R=Z_3\times J,\qquad J=\operatorname{hyp}(\mathcal F_K)=R\cap Q.
\]
In particular $J\simeq R/Z_3$ is abelian. Normalizer control on the
abelian group $R$ gives $J=[R,K]=[J,K]$. Now $K$ is normal in
$E=\operatorname{Aut}_{\mathcal E}(R)$, which fixes $Z_3$ pointwise.
Thus $J$ is $E$-stable and $\operatorname{hyp}(\mathcal E)=[R,E]=J$.

Some $n\in N_L(J)$ inverts $J$. Indeed for cyclic $J$ the nontrivial
$3'$-action contains inversion. Otherwise the image of $K$ in
$\mathrm{GL}_2(3)$ is a $2$-group without common fixed vectors, by
coprime action. In the irreducible case a central involution acts as
$-I$ by its eigenspaces. In the reducible case both characters in a
diagonalization are nontrivial, so their joint image contains $(-1,-1)$.

Set $L_1=Z_3\times L_0$ with block $1_{kZ_3}\otimes d_0$. Identify
$B=Z(L)R$ on both sides by projecting $J$ and the central $3'$-part
to $L_0$ and keeping $Z_3$ fixed. The two blocks have isomorphic
$R$-interior source algebras under this identification. Indeed the
identity component $D_d$ of a hyperfocal grading of a source algebra
$A_d$ of $d$ contains $J$, and multiplication by the central units
of $Z_3$ gives
\[
 A_d\simeq kZ_3\otimes D_d.
\]
As in the proof of Proposition~\ref{res:8.1}, factoring out the
augmentation ideal of $kZ_3$ identifies $D_d$ with a source algebra
of $d_0$ as a $J$-interior algebra. The central $3'$-part
acts on both sides by the given character.

We also need an assertion about group conjugations. Every conjugation
in $L_1$ between subgroups of $B$ can be realized element by element
in $L$. Project the domain onto $J$, with image $A_1$, and lift
the conjugating component in $L_0$ to $g\in L$. Write
\[
 gag^{-1}=\varphi(a)\delta(a),\qquad
 \varphi(a)\in J,\quad \delta(a)\in Z_3\quad(a\in A_1).
\]
The image lies in $Z_3J$ since its elements have $3$-power order.
For $h=g^{-1}ngn^{-1}$ inversion gives
$hah^{-1}=a\delta(a)^{-2}$. Hence $gh^2$ sends $a$ to
$\varphi(a)\delta(a)^{-3}=\varphi(a)$ for all $a\in A_1$.
Both central factors are fixed. This proves the assertion even
for subgroups which do not split along the projections.

\subsection{Replacing all components in an orbit}

Let $\Omega$ be the orbit of $L$. We first show that $N_Y(L)$
acts on $L$ by inner automorphisms. For $U_6(2)$ and
$\,{}^2E_6(2)$ the outer group is $\mathfrak S_3$. Its subgroup of
order three permutes the three nontrivial characters of the $2$-part
of the multiplier \cite[Sections 3 and 6]{r56}. In each case the four
central columns of $2^2.S$ fuse to $1,2,2,2$ in $2^2.S.3$
\cite{r12}. The stabilizer of
the chosen double cover therefore has outer image of order at most
two. The outer involution inverts $Z_3$. For both class fusions
from $6.S$ to $6.S.2$ in \cite{r12}, the first six central columns
map to $1,2,3,4,3,2$, with columns 3 and 5 the central elements of
order three. The fusions and power maps are recorded in
\texttt{ctounit4.tbl} and \texttt{ctotwis2.tbl} of \cite{r12}.

Let $V$ be the product in $Y$ of the copies of $Z_3$ on the orbit.
It is normal and contained in $P$. Write $e_V$ for the subpair block. Since it lies in $kC_Y(V)$,
\[
 \brmap_V(ae_V)=\brmap_V(a)e_V=e_V.
\]
Thus $ae_V\ne0$, and $a$ covers $e_V$ in the normal subgroup
$C_Y(V)$. Hence $e_V$ is $Y$-stable
by the proof of Proposition~\ref{res:5.1}. Thus all $Y$-actions on $V$ are
fusion actions. If the indicated involution occurred, the $3'$-part
of a representative would still invert $Z_3$. This would put $Z_3$
in $Q$, contrary to $R\nleq Q$ and $J\leq Q$. Perfectness makes
the action on the simple quotient faithful modulo inner automorphisms,
proving the claim.

Choose conjugating elements identifying $L$ with each component in
$\Omega$, and use them to identify the corresponding blocks and
central characters. With these identifications each element of $Y$
acts by a permutation of the components and an inner automorphism
on each factor. Let $T$ consist of the elements acting by permutations
alone, and let $\pi:L^\Omega\to K_L$ be multiplication.
Composing with suitable inner automorphisms on the factors gives
\[
 \begin{gathered}
 Y=K_LT,\qquad K_L\cap T=Z(K_L),\\
 Y\simeq(L^\Omega\rtimes T)/C,\qquad
 C=\{(z,\pi(z)^{-1})\mid z\in Z(L)^\Omega\}.
 \end{gathered}
\]
The intersection formula holds since every element of $K_L$ normalizes
each component. The action of $T$ on the factors is by
permutations. Put
\[
 X=(L_1^\Omega\rtimes T)/C,\qquad W=(B^\Omega\rtimes T)/C.
\]
The identification of $Z(L)$ with $Z(L_1)$ gives the same normal
subgroup $C$ on both sides, and $W$ is common to $X,Y$. No
splitting of the extension by $K_L$ is required.

We claim that every $X$-conjugation between subgroups of $W$ is a
$Y$-conjugation with precisely the same values. Lift the conjugator
and take the full preimage of the domain in $B^\Omega\rtimes T$.
Its conjugate lies there since the kernel is contained there.
Remove the common $T$-component, leaving a conjugator
$h=(h_y)\in L_1^\Omega$. For $u=(a(u),t)$ in the lifted domain write
\[
 a'_y(u)=h_y a_y(u) h_{t^{-1}y}^{-1}.
\]
In each orbit of the domain on $\Omega$ choose a representative $o$.
On its stabilizer the map $a_o$ is a homomorphism into $B$.
By the calculation for $L_1$ there exists $g_o\in L$ inducing the same conjugation
on its image. Choose $u_y$ taking $o$ to $y$, with $u_o=1$, and put
$g_y=a'_y(u_y)g_oa_y(u_y)^{-1}$. For $z=t^{-1}y$ the element
$u_y^{-1}uu_z$ fixes $o$. Its $o$-coordinate and that of its
conjugate are $a_y(u_y)^{-1}a_y(u)a_z(u_z)$ and
$a'_y(u_y)^{-1}a'_y(u)a'_z(u_z)$, respectively. The stabilizer
identity therefore gives
$g_y a_y(u)g_z^{-1}=a'_y(u)$.
A single tuple realizes the entire conjugation. Passing to the
quotient proves the claim.

We next check the interior structure of the covering equivalence.
The source algebra isomorphism for $L$ and $L_1$ gives a Morita bimodule which
is a summand of $k[(L\times L_1)/\Delta R]$, by the splitting
used in Proposition~\ref{res:8.1}. The two actions of $Z(L)$ coincide by
the prescribed identification on $Z_3$ and the common $3'$-character.
Use the same splitting for each component. Tensor these bimodules,
act diagonally by permutations from $T$ and induce as in Lemma~\ref{res:5.4}.
In the summand of degree $t\in T$, left multiplication by $c\in C$
equals right multiplication by $t^{-1}ct$. Thus the two augmentation
ideals have the same image. The same holds on the inverse bimodule.
The balanced evaluation isomorphisms consequently descend on taking
coinvariants. The summand on which $a$ acts as the identity gives a
Morita equivalence with a block of $X$.

Before taking coinvariants the ambient permutation module is
transitive with stabilizer $(\Delta R)^\Omega\rtimes\Delta T$.
After taking orbits under both copies of $C$ its stabilizer is the
diagonal of the image of $R^\Omega\rtimes T$ in $W$. The splitting
descends as well. As in Lemma~\ref{res:5.3}, multiply the bimodule on
the left by a source idempotent of $a$. A vertex of the resulting
module projects onto the entire defect group
and fixes a point of this set. If the point is represented by
$(y,x)\in Y\times X$, the vertex is contained in the conjugate
by $(y,x)$ of the indicated diagonal. Thus $P_*=y^{-1}Py\le W$
and the vertex is the graph of
$u\mapsto x(y^{-1}uy)x^{-1}$ on $P$. Taking right endomorphisms
as in Lemma~\ref{res:5.3} identifies the two source algebras element by element
on $P_*$. We transport the original matrix factor along the same
map $P\to P_*$ and write $P$ for this common subgroup.

The conjugation claim implies that the class of the first matrix
module in Proposition~\ref{res:5.1} is $X$-stable on this $P$. Lemma~\ref{res:4.3} realizes
the original $P$-interior source algebra in a group $X'$ with
$X'/O_{3'}(X')\simeq X/O_{3'}(X)$, by the normal $3'$-kernel in
the construction. Transport $D$ by this same isomorphism of source
algebras.

Finally $|X|=|Y|$, and $Z=O_{3'}(Y)$ lies in $T$ and remains central
in $X$. If $O_{3'}(X)>Z$, then $\nu(X')<\nu(G)$. Otherwise let $K'$
be the product of the copies of $L_0$ in $X$. They embed individually
since $\pi$ embeds each original component. The external copies of
$Z_3$ already lie in $T$, so $X=K'T$. We have
\[
 C_Y(K_L)=\ker(T\longrightarrow\mathfrak S_\Omega)=C_X(K').
\]
Indeed a centralizing element normalizes each component and, after removing
its $T$-component, belongs to the centre of the corresponding product,
itself contained in $T$. The components outside $\Omega$ are exactly the components of this
common normal centralizer, since distinct components commute and
subnormality is transitive. Each replacement factors out a central
subgroup of order three. By the invariance of $\eta$ under central
$3'$-extensions proved in Section~5, we obtain
\[
 \eta(X')=\eta(G)-|\Omega|.
\]
In both cases this contradicts the minimality of the chosen triple.

\begin{proof}[Proof of Theorem~\ref{main} over \(k\)]
Suppose that the theorem fails. For the given odd prime $p$, choose a
counterexample minimizing the triple of Proposition~\ref{res:5.1}.
By Proposition~\ref{res:5.2}, some component $L$ of $Y$ has a block
$d$ whose defect group $R$ is not contained in $Q$ under the given
embedding. The block $d$ cannot be principal, since the trivial
character would give $R\leq Q$ by Proposition~\ref{res:7.4}.

We apply the classification of finite simple groups to $L/Z(L)$.
Lemma~\ref{res:8.2} excludes groups of Lie type in defining
characteristic. Sections~10, 14 and~18 exclude the alternating
and sporadic groups and the exceptional covers. Sections~10 and~15
deal with the Tits group.

For the remaining groups, the description of their automorphisms
\cite{r25,r55} and Proposition~\ref{res:6.3} reduce the problem to
isolated parameters on the simply connected group. Suppose first
that $p\geq5$. Section~9 covers the good primes, including the
exceptional Steinberg maps in Proposition~\ref{res:9.6}.
Section~11 and Proposition~\ref{res:13.2} cover the remaining case
of type $E_8$ at $p=5$. For $p=3$, Section~15 deals with the classical
groups, the groups of rank two and the exceptional Steinberg maps.
For the remaining exceptional types, Sections~16 and~17 establish the
inclusion for nonunipotent and unipotent blocks, respectively.
Thus $R\leq Q$ in every case, contrary to the choice of $L$.
\end{proof}

\section{Lifting graded source algebra isomorphisms}\label{sec:lifting}

Let \(\cO\) be a complete discrete valuation ring with maximal ideal
\(\pi\cO\) and residue field \(k\). A bar denotes reduction modulo
\(\pi\). We allow any prime \(p\) until the proof of Theorem~\ref{main}.
Our aim is to lift a prescribed isomorphism while preserving both the
structural homomorphism from \(P\) and the identity component of the
grading.

We use Bonta's graded version \cite[Theorem~2.1]{r60} of the lifting
theorem of K\"ulshammer, Okuyama and Watanabe \cite{r59}.

\begin{lemma}\label{gradedlift}
Let \(A,B\) be source algebras over \(\cO\) with the same defect
group \(P\), graded by a quotient \(\tau:P\to T\). Suppose the
image of \(u\) in each algebra has degree \(\tau(u)\) for
\(u\in P\). Every graded \(P\)-interior isomorphism
\(\varphi:\bar A\to\bar B\) lifts to a graded \(P\)-interior
isomorphism \(A\to B\).
\end{lemma}
\begin{proof}
Grade \(\cO P\) by \(\tau\). By \cite[Lemma~1.4]{r60} with trivial
grading, multiplication \(A\otimes_{\cO P}A\to A\) admits an
\(A\)-bimodule section. For the given grading, the tensor product
has the product grading, since the balancing relations are homogeneous.
If \(e\) is the image of \(1\) under the section, its component \(e_1\)
of degree one still has product \(1\). For homogeneous \(x\) of
degree \(t\), comparing degree \(t\) in \(xe=ex\) gives
\(xe_1=e_1x\). Thus \(x\mapsto xe_1\) is a graded bimodule section.

Both source algebras are summands of permutation
\(\cO[P\times P]\)-lattices for \((u,v)x=uxv^{-1}\), by the
projections given by their source idempotents. Hence \(\varphi\)
lifts to an \(\cO P\)-bimodule map \(F:A\to B\). Indeed, for
permutation lattices lift one matrix entry per orbit on pairs of
basis elements, and for summands use the inclusions and projections.
On \(A_t\) retain just the component of \(F\) in \(B_t\).
This is still a bimodule map since \(P\times P\) permutes the
degrees in the same way on both sides. It still lifts \(\varphi\).

Now apply \cite[Theorem~2.1]{r60} over the graded base \(\cO P\)
to \(A\to\bar A\xrightarrow{\varphi} B/\pi B\), using this graded
bimodule lift. The ideal \(\pi B\) is homogeneous, lies in \(J(B)\)
and is radical as a nonunital ring. Indeed \(B\) is complete
and separated for the powers of \(\pi B\), and for \(x\in\pi B\)
the geometric series gives \((1-x)^{-1}\in 1+\pi B\). We obtain a unital graded \(\cO P\)-interior algebra
homomorphism \(A\to B\). It is an isomorphism by Nakayama's lemma
and equality of the finite free ranks.
\end{proof}

\smallskip\noindent\emph{Reduction of source algebras.}
Let \(b\) be a block of \(\cO G\) with defect group \(P\) and
source idempotent \(i\). Put \(A=i(\cO Gb)i\), let \(Q\) be
the hyperfocal subgroup of the fusion system determined by \(i\)
and \(D\) a hyperfocal subalgebra of \(A\).
If a finite group
\(U\) acts on a finite group \(X\) by automorphisms, the orbit sums
give
\[
 (\cO X)^U/\pi(\cO X)^U\ \cong\ (kX)^U .
\]
The same holds for a \(U\)-stable block summand by projection.
Taking \(U=X\) acting by conjugation gives the corresponding
isomorphism of centres. Idempotents lift uniquely in these complete commutative algebras,
so reduction induces a bijection on blocks.

Idempotents also lift in the fixed algebras by completeness, and
primitivity is preserved in both directions. Indeed, a decomposition
of the reduction of an idempotent \(j\) in a fixed algebra \(C\)
lifts in \(jCj\), and no nonzero idempotent belongs to \(\pi C\).
For a \(p\)-subgroup \(V\leq X\) the Brauer map takes values in
\(kC_X(V)\) and factors through reduction. The Brauer pairs of a
block and its reduction therefore have the same centralizer blocks,
inclusions and conjugations \cite{r39}. In particular,
\(\bar A=\bar i(kG\bar b)\bar i\) is a source algebra with the same
defect group \(P\), fusion system and hyperfocal subgroup \(Q\).
Since \eqref{hfgrade} is a direct sum of \(\cO\)-modules, reduction
embeds \(\bar D\) in \(\bar A\) and gives
\[
 \bar A=\bigoplus_{uQ\in P/Q}\bar D(u\bar i).
\]

For completeness, existence of a hyperfocal subalgebra over \(k\)
follows by lifting the block and its source idempotent to the Witt
ring \(W(k)\), applying \cite[Theorem~1.8]{r46} there and reducing.
If \(\cO\) has characteristic \(p\), choose a coefficient field
\(k\subseteq\cO\). Such a section of the residue map exists since
\(k\) is perfect. Explicitly, for \(a\in k\) take the limit of
\(a_n^{p^n}\), where \(a_n\) lifts \(a^{1/p^n}\). Successive terms
agree modulo \(\pi^{p^n}\), and the Frobenius homomorphism shows
that the limit is independent of the lifts and defines a ring map.
The image of \(\bar b\) under this section is \(b\) by uniqueness.
Write \(j\) for the image of \(\bar i\) in \((\cO Gb)^P\).
The unit \(ij+(1-i)(1-j)\) of \((\cO G)^P\) is congruent to \(1\)
modulo \(\pi\) and conjugates \(j\) to \(i\). Extending scalars from
\(k\) and applying this conjugation gives a hyperfocal subalgebra
of \(A\).

\begin{proposition}\label{modellift}
Let \(A=i(\cO Gb)i\) be a source algebra with defect group \(P\)
and hyperfocal subgroup \(Q\), and let \(D\) be a hyperfocal
subalgebra of \(A\). Fix \(N\unlhd H=NP\) with \(N\cap P=Q\).
Every realization \((H,N,\bar c,\bar\ell,\bar\Phi)\) of
\((\bar A,\bar D)\) over \(k\) lifts to a realization
\((H,N,c,\ell,\Phi)\) of \((A,D)\) over \(\cO\) reducing to the
prescribed data. Conversely, reduction takes every such
realization over \(\cO\) to one over \(k\).
\end{proposition}

\begin{proof}
Let \(\bar c,\bar\ell,\bar\Phi\) be the given data. The unique lift
\(c\) of \(\bar c\) to a block idempotent of \(\cO N\) is \(H\)-stable.
It is central in \(\cO H\) and primitive in its centre, since
\(\bar c\) is a block idempotent of \(kH\). The defect groups in
\(H\) and \(N\) are \(P\) and \(Q\), respectively.

Lift \(\bar\ell\) to an idempotent \(\ell\in(\cO Nc)^P\).
It is primitive in \((\cO Hc)^P\), since its reduction is primitive
in \((kH\bar c)^P\). Its Brauer image at \(P\) is nonzero, so it is
a source idempotent of \(\cO Hc\). Since \(\ell\) commutes with \(P\),
the cosets of \(N\) give the grading
\[
 B=\ell(\cO Hc)\ell
   =\bigoplus_{uQ\in P/Q}\ell(\cO Nc)\ell\,(u\ell).
\]
The isomorphism \(\bar\Phi:\bar A\to\bar B\) preserves the identity
components and sends \(u\bar i\) to \(u\bar\ell\) for \(u\in P\).
It is therefore graded. Apply Lemma~\ref{gradedlift} with \(T=P/Q\) to obtain an
isomorphism \(\Phi:A\to B\) satisfying
\[
 \overline{\Phi}=\bar\Phi,\qquad
 \Phi(ui)=u\ell\quad(u\in P),\qquad
 \Phi(D)=\ell(\cO Nc)\ell .
\]
The last equality follows by taking the components of degree one.
Conversely, reduce the two gradings and the isomorphism.
\end{proof}

\begin{proof}[Proof of Theorem~\ref{criterion} over \(\cO\)]
A realization of \((A,D)\) in \(H\) with normal subgroup \(N\)
reduces to one over \(k\). By the argument in Section~\ref{sec:grading},
\[
 Q\leq P\cap O^p(H)\leq P\cap N=Q .
\]
Conversely, suppose \(A\) has a realization in \(X\) with
\(P\cap O^p(X)=Q\). Its reduction realizes \(\bar A\) in the same
group. The field case of Theorem~\ref{criterion} gives a realization
of \((\bar A,\bar D)\), which lifts by Proposition~\ref{modellift}.
Under the hypothesis on \(K\) the assertion proved in
Section~\ref{sec:soluble} likewise gives a realization to which
Proposition~\ref{modellift} applies.
\end{proof}

\begin{proof}[Proof of Theorem~\ref{main} over \(\cO\)]
For odd \(p\), apply Proposition~\ref{modellift} to the realization
of \((\bar A,\bar D)\) constructed over \(k\) at the end of
Section~\ref{sec:covers}.
\end{proof}

\begin{samepage}
\section*{Use of AI-assisted tools}
During the preparation of this work, the authors used AI-assisted tools for literature searches, the exploration of possible proof strategies, the review of intermediate arguments, language editing, and LaTeX formatting. The authors carefully reviewed and edited all AI-generated content and take full responsibility for the content of this manuscript.
\par
\end{samepage}

\begingroup\small\raggedright\endgroup
\end{document}